\documentclass[11pt,a4paper]{report}
\usepackage[T1]{fontenc}
\usepackage{lmodern}
\usepackage[margin=26mm,top=24mm,bottom=25mm,headheight=14pt,headsep=6mm]{geometry}
\usepackage{amsmath,amssymb,amsthm,mathtools,booktabs,graphicx,array,xcolor,caption,fancyhdr,microtype,placeins}
\usepackage{float}
\usepackage[unicode,colorlinks,bookmarksnumbered]{hyperref}
\usepackage{bookmark}
\definecolor{ink}{HTML}{183144}
\definecolor{teal}{HTML}{006258}
\hypersetup{linkcolor=teal,citecolor=teal,urlcolor=teal,pdftitle={Finite Demand Waves: Learning, Supply, Advertising and Preorders},pdfauthor={Alexei Baideriakov, Andrej Novikov and Alexander Stepanov}}
\pdfinfoomitdate=1\pdftrailerid{}\pdfsuppressptexinfo=15
\newtheoremstyle{research}{7pt}{4pt}{\normalfont}{}{\sffamily\bfseries\color{ink}}{.}{.45em}{}
\theoremstyle{research}
\newtheorem{theorem}{Theorem}[chapter]
\newtheorem{prop}{Proposition}[chapter]
\newtheorem{cor}{Corollary}[chapter]

\newcommand{\E}{\mathbb E}
\newcommand{\Prb}{\mathbb P}
\newcommand{\F}{\mathcal F}
\newcommand{\dd}{\,\mathrm d}
\newcommand{\Pois}{\operatorname{Pois}}
\newcommand{\Bin}{\operatorname{Bin}}
\newcommand{\one}{\mathbf{1}}
\newcommand{\risk}{\mathcal R}
\newcommand{\capm}{\overline a}
\newcommand{\topic}[1]{\par\noindent\textbf{#1.}\enspace}
\newcommand{\ddoi}[1]{\href{https://doi.org/#1}{\textsf{\footnotesize doi.org/#1}}}
\newcommand{\fig}[3]{\begin{figure}[H]\centering\includegraphics[width=.99\linewidth]{#1.pdf}\caption{#2}\label{#3}\end{figure}}

\newcommand{\opening}[1]{\noindent{\color{teal}\itshape #1}\par\medskip}

\newcommand{\partline}{}
\newcommand{\bookpart}[2]{\clearpage\refstepcounter{part}\ifnum#1=3 \addtocontents{toc}{\protect\clearpage}\fi\addcontentsline{toc}{part}{\thepart\space #2}\gdef\partline{Part \thepart\quad #2}}

\makeatletter
\def\@makechapterhead#1{\parindent\z@
 \noindent{\small\sffamily\bfseries\color{teal}\partline\hfill \@chapapp\ \thechapter}\par
 \vskip 6pt{\color{teal}\hrule height .85pt}\vskip 13pt
 {\raggedright\sffamily\bfseries\color{ink}\fontsize{22}{26}\selectfont #1\par}\vskip 11pt\parindent1.2em}
\def\@makeschapterhead#1{\parindent\z@
 {\raggedright\sffamily\bfseries\color{ink}\fontsize{21}{26}\selectfont #1\par}\vskip 9pt
 {\color{teal}\hrule height .7pt}\vskip 9pt\parindent1.2em}
\makeatother
\begin{document}
\pagenumbering{roman}
\thispagestyle{empty}
\noindent{\sffamily\small\bfseries\color{teal}RESEARCH MONOGRAPH / REVISED PREPRINT\hfill DECEMBER 27, 2026}\par
\vspace{2pt}
{\color{teal}\hrule height 1.15pt}
\vspace{22pt}
{\noindent\sffamily\bfseries\color{ink}\fontsize{28}{32}\selectfont Finite Demand Waves\par}
\vspace{9pt}
{\noindent\sffamily\color{ink}\fontsize{16}{21}\selectfont Learning, Supply, Advertising and Preorders\par}
\vspace{23pt}
{\noindent\large Alexei Baideriakov$^{1}$ \quad Andrej Novikov$^{2}$ \quad Alexander Stepanov$^{1}$\par}
\vspace{6pt}
{\noindent\small $^{1}$Lean Technologies Laboratory LLC, Kazan, Russia\\
$^{2}$Novikov Laboratories LLC, Kazan, Russia\par}
\vspace{21pt}
\noindent{\sffamily\bfseries\color{teal}Abstract}\par
\vspace{2pt}
\noindent We study how early demand signals guide orders, shelf allocation and prices. For Poisson arrivals with a Richards cumulative intensity, we give an asymptotically sharp bound on the Kullback--Leibler divergence from early exponential growth. For two finite waves with the same leading term, we derive lower bounds on worst-case expected absolute errors in log volume and scaled peak timing. We separate the welfare cost of committing supply early from the loss due to a misspecified forecast. We derive reach constraints, a decision deadline for incompatible shelf targets and an optimal display schedule for a symmetric pulse. For one item with a single permanent price cut, zero discounting, continuous review, a common demand profile and $m$ positive advertising response levels, the campaign scales that make immediate markdown optimal form at most $m$ connected components. For regular price $p$, reduced price $q$, salvage value $v$ and demand multiplier $\kappa$ satisfying $p>q>v\ge0$ and $p-q<(\kappa-1)(q-v)$, independent baseline demand and advertising response can attain this bound. We examine budget shifts under discounting. For two Poisson scenarios and a fixed expected number of preorders, we characterize when one schedule minimizes Bayes risk for every pair of positive misclassification costs and describe the maximal experiments in the Blackwell order. In a numerical example with exact order dates, replacing uniform participation with two booking windows reduces classification error from 6.22\% to 5.70\% while preserving the distribution of total bookings in each state. Daily processing charges can reverse the ranking by expected cost.
\vfill
{\color{teal}\hrule height .55pt}
\smallskip
\noindent{\small\textbf{Keywords.} Demand learning, product life cycles, lead time, shelf allocation, markdown pricing, advance selling, comparison of experiments.}
\clearpage
\begingroup\small\setlength{\parskip}{0pt}\tableofcontents\endgroup
\clearpage
\pagenumbering{arabic}
\chapter*{The decisions behind a demand wave}\markboth{Introduction}{}
\addcontentsline{toc}{chapter}{The decisions behind a demand wave}
A retailer has one promotional budget and two products. One sells quickly but its market is fading. The other attracts few buyers today and may be about to take off. The retailer can change a price overnight. Changing the assortment takes several days. By the time the second product outsells the first, the opportunity to reallocate shelf space may already have passed.

There is a second possibility. The new interest may be a temporary surge with no successor. Then the seller must decide whether to enter at all and when to return the display space to its usual use. A third possibility is that the seller can see some future orders today. The dates of those orders can teach the seller about demand. They also create obligations that constrain tomorrow's choices.

This monograph follows the same problem from four directions. The statistical question is how much a partial history can reveal. The operational question is how long the seller can wait. The pricing question is which actions will remain profitable. The design question is which information is valuable enough to collect before the deadline.

\section*{Four parts and a common example}
\topic{I. Learning and supply}
Chapters~\ref{ch:learn} and \ref{ch:supply} start with two curves that grow at the same initial rate and have the same leading coefficient. A larger volume and a later peak can hide behind almost identical early histories. We bound the error of distinguishing them, derive the welfare loss of an early order and separate that loss from the use of an incorrect forecast.

\topic{II. Transitions and isolated pulses}
Chapters~\ref{ch:change} and \ref{ch:pulse} address different uses of the same constrained resource. To maintain reach, the editor must account for overlap between the two audiences. A permanent assortment change can be started before the two lines have equal margins. A temporary display also needs time for removal, so a sale that has not yet reached its peak can already be too late to enter.

\topic{III. Advertising and prices}
Chapters~\ref{ch:price} and \ref{ch:budget} study a seller with limited inventory. Sales reveal demand only while stock remains. At an intermediate campaign scale a markdown may be desirable immediately, although it is suboptimal at both lower and higher scales. The fixed-price construction in Theorem~\ref{th:components} determines how many separate ranges can occur. We then let two products compete for the same advertising budget.

\topic{IV. Advance orders}
Chapters~\ref{ch:pre} and \ref{ch:applications} start with an expected quota for preorders. Theorem~\ref{th:univ} identifies all maximal observation schedules when no universally best schedule exists. We then evaluate these schedules for a campaign menu, a shelf transition and a forward order. We end with a design for bounding the fraction of fulfilled preorders that replace ordinary purchases and identifying it under additional assumptions.

\section*{How the models fit together}
A retailer can advertise two products at once. A state describes a possible market scenario, and only one state occurs. A visitor exposed to two topics counts at most once toward unique reach. A customer who books early generates one request, even though the seller records both the booking and its fulfillment.

The regular-price arrival rate is the baseline. In Part~I the demand shifter determines a market-clearing price for competitive producers. In Part~III a seller posts a price and sells a single unit on the first arrival. Part~I measures total surplus under competitive supply. Part~III measures a seller's expected receipts, including salvage value. In Part~IV a booking can change the seller's information alone or change both its information and its inventory obligations. We state which interpretation is used in each example.
When we transfer a pilot signal to a supply decision in Section~\ref{sec:bridge}, we assume that, conditional on the market state, seeing the pilot leaves the fractional moment of target-day demand unchanged. The order can then depend on the pilot through the posterior state probability alone.

\begin{center}
\small
\begin{tabular*}{.99\linewidth}{@{\extracolsep{\fill}}p{.225\linewidth}p{.335\linewidth}p{.35\linewidth}@{}}
\toprule
Decision & Quantity that matters & Source of the deadline\\\midrule
Order supply & Fractional moment of demand & Time to deliver\\
Protect reach & Unique contacts by group & Publication cadence\\
Change shelves & Margin over a transition & Physical speed of movement\\
Enter a pulse & Remaining net contribution & Setup and removal time\\
Buy exposure & Marginal discounted receipts & Remaining time in stock\\
Accept bookings & Risk for the actions still open & Decision and fulfillment dates\\
\bottomrule
\end{tabular*}
\end{center}

Our common example uses initial growth of a factor of two per week, eventual volumes 1000 and 4000, and peak dates two weeks apart. Chapter~\ref{ch:learn} explains why the two waves are difficult to distinguish early on. Chapter~\ref{ch:supply} asks what is lost by ordering on day $-21$. Chapter~\ref{ch:change} derives that date from the speed of a shelf change. Chapter~\ref{ch:applications} uses a 14-day booking horizon to change the decisions possible on that same day. The campaign in Sections~\ref{sec:allocation} and~\ref{sec:joint} uses a different pair of states. Applying the same decision rule to both examples requires specifying payoffs in the relevant states.

\section*{Relation to the literature and earlier manuscript}
The growth curve in \cite{richards} provides a convenient family of cumulative profiles. Our earlier manuscript \cite{bns} studies early identification and the welfare cost of a supply lead time in competitive markets. We use its distinction between the observation date and the delivery date. Chapter~\ref{ch:supply} derives the welfare benchmark to distinguish it from the private return to inventory and advertising. Propositions~\ref{prop:geometry} and~\ref{prop:dates} build on Propositions~1--3 of \cite{bns}. Theorem~\ref{th:detect} sharpens the constant in its Theorem~1, extends the bound from $u\le0$ to every observation date and proves asymptotic equivalence. Corollary~\ref{cor:pair} compares two finite alternatives. The treatment of supply restates earlier welfare results and adds a decision-loss decomposition and paired simulations.

Finite-horizon pricing with stochastic arrivals is developed in \cite{gallego}. Feng and Gallego \cite{feng} study the timing of a single price change. Aviv and Pazgal \cite{aviv} use partially observed demand states, while Kwon, Lippman and Tang \cite{kwon} derive a learning threshold under Brownian demand. Dynamic marketing allocation and joint control of price and advertising are studied in \cite{fischer,schlosser,schjoint}. Seasonal merchandise planning \cite{smith}, pricing an entertainment event \cite{jz} and sponsored search for perishable goods \cite{tunu} also link advertising to price decisions. We vary the scale of a precommitted campaign and ask how many times the optimal initial pricing decision can change. The upper bound uses a classical zero count \cite{aldaz}. The construction must also satisfy the restrictions imposed by probabilities and prices.

Rollover and shelf allocation have been studied under capacity and sequencing constraints \cite{schwarz,gilland}. The scheduling of social media posts poses a related identification problem \cite{valkonen}. Household exposure models \cite{abe} motivate the use of distinct contact rates. Our reach calculation is prospective, conditional on specified contact rates. For a terminal shelf target, the last common point of feasible trajectories is related to the branch time of \cite{elango}. Joint sensing and motion are studied in \cite{siah}. Moving targets with sequential retention guarantees are treated in \cite{siahnew}. Here we identify the minimum terminal loss with a Bayes risk at the branching time under exogenous observation. The comparative statics of markdown dates use the interval dominance principle of \cite{quah}.

Advance booking can improve inventory decisions \cite{tang}, change competition \cite{mcc} and reveal information about later sales \cite{hui}. Pricing, information, advance demand and reservation rules interact in \cite{li,du,gozer}. Boyac{\i} and \"Ozer \cite{boy} study when to stop gathering commitments and set capacity. Here the deadline follows from feasible actions and the seller chooses which dates to sample before it.

Our comparison uses Blackwell's order \cite{blackwell}. In \cite{kut} an observation window is optimized for parameter estimation. The likelihood-ratio tails in our solution have antecedents in censoring sensors \cite{rago,app} and quickest change detection \cite[Theorem~III.4]{ren}. In particular, \cite[p.~1364, following (9)]{app} discusses preserving silence probabilities in both states. Here the number of rejected points is unobserved. We give a count-preserving argument using the convex order of submeasures \cite{bj} and Poisson marking \cite{lp}. With a single average quota, the additional difficulty is that state-specific counts can change. A one-sided comparison follows from \cite[Corollary~5.2(i)]{bp}. We supply a constructive simulation and a converse for the two-sided problem. The latter identifies the precise conflict between the two tails and characterizes every maximal experiment up to equivalence. We use necessary moment inequalities related to \cite{mu,les}, without an asymptotic converse. In the adaptive attention problem of \cite[Proposition~6, p.~22 of v1]{che}, the preferred experiment depends on beliefs and continuation payoffs. Here the comparison must hold for every decision problem. The finite-menu application uses the risk representations of \cite{reid,oliv}.

\section*{Scope of the evidence}
The earlier manuscript is identified in the bibliography by its date. Its reported monitoring, market and retrospective exercises are explicitly attributed to it. The numerical results in the numbered tables here have been calculated for this monograph. The discussion of prior research distinguishes applications of established comparison results from the constructions and converses proved below.

\bookpart{1}{Learning and supply}
\chapter{Learning the size and peak of a finite wave}\label{ch:learn}
\opening{How different can two future markets be when they are almost indistinguishable today? The answer depends on the date of observation, the volume and the asymmetry of the wave.}
\section{Products, scenarios and actions}\label{sec:base}

Write $\Lambda(t)$ for expected cumulative requests at the regular price without stockouts and $\lambda=\Lambda'$ for the arrival intensity. We call a wave finite if $\Lambda(-\infty)=0$ and $\Lambda(+\infty)=K<\infty$. One example is
\begin{equation}\label{eq:rich}
 \Lambda(t)=K\bigl(1+\theta e^{-\theta r(t-t_*)}\bigr)^{-1/\theta},
 \qquad \lambda(t)=r\Lambda(t)\bigl[1-(\Lambda(t)/K)^\theta\bigr],
\end{equation}
where $r,\theta>0$. The logistic case has $\theta=1$. Differentiating the intensity with respect to the cumulative volume gives a peak at $t_*$, when the fraction of total expected requests already accounted for is $(1+\theta)^{-1/\theta}$. Far before the peak,
\[
 \Lambda(t)\sim K\theta^{-1/\theta}e^{-rt_*}e^{rt}.
\]
Thus a higher volume and a later peak can yield nearly identical early data. In Section~\ref{sec:exp} two logistic waves share the same leading term.

Products $H$ and $C$ are simultaneously available. At the start of the campaign, $H$ has a high and declining rate and $C$ a low and growing rate. By contrast, scenarios $i=0,1$ are mutually exclusive states, each potentially specifying both products. Their prior probabilities $w_i$ are positive and sum to one. The information available at $t$ is $\F_t$ and $\pi_t=\Prb(i=1\mid\F_t)$. A pulse without a replacement product is treated separately.

If a fixed action $j$ has expected net receipts $G_{ij}$ conditional on the state, unchanged by further conditioning on the observed signal, the value at belief $\pi$ for a finite set of actions is
\begin{equation}\label{eq:envelope}
 U(\pi)=\max_j\{(1-\pi)G_{0j}+\pi G_{1j}\}.
\end{equation}
The value of being free to change the decision is $\E U(\pi_t)-U(w_1)\ge0$, by convexity and $\E\pi_t=w_1$. It vanishes when the same action is optimal throughout the attainable beliefs. A seller facing binding deliveries may also need to track the observed commitments.

\section{Shape, turning points and the observation clock}
A total volume is meaningful only after fixing what is counted. We count requests arriving at an unconstrained seller. A point process is a model of timing. A particular diffusion mechanism is an additional assumption. For example, the innovation and imitation terms in Bass \cite{bass} describe how adoption can spread, whereas fitting a sigmoid to cumulative sales alone cannot establish that one buyer influenced another. The distinction matters when forecasting a campaign that will itself change the rate.

Use $u=r(t-t_*)$, $z=e^{\theta u}/(e^{\theta u}+\theta)$, $Z=z^{1/\theta}$ and $g=Z'$. Thus $\Lambda=KZ$ and $\lambda=rK g$. The scale of time is $1/r$ and $t_*$ is a calendar date. We first recover the characteristic points from \cite{bns}, then use the exact saturation correction to sharpen the early detection bound.

\begin{prop}[Geometry of the rate]\label{prop:geometry}
The growth rate $\gamma(t)=\dd\log\lambda(t)/\dd t$ of the arrival intensity falls strictly from $r$ to $-\theta r$. The peak and the curvature at the peak satisfy
\[
 \gamma(t)=r[1-(1+\theta)z],\quad
 \frac{\lambda(t_*)}{\Lambda(t_*)}=\frac{r\theta}{1+\theta},
 \qquad
 \frac{\lambda''(t_*)}{\lambda(t_*)}=-\frac{\theta^2r^2}{1+\theta}.
\]
The two inflection dates of the intensity have coordinates
\[
 z_\pm=\frac{(2+\theta)(1+\theta)\pm\theta\sqrt{(1+\theta)(5+\theta)}}
              {2(1+\theta)(1+2\theta)},\qquad
 u_\pm=\frac1{\theta}\log\frac{\theta z_\pm}{1-z_\pm}.
\]
\end{prop}
\begin{proof}
Differentiating in $u$ gives $z'=\theta z(1-z)$ and $g=Z(1-z)$. Hence $(\log g)'=1-(1+\theta)z$, strictly decreasing through zero at $z=1/(1+\theta)$. Its derivative there gives the curvature. Dividing $g''$ by $g$ gives
$1-(2+\theta)(1+\theta)z+(1+\theta)(1+2\theta)z^2$.
This is positive at zero and one and negative at the peak. Solving the quadratic and inverting $z$ proves the formulas.
\end{proof}

A seller who knows $r$ and the peak date can recover $\theta$ from the ratio $q=\lambda(t_*)/\Lambda(t_*)$ as $q/(r-q)$. A constant fraction of unrecorded requests cancels from this ratio. It does not cancel from the estimate of total volume. For $\theta=1$ the left inflection precedes the peak by $\log(2+\sqrt 3)/r$. For $\theta=1/2$ and $2$ the corresponding distances are about $2.318/r$ and $0.783/r$. A trigger tied to inflection has a very different lead across these markets.

At fixed $u$, the limit as $\theta\downarrow0$ of $Z$ is the constant $e^{-1}$. A nondegenerate Gompertz curve appears if $v=\theta u$ is kept fixed. Then $(1+\theta e^{-v})^{-1/\theta}\to\exp(-e^{-v})$. Treating the two time scales as interchangeable would give incorrect lead times near this endpoint.

\section{What counts, dates and silence identify}
\subsection{Two sampling schemes}
Consider a fixed interval $[t_0,t]$. Under a Poisson model let the intensity be $K f_\psi$ where $\psi=(r,\theta,t_*)$ and $f_\psi=r g(r(\,\cdot\,-t_*))$. Put $W_\psi=\int_{t_0}^t f_\psi$. As an alternative, suppose each of $M$ independent buyers purchases at most once with the same possibly defective date distribution, proportional on the interval to $f_\psi$. The second model caps realized total demand. In the first model even a finite wave has an unbounded total count.

\begin{prop}[Conditional date law and removal of scale]
\label{prop:dates}
Conditional on an event count $n$ of positive probability in a window with $W_\psi>0$, the event times in uniformly random order are independent draws from the density $f_\psi/W_\psi$ in either model. Under the Poisson law and a gamma prior for $K$ with shape $a$ and rate $b$ independent of $\psi$, the marginal posterior density of $\psi$ is proportional to
\begin{equation}\label{eq:marginal}
 p(\psi)\frac{\prod_{i=1}^{n} f_\psi(T_i)}
                 {(b+W_\psi)^{a+n}}.
\end{equation}
Conditional on the shape, the volume has posterior $\operatorname{Gamma}(a+n,b+W_\psi)$.
\end{prop}
\begin{proof}
In the finite population model condition on the identities of the buyers who purchase in the interval. The normalized density is common to all identities, so averaging over their identities changes nothing. For the Poisson process the ordered likelihood is $e^{-KW_\psi}K^n\prod_i f_\psi(T_i)$. Divide by the probability of $n$ and randomize the order to obtain the independent date law. Multiplying the original likelihood by $K^{a-1}e^{-bK}$ and integrating yields \eqref{eq:marginal}.
\end{proof}
For interval counts replace the product by $\prod_j w_j^{n_j}$ where $w_j$ is the integral of $f_\psi$ over the cell. The multinomial law conditional on the total follows directly. With the formal scale prior $\dd K/K$ the shape factor is $W_\psi^{-n}$ if $n\ge1$ and the resulting shape weights must still be normalizable. At $n=0$ the scale integral diverges at zero. A proper gamma prior retains the information contained in silence. The upper endpoint of $W_\psi$ is the current observation time, even when the most recent order occurred much earlier.

Heterogeneity can destroy this reduction. With two buyers having probabilities $p_1,p_2$ of buying in the interval and unconditional date densities $f_1,f_2$ there, the density conditional on exactly one purchase is proportional to $f_1(1-p_2)+f_2(1-p_1)$. Normalizing $f_1+f_2$ generally gives a different prediction. Conditional on both buyers purchasing, dates labeled by buyer can have different laws. Randomizing their order gives identical marginals but need not give independence. If the two conditional laws assign probabilities $a$ and $b$ to a date interval, the covariance of the two membership indicators after randomization is $ab-[(a+b)/2]^2=-(a-b)^2/4$.

\subsection{Forecasts for the next delivery}
Let $w$ be the share of the profile in a disjoint future cell. Write $a'=a+n$ and $b'=b+W_\psi$. Mixing a Poisson law of mean $Kw$ over the conditional posterior yields
\begin{equation}\label{eq:nb}
 p_j=\frac{\Gamma(a'+j)}{\Gamma(a')j!}
       \left(\frac{b'}{b'+w}\right)^{a'}
       \left(\frac{w}{b'+w}\right)^j,\qquad j\ge0 .
\end{equation}
Thus a forecast for the quantity $N^\alpha$, $0<\alpha<1$, in Chapter~\ref{ch:supply} can be computed without evaluating a nonlinear correction at one fitted intensity. Sum $j^\alpha p_j$ and then average over posterior shapes. For $w>0$ the recurrence has ratio $p_{j+1}/p_j=(a'+j)w/[(j+1)(b'+w)]$. For $j\ge J\ge1$ a bound on the ratio of successive weighted terms is
\[
 q_J=(1+1/J)^\alpha
 \max\{1,(a'+J)/(1+J)\}\frac{w}{b'+w}.
\]
Once $q_J<1$ the sum from $J$ onwards is at most $J^\alpha p_J/(1-q_J)$. This gives a direct stopping rule. When $w=0$, future demand in the cell vanishes.

\subsection{Why missing the last interval matters}
The following two observations adapt Propositions~8 and~9 of \cite{bns}.
On $\{T_i<\infty\}$ the conditional probability of observing no further point for a fixed Poisson wave is $\exp[-(K-\Lambda(T_i))]>0$. Taking $T_{i+1}=\infty$ in that event, the next waiting time has infinite conditional mean. Regressing only completed intervals also selects on observing another event.

For counts $X_j$ of mean $\mu_j$ use the weighted estimating equation associated with conditional least squares \cite{klimko}. At an interior fixed point of inverse-mean reweighting, with weights held fixed during each fit, the equation is
\[
 \sum_j(X_j-\mu_j)\nabla\log \mu_j
 =\sum_j X_j\nabla\log\mu_j-\nabla\{\Lambda(t)-\Lambda(t_0)\}=0 .
\]
This is the Poisson score equation. At a constrained boundary the gradient identity still holds, but the optimality conditions involve feasible directions and the score need not vanish. On a compact interval with positive continuous intensity and continuous parameter derivatives, the event term $\sum_j X_j\nabla\log\mu_j$ on the right converges almost surely to $\sum_i\nabla\log\lambda(T_i)$ as the mesh tends to zero. There are finitely many distinct events almost surely, and each cell ratio of integrated derivative to integrated intensity converges to the pointwise ratio. The full score retains the term $-\nabla\{\Lambda(t)-\Lambda(t_0)\}$, which also accounts for the time from the last event to the end of observation.

\section{How early can a finite wave be distinguished?}
\subsection{A sharp exponential approximation}
Throughout this section the data consist of the entire Poisson history on $(-\infty,t]$, with a fixed calendar cutoff $t$. Structural identifiability from an exact curve and practical estimation from a partial record are distinct questions \cite{sandberg,liyanage}. The results below concern the latter.
Let $P$ denote the wave law through a fixed observation date and $P_e$ the law of its early exponential approximation $\lambda_e(t)=rK\theta^{-1/\theta}e^u$. Both are probability laws on histories, even though the exponential approximation would have infinite future volume. Define $\mathrm{KL}(P\Vert P_e)=\E_P\log(\mathrm dP/\mathrm dP_e)$.

\begin{theorem}[Early separation from exponential growth]\label{th:detect}
For every $\theta>0$,
\begin{equation}\label{eq:sharpKL}
 \mathrm{KL}(P\Vert P_e)\le C_\theta K e^{(1+2\theta)u},\qquad
 C_\theta=\frac{(1+\theta)^2}{2(1+2\theta)\theta^{4+1/\theta}} .
\end{equation}
For fixed shape, the ratio of the two sides tends to one as $u\to-\infty$. For the sum of the two error probabilities to be at most $1/2$, it is necessary that
\[
 u\ge -\frac{\log(2 C_\theta K)}{1+2\theta}.
\]
\end{theorem}
\begin{proof}
With $v=r(s-t_*)$, the exact log ratio is
\[
 \psi(v)=-(1+1/\theta)\log(1+e^{\theta v}/\theta).
\]
In particular $0\le-\psi(v)\le(1+\theta)e^{\theta v}/\theta^2$. The Poisson likelihood identity \cite{les} gives the divergence as
$K\theta^{-1/\theta}\int_{-\infty}^u e^v F(\psi(v))\dd v$,
where $F(x)=xe^x-e^x+1$. For $x\le0$, $F(x)=\int_x^0(-y)e^y\dd y\le x^2/2$. Integrating proves the bound. Moreover $\psi(v)/e^{\theta v}\to-(1+\theta)/\theta^2$ and $F(x)/x^2\to1/2$ at zero. The relative errors are uniformly small for $v\le u$ as $u\to-\infty$, which establishes the claimed asymptotic equivalence. The total variation distance is at most $\sqrt{\mathrm{KL}/2}$ by Pinsker's inequality, and the sum of errors is at least one minus this distance.
\end{proof}
This replaces the numerator $(2+\theta)^2$ of the earlier bound in \cite{bns} by $(1+\theta)^2$ and gives an analytic leading constant. For $\theta=1$ the necessary dates are $u\ge-2.3985$ at $K=1000$ and $u\ge-3.3971$ at $K=20\,000$. At $u=-4$ and $K=1000$ direct integration gives $0.003968$ against an upper bound of about $0.004096$. This lower bound on observation time gives no guarantee of detection. Nuisance parameter fitting, repeated inspection and imperfect records all matter for the actual date of a decision.

For the shorter record $(t-\Delta,t]$ with fixed $\Delta>0$, the upper bound remains valid by restriction. The leading term is multiplied by $1-e^{-(1+2\theta)r\Delta}$, since the divergence on that interval is the difference of the two full-history divergences. The same factor applies to the next comparison.

\subsection{Two finite volumes with one early trajectory}
An exponential alternative by itself gives no lower bound for confusing two finite volumes. The following comparison keeps both hypotheses inside the parametric family. For $b>1$ let the second wave have volume $bK$ and peak $t_*+(\log b)/r$ with the other parameters unchanged. Its dimensionless time is $u-\log b$ and its early exponential approximation is identical to the first one.

\begin{cor}[A finite pair]\label{cor:pair}
Let $P_1,P_2$ be the observed laws of these two finite waves. Then
\[
 \mathrm{KL}(P_1\Vert P_2)\le
 C_\theta K(1-b^{-\theta})^2 e^{(1+2\theta)u},
\]
again with asymptotic ratio one. The larger of the two expected absolute log-volume errors of any positive estimator is at least
\[
 \frac{\log b}{2}\left(1-\sqrt{\mathrm{KL}(P_1\Vert P_2)/2}\right)_+ .
\]
\end{cor}
\begin{proof}
With $x=e^{\theta v}/\theta$, the absolute log ratio of intensities is $(1+1/\theta)[\log(1+x)-\log(1+b^{-\theta}x)]\le(1+1/\theta)(1-b^{-\theta})x$. The first intensity is smaller, and the second is bounded by the common exponential tangent. Repeat the preceding integral argument, noting that both comparisons are asymptotic equalities at the left endpoint. For any reported log volume the two absolute errors sum to at least $\log b$. Integrate against the smaller of the two densities with respect to their sum, divide by two and apply Pinsker's inequality.
\end{proof}
The same bound applies if the loss is $r$ times absolute peak-date error. The log ratio of volumes equals the distance in dimensionless peak dates. In Chapter~\ref{ch:applications} we use precisely this pair with $b=4$ and $\theta=1$. The bound concerns statistical resolution in a finite history. Distinct analytic curves can still be mathematically identifiable from an exact noise-free curve on an open interval.

\topic{A comparison in event counts}
Let $M=K\theta^{-1/\theta}e^u$ be the expected count under the common exponential approximation. Substitution in Corollary~\ref{cor:pair} gives
\[
 \mathrm{KL}(P_1\Vert P_2)\le
 \frac{(1+\theta)^2(1-b^{-\theta})^2}{2(1+2\theta)\theta^2}
 \frac{M^{1+2\theta}}{K^{2\theta}}.
\]
At fixed $b>1$ and $\theta>0$, if $K\to\infty$ and $M=o(K^{2\theta/(1+2\theta)})$, total variation tends to zero. At $\theta=1$ the exponent is $2/3$. Baek et al.~\cite[Theorems~3.3--3.4 in the open version]{baek} obtain the related $N^{2/3}$ scale for estimating population size in Bass and SIR models. They stop after a fixed number of events of an endogenous diffusion and study relative squared error for unbiased estimators. Here $M$ is an expected count at a fixed time, and the two-point lower bound applies to any positive volume estimator. Agrawal et al.~\cite[Lemma~E.3]{azy} also compare early histories by relative entropy, varying imitation at a known market size. The sharp leading term here concerns divergence. A matching upper bound on estimation risk would require an estimator and a separate argument.
\section{How precision changes around the peak}
Use local coordinates $(\log K,\log r,\log\theta,r_0t_*)$ where $r_0$ is fixed at the evaluation rate. This choice matters. If $rt_*$ is held fixed as $r$ changes, the rate score contains an additional time-origin term. Keeping the physical peak date fixed instead makes its interpretation invariant to the calendar origin. Put $s(v)=1-(1+\theta)z(v)$. The score of a single intensity contribution and the expected information are
\[
 S(v)=
 \begin{pmatrix}
 1\\1+v s(v)\\-\log Z(v)+s(v)(v-1/\theta)\\-s(v)
 \end{pmatrix},
 \qquad I(u)=K\int_{-\infty}^u g(v)S(v)S(v)^\top\dd v .
\]
Indeed $\partial\log z/\partial\log\theta=(1-z)(\theta v-1)$, yielding the third component by differentiating $g=Z(1-z)$. The covariance formula for independent Poisson increments gives the integral. The diagonal $I_{jj}$ assumes that the other components are known. With nuisance parameters the local precision is the Schur complement $1/(I^{-1})_{jj}$ when $I$ is invertible. This follows by minimizing the squared norm of the score residual after projection onto the other three scores.

\begin{table}[H]\centering
\caption{Local precision at $K=1000$. Columns $u_-$ through Peak $+2$ give $\sqrt{(I^{-1})_{11}}$ for log volume. Offsets $+1,+2$ are in units of $1/r$ after the peak. The last two give information about the scaled peak date at the left inflection, first with nuisance parameters fixed and then with them estimated.}\label{tab:fisher}
\small\begin{tabular*}{.98\linewidth}{@{\extracolsep{\fill}}rrrrrrr@{}}
\toprule
 & \multicolumn{4}{c}{Log-volume error scale} & \multicolumn{2}{c}{Peak-date information}\\\cmidrule(lr){2-5}\cmidrule(l){6-7}
$\theta$ & $u_-$ & Peak & Peak $+1$ & Peak $+2$ & Known & Profiled\\\midrule
0.5&4.1521&0.4422&0.1973&0.0999&58.8970&0.01250\\
1&4.4647&0.4673&0.1105&0.0450&134.5917&0.02415\\
2&5.9697&0.5423&0.0492&0.0322&254.2455&0.02416\\
\bottomrule
\end{tabular*}
\end{table}
At the logistic inflection the ratio of the two peak information measures exceeds 5500. A known shape and scale give a misleading impression of how well a seller can locate a turning point on a new product. Conversely a seller with reliable historical knowledge can gain substantially from it. Whole-wave information for log volume is $K$ because the total count is Poisson of mean $K$ and the date law conditional on it is independent of $K$. With a different $K$, the error scales in Table~\ref{tab:fisher} multiply by $\sqrt{1000/K}$. For example, at $K=20\,000$ the logistic peak value falls to about $0.1045$.

Figure~\ref{fig:learning} places the error curves on the same clock as the normalized intensities.
\fig{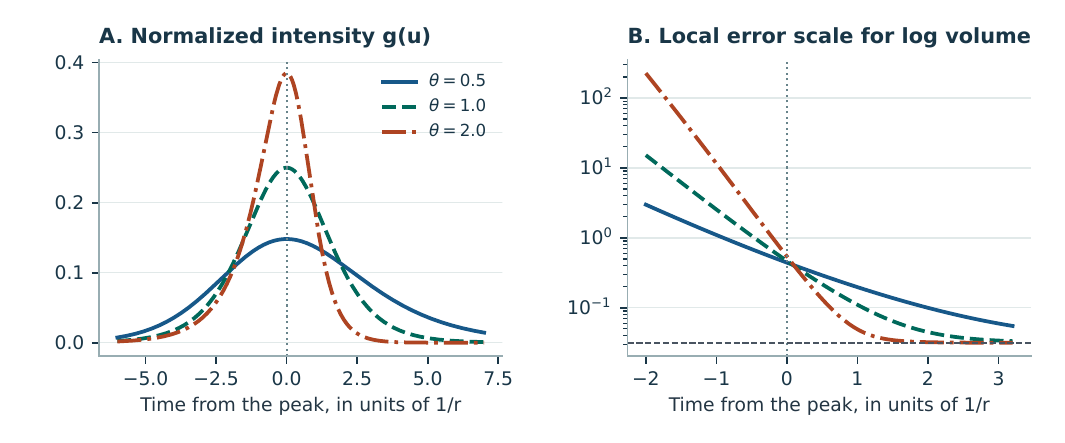}{Panel A shows $g(u)=\lambda(t)/(rK)$ for three shapes. Panel B shows the square root of the inverse information entry for log volume at $K=1000$, with a logarithmic vertical scale. The horizontal dashed line is the whole-wave limit.}{fig:learning}
The table recomputes the integral on a longer left tail than in \cite{bns}. Near the inflection the inverse is sensitive to truncation. We integrated from $-95$ and compared with 1200-node Gauss quadrature and a pseudoinverse of the weighted score matrix. These are local asymptotic measures. A likelihood with a second distant mode can give very different finite-sample error.

\section{A sequential monitoring protocol}
Before releasing a finite-wave volume estimate, the analyst has to decide whether curvature is visible at all. For a monitoring horizon $H$, fit the exponential and finite-wave models at each prespecified inspection, using identical exposure records. Let $\ell_e(n)$ and $\ell_f(n)$ be the maximized log likelihoods through the $n$th inspection. The statistic is $T_n=2[\ell_f(n)-\ell_e(n)]$. Use the supremum if an exponential is attained only as a boundary limit. A finite optimizer with a restricted domain can give a negative difference, in which case taking the positive part is harmless for a positive threshold.

Two pitfalls affect calibration. The shape and peak date are not identified in the limiting exponential model. The usual regular likelihood ratio argument therefore lacks its standard hypotheses \cite{davies,hansen}. The analyst also inspects a sequence of dependent fits. A test calibrated for one look need not control the probability of at least one early release.

\topic{Implementation}
Fix the start rule, admissible parameter ranges, maximum horizon, rounding of dates and treatment of empty cells. Generate entire paths under the null with the same exposure and refit both models at every eligible look. Save each path maximum, including failed fits under a prespecified fallback rule. The empirical quantile of these maxima calibrates that simulation design. Under a fully specified null, if the observed path and all simulated paths are jointly exchangeable, the rank-based $p$-value
\[
 p=\frac{1+\#\{j:\max_n T_n^{(j)}\ge\max_n T_n^{\rm obs}\}}{B_{\rm sim}+1}
\]
is conservative by symmetry of ranks, including ties. Estimating the null parameters from the monitored path breaks this direct argument. A plug-in bootstrap requires a separate size study over the relevant parameter range.

\topic{Evidence from the earlier study}
The September manuscript \cite[Tables~4--5]{bns} reported 500 null paths per setting with initial rate $0.5$ and monitoring after 20 events. For growth rates $0.12$, $0.20$ and $0.30$ per day and horizons 45, 35 and 25 days, respectively, the reported 5\% thresholds were $10.87$, $10.81$ and $9.38$. At a fixed cutoff $9.21$ the reported frequencies of at least one false release were $9.6\%$, $8.6\%$ and $5.6\%$. These are historical simulation summaries. They cannot be transferred unchanged to a different inspection policy.

For a logistic profile, that study reported median release at $u=-0.33$ for $K=1000$ and $u=-1.49$ for $K=20\,000$. For $\theta=2$ the medians were $0.13$ and $-0.59$. Earlier detection of shape change need not give a precise volume or tell the seller whether the peak has passed. A normalized profile likelihood over candidate dates is a useful diagnostic for competing modes. It becomes a posterior probability only with a specified prior and a valid integration or approximation over nuisance parameters.

\topic{External validity}
Section~6 of \cite{bns} also aligned 67 completed first waves of reported COVID-19 cases by an ex post peak, with a time scale fitted to the complete series. Such alignment can describe errors retrospectively. It conditions on observing a completed wave and uses a clock unavailable at the decision date. It cannot validate the economics of a retail order. For an operational test, enroll all eligible launches at their actual start, retain weak and unfinished launches, freeze an as-of data extract at every decision date and score both forecasts and resulting orders on a later period. Keep forecast evaluation separate from the ex post plot by phase.
\FloatBarrier
\chapter{What a supply lead time costs}\label{ch:supply}
\opening{A supplier can forecast the right total volume and still incur a loss if production is committed too early. This chapter separates the welfare cost of committing supply early from the loss due to a misspecified forecast. It also measures the private value of a later decision.}

\section{Market clearing when production is committed}
Consider delivery on date $j$ and an order placed on date $k=j-L$. Past observations form the information set $\mathcal G=\F_k$. Market demand is summarized by a nonnegative integrable shifter $D=D_j$ with positive mean. Inverse demand at aggregate delivery $q>0$ is
\[
 p(q,D)=D^\alpha q^{-\alpha},\qquad \alpha=1/\varepsilon\in(0,1).
\]
Here $\varepsilon$ is price elasticity in absolute value. Goods cannot be carried forward. The cost per unit is $c>0$ paid in delivery-date money. If no units are supplied take revenue to be zero. Unlike the backward-looking price rule in a classical cobweb model \cite{ezekiel}, the competitive benchmark uses the conditional distribution at the order date. The result below puts the benchmark of \cite{bns} in a form that also handles zero counts.

The next statement combines Proposition~5, Theorem~2 and Corollary~1 of \cite{bns} and treats zero demand explicitly.
\begin{theorem}[Supply, welfare and incidence]\label{th:surplus}
Write $m_\mathcal G=\E[D^\alpha\mid\mathcal G]$. The competitive aggregate supply at zero conditional expected profit on the active market is
\[
 S_\mathcal G=c^{-\varepsilon}m_\mathcal G^{1/\alpha}.
\]
It maximizes conditional expected total surplus among nonnegative quantities measurable at the order date. The loss relative to full foresight is
\begin{equation}\label{eq:welfare}
 \ell(\mathcal G)=\frac{c^{1-\varepsilon}}{\varepsilon-1}
 \left(\E[D\mid\mathcal G]-m_\mathcal G^{1/\alpha}\right).
\end{equation}
It vanishes almost surely exactly when $D$ is already $\mathcal G$-measurable up to null events. The expected shortfall falls on consumers under these trading assumptions.
\end{theorem}
\begin{proof}
Integrating inverse demand and subtracting cost gives
$W(q,D)=D^\alpha q^{1-\alpha}/(1-\alpha)-cq$, continuous at zero. For $m_\mathcal G>0$ its conditional expectation is strictly concave with derivative $m_\mathcal G q^{-\alpha}-c$, which is also the expected price margin for a price taker. Its zero gives $S_\mathcal G$. On the complementary event demand vanishes almost surely and zero is optimal. Substitution gives conditional optimized surplus $cS_\mathcal G/(\varepsilon-1)$. Full foresight gives $c^{1-\varepsilon}D/(\varepsilon-1)$. Subtract and apply strict concavity of $x^\alpha$ for the equality case. Producer profit has zero conditional expectation for the selected supply and is zero with full foresight. Subtracting these profits from the two welfare values proves the incidence statement.
\end{proof}
In particular the price-taking supplier needs a conditional fractional moment. Using the conditional mean of demand as a plug-in forecast of volume generally supplies too much. This distinction persists even if the posterior mean is an excellent estimator in squared error.

\section{A decomposition of delay and model error}
For nested information sets $\mathcal G\subseteq\mathcal H$, the earlier supplier forgoes the refinement from $\mathcal G$ to $\mathcal H$. Put $h(x)=x^{1/\alpha}$ and $C=c^{1-\varepsilon}/(\varepsilon-1)$. Let $\tilde q$ be any integrable nonnegative order chosen with $\mathcal G$, for instance an order based on extrapolating recent sales. Define $B_h(x,y)=h(x)-h(y)-h'(y)(x-y)$ for $x,y\ge0$.

By direct expansion, the realized loss at any quantity $q$ is
\[
 W(c^{-\varepsilon}D,D)-W(q,D)=C B_h(D^\alpha,c q^\alpha).
\]
Thus the decomposition below is a repeated application of the conditional-mean identity for Bregman losses \cite{bgw}. The final term covers any departure from the optimal order, including a decision error under a correct forecast.

\begin{prop}[Two sources of avoidable loss]\label{prop:timing}
The expected loss relative to full foresight is the sum
\begin{equation}\label{eq:splitloss}
 \E\ell(\mathcal H)+C\E B_h(m_\mathcal H,m_\mathcal G)
 +\E[W(S_\mathcal G,D)-W(\tilde q,D)].
\end{equation}
All three terms are nonnegative. At $\varepsilon=2$ this reduces to
\begin{equation}\label{eq:sqrt}
 \frac1c\left(\E\operatorname{Var}(\sqrt D\mid\mathcal H)
       +\E(m_\mathcal H-m_\mathcal G)^2
       +\E(c\sqrt{\tilde q}-m_\mathcal G)^2\right).
\end{equation}
\end{prop}
\begin{proof}
Insert the optimized surplus at both dates. Since $\E[m_\mathcal H\mid\mathcal G]=m_\mathcal G$, the linear term in $B_h$ has zero mean. Conditional Jensen bounds $\E h(m_\mathcal H)$ by $\E D$ and the derivative term is integrable by H\"older's inequality. Convexity of $h$ and the conditional optimum prove nonnegativity. At elasticity two, full-foresight surplus less realized surplus for any $q$ is $(\sqrt D-c\sqrt q)^2/c$. Two successive conditional projections give \eqref{eq:sqrt}.
\end{proof}
At a fixed delivery date, a longer lead time discards information and weakly raises the correctly optimized expected loss. Equality between the two optimal risks holds precisely when the conditional fractional moment does not change. A signal can change the posterior and still leave this particular decision unchanged. There is no general monotonicity result for a policy that also changes its model or treats a longer horizon as a reason to use a different forecast.

\subsection{Which day of delay is expensive?}
Let $\F_s$ be the sales record through integer day $s$. For fixed $j$, the sequence $M_s=\E[D_j^\alpha\mid\F_s]$ is a martingale. The benefit of replacing a lead of $L$ days by $L-1$ days is exactly
\[
 C\,\E B_h(M_{j-L+1},M_{j-L}).
\]
At $\varepsilon=2$ it is the mean squared revision to the forecast of $\sqrt{D_j}$ divided by $c$. The expression can be summed across dates, using discounts to a common accounting date if needed. The value of one day is highest where it changes an economically relevant forecast most. Calendar proximity to the peak alone does not rank these revisions.

\subsection{Lognormal demand as a local approximation}
We use the lognormal calculation and the variance approximation in \cite[Lemma~1 and (11)]{bns}.
If $\log D$ conditional on $\mathcal G$ is normal with variance $s^2$, the lognormal moments give
\[
 \frac{\ell(\mathcal G)}{C\E[D\mid\mathcal G]}=
 1-\exp[-(1-\alpha)s^2/2].
\]
For small $s^2$ the absolute loss is approximately $c^{1-\varepsilon}\E[D\mid\mathcal G]s^2/(2\varepsilon)$. This calculation concerns lognormal demand. Count demand with a positive mass at zero requires a different law, such as \eqref{eq:nb}.

To illustrate one source of forecast uncertainty, suppose the demand shifter is proportional to the delivery-date intensity with a known positive factor. We can then approximate the conditional variance of log demand by expanding $\log\lambda(k+L)$ around $k$. Set $X_0=\log\lambda(k)$, $X_1=\gamma(k)$ and $X_2=\gamma'(k)$. Let $V_i$ and $C_{ij}$ be their conditional variances and covariances. The variance of the quadratic approximation $X_0+LX_1+L^2X_2/2$ is
\[
 V_0+2LC_{01}+L^2(V_1+C_{02})+L^3 C_{12}+L^4 V_2/4.
\]
If $|\gamma''|\le A$ uniformly on the horizon for all remaining scenarios, the omitted log term has absolute value at most $AL^3/6$. By the triangle inequality for centered random variables the same bound applies to the change in conditional standard deviation. At horizons comparable with $1/r$ the approximation can be poor near the peak. The exact welfare formula has no such expansion error.

\section{Why losses can appear after the peak}
A seller can lose on deliveries made after the peak even when every order was optimal when placed. To see the restriction imposed by rational expectations, let $\Pi=(p(S_\mathcal G,D)-c)S_\mathcal G$ on the active market and zero elsewhere. For each observable event $A\in\mathcal G$, $\E[\Pi\one_A]=0$. The event that the market has peaked by delivery may only be known afterwards.

The next result restates the timing comparison in \cite[Theorem~4 and Lemma~2]{bns}.
\begin{prop}[Ex post timing of profits]\label{prop:profit}
Let $B=\{t_*\le j\}$ and $h_j(s)=\E[D^\alpha\mid\mathcal G,t_*=s]$. On the active market,
\[
 \E[\Pi\one_B\mid\mathcal G]=
 \frac{cS_\mathcal G}{m_\mathcal G}
 \operatorname{Cov}\big(h_j(t_*),\one_B\mid\mathcal G\big).
\]
If this covariance is nonpositive then the expected post-peak contribution is nonpositive and the pre-peak contribution is its opposite. This conclusion holds in particular if $h_j$ is nondecreasing.
\end{prop}
\begin{proof}
Substitute the supply formula to write $\Pi=cS_\mathcal G(D^\alpha/m_\mathcal G-1)$. Condition on the peak date inside the expectation. The indicator is a decreasing function of $t_*$. Its covariance with an increasing function of $t_*$ is nonpositive, as seen by taking two conditionally independent copies and multiplying the two differences. Finally $\E[\Pi\mid\mathcal G]=0$.
\end{proof}
If shape and growth are known and the current intensity $\lambda(k)$ is observed exactly, the prediction of later intensity, conditional on the peak date $s$, is $\lambda(k)\exp(\int_k^j\gamma(t;s)\dd t)$. Proposition~\ref{prop:geometry} implies that $\gamma(t;s)$ increases with $s$. The same ordering applies to the integral over a future day. A Poisson count increases stochastically with its mean by independent superposition, so its fractional moment increases too. This proves a sufficient case.

The condition can fail. Suppose the only two possibilities are a large wave already past its peak with $D=9$ and a smaller wave yet to peak with $D=1$. At equal probabilities, $\alpha=1/2$ and $c=1$, the common order is four. The respective prices are $1.5$ and $0.5$. Profits are $2$ and $-2$, reversing the timing pattern while retaining zero expected profit. The sign is a property of the joint posterior over dates, sizes and shapes.

\subsection{The private value of a faster decision}
We apply the small-supplier rule in \cite[Proposition~7]{bns} to a later information set and calculate the value of the resulting option.
Let an infinitesimal firm have capacity $Q$ and a later signal $\mathcal H$ containing the market information. Assume the market supplies a positive quantity $S$ known to the firm and unaffected by its action. The firm chooses production in $[0,Q]$. Its expected profit conditional on the signal is linear in production. It uses full capacity when $S^{-\alpha}\E[D^\alpha\mid\mathcal H]>c$, zero when the reverse inequality holds and any feasible amount at equality. Assuming integrability, the firm's ex ante option value is
\[
 Q\,\E\big(S^{-\alpha}\E[D^\alpha\mid\mathcal H]-c\big)_+.
\]
With common information and the competitive rule this is zero. In the two-state example, learning demand perfectly before delivery earns $Q/4$ if capacity is negligible. The social gain from correcting the entire market order is one. These numbers measure different changes and cannot be added.

\section{A fully specified comparison of lead times}\label{sec:marketexample}
For an exact calculation take equally likely logistic waves
\begin{equation}\label{eq:profiles}
 x=2^{t/7},\qquad\Lambda_0(t)=1000\frac{x}{1+x},\qquad
 \Lambda_1(t)=1000\frac{x}{1+x/4}.
\end{equation}
The observed market history is a Poisson process through date $-L$. The target of supply is the latent regular-price market size on day $[0,1]$, namely $D_i=\Lambda_i(1)-\Lambda_i(0)$ in state $i$. This choice isolates uncertainty about the wave from random individual arrivals. The two values are about $24.7350$ and $65.2587$. The peaks are on days 0 and 14. Classify the first state as at or past peak at delivery. Take $\varepsilon=2,c=1$. If $\pi$ is the posterior probability of the second state,
\[
 S=\big((1-\pi)\sqrt{D_0}+\pi\sqrt{D_1}\big)^2,\qquad
 \ell=(\sqrt{D_1}-\sqrt{D_0})^2\pi(1-\pi).
\]
Without any history expected loss is $5.3560\%$ of expected full-foresight surplus. For a count $n$ we calculate $\pi=p_1(n)/(p_0(n)+p_1(n))$ using the two Poisson probabilities of means $\Lambda_i(-L)$. Sum the losses with weights $(p_0+p_1)/2$. For exact dates we give a separate integral in Appendix~\ref{app:fourier}.

\begin{table}[H]\centering
\caption{Supply for day zero. Losses are percentages of expected full-foresight surplus. Error is the probability of misclassification using counts. The last column gives state~0 profit weighted by its prior probability, in monetary units, under the count-based policy. The other state's contribution offsets it.}\label{tab:lag}
\small\begin{tabular*}{.98\linewidth}{@{\extracolsep{\fill}}rrrrr@{}}
\toprule
Lead (days) & Error (\%) & Loss, counts (\%) & Loss, dates (\%) & State 0 contribution\\\midrule
35&47.4603&5.3344&5.3272&-5.0450\\
28&43.0556&5.1968&5.1457&-4.9142\\
21&31.9695&4.3752&4.1121&-4.1333\\
14&11.5614&1.7899&1.3100&-1.6872\\
7&0.2362&0.0388&0.0091&-0.0365\\
\bottomrule
\end{tabular*}
\end{table}
Shortening the lead from 35 to 28 days saves about $0.18$ percentage points of surplus using dates. Moving from 21 to 14 days saves about $2.80$ points. The calendar value of a week varies even though the cost function and target market stay fixed. A forecast evaluated only by its probability of choosing the wrong scenario misses this variation in the size of revisions.

\section{A controlled experiment with a misspecified prior}
The previous comparison held the target fixed within each of two states. We now allow the delivery count itself to be random and introduce uncertainty about the wave's shape. The purpose is to measure the cost of using a wrong distribution over possible launches while leaving the observation mechanism unchanged.

\subsection{Data generation and policies}
Form a grid of 27 equally likely profiles with the three parameters chosen independently from
\[
 K\in\{1000,2000,4000\},\qquad \theta\in\{0.5,1,2\},
 \qquad t_*\in\{0,7,14\}.
\]
Growth is fixed at $r=(\log 2)/7$. For each profile simulate 600 independent histories, giving 16\,200 histories with a fixed number in each stratum. The first observation counts all events through day $-35$. Subsequent observations are daily counts through day zero. Decisions for each lead time use only the corresponding prefix. The evaluation cell is the following day. It does not enter any forecast.
For replication, use NumPy \texttt{default\_rng} with the seed for the run. Visit strata in increasing lexicographic order of volume, shape and peak date, with date varying fastest. Within a stratum draw successive rows of 36 independent Poisson counts in chronological order, including all cells before taking any prefix.

We compare two ordering policies using the same 27 profiles and exact Poisson likelihood. The first uses the generating weights. The second assigns probabilities $(0.75,0.20,0.05)$ to increasing values of $K$ and independently the same probabilities to increasing peak dates. It keeps equal shape weights. Thus every true scenario remains in its support. The difference is prior belief, with a bias toward smaller and earlier waves. At each date both policies update by the same rule.

Write $\lambda_i^+=\Lambda_i(1)-\Lambda_i(0)$ and $m_i=\E_i\sqrt N$ where $N\sim\Pois(\lambda_i^+)$. Calculate $m_i$ by direct summation through 700. For each profile the omitted contribution is bounded by $\lambda_i^+\Prb_i(N\ge700)$ since $\sqrt n\le n$ for positive integers. The code checks that the probability in this bound is below $10^{-120}$. With posterior weights $\pi_i$ and elasticity two at cost one, the policy orders $y^2$ where $y=\sum_i\pi_i m_i$.

\subsection{Scoring and simulation error}
Conditional on the true profile $i$, the delivery count is independent of the observed history. Integrating out this last count gives the conditional expected loss
\[
 \E_i[(\sqrt N-y)^2\mid\text{history}]=
 \underbrace{\lambda_i^+-m_i^2}_{\text{irreducible count uncertainty}}+
 \underbrace{(m_i-y)^2}_{\text{uncertainty about the wave}}.
\]
We compare the two orders on the same histories. Divide all mean losses by the known mean full-foresight surplus, about $49.4062$, and express the ratios as percentages. With the profile known but the count unknown the loss is $0.5124\%$. A zero lead here means ordering immediately before the target day begins.

For a paired difference measured in percentage points let $s_i^2$ be its sample variance across paths within stratum $i$. The standard error of its mean is $\sqrt{\sum_i s_i^2/(27^2\cdot600)}$ by independence within and across the fixed strata. This is Monte Carlo variation conditional on the design. It does not quantify uncertainty in applying the model to a different population.

\begin{table}[H]\centering
\caption{Prior misspecification with the same observation model. The gap is the tilted loss minus the correct loss. The projection estimate uses squared differences between the two forecasts on the same history.}\label{tab:prior}
\small\begin{tabular*}{.98\linewidth}{@{\extracolsep{\fill}}rrrrrr@{}}
\toprule
Lead (days) & Correct (\%) & Tilted (\%) & Gap (pp) & Paired SE (pp) & Projection (pp)\\\midrule
35&8.37505&10.96119&2.58614&0.05147&2.61777\\
28&4.76791&6.20166&1.43375&0.03683&1.42882\\
21&2.24246&3.33950&1.09705&0.01684&1.07988\\
14&1.41954&2.27504&0.85550&0.01055&0.85693\\
7&0.86270&1.31872&0.45602&0.00633&0.44883\\
0&0.53628&0.55454&0.01826&0.00106&0.01870\\
\bottomrule
\end{tabular*}
\end{table}
Figure~\ref{fig:prior} shows the absolute losses and the additional cost of misspecification.
\fig{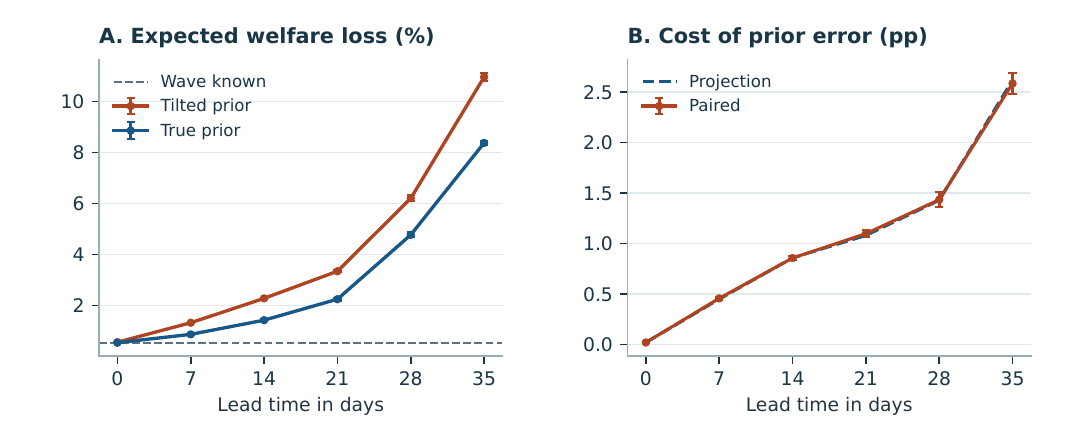}{The same histories evaluated under two priors. The bars are 1.96 simulation standard errors on either side of the estimates. The right panel compares two calculations of the expected difference on the same paths.}{fig:prior}
Let $y$ and $\tilde y$ be the correct and tilted posterior means of $\sqrt N$. The extra realized loss equals $(\tilde y-y)^2+2(y-\sqrt N)(\tilde y-y)$. The cross term has zero expectation under the generating mixture by conditioning on the observed prefix. Thus the average of $(\tilde y-y)^2$ gives a second calculation of the expected penalty. Equality is in expectation. Separate finite-sample estimates differ, as Table~\ref{tab:prior} shows.

\subsection{Comparing two interventions at a common baseline}
At a lead of 21 days, correcting the prior saves about $1.097$ percentage points. Keeping the tilted prior and shortening the lead to 14 days saves about $1.064$ points. With the correct prior the same shortening saves about $0.823$ points. These are three policy comparisons at identical unit costs. The seller should deduct the cost of faster delivery or better training data from the corresponding savings. Adding the first two savings would evaluate neither sequence of interventions correctly, since both start from the same tilted 21-day policy.

The difference between the first two savings is small. If $L_{a,j}$ is the loss under prior $a$ at lead $j$ in percentage points of expected full-foresight surplus, the paired contrast is $L_{\rm tilted,14}-L_{\rm correct,21}$. A positive value favors correcting the prior. On the original 16\,200 histories the contrast is $0.03258$ points with Monte Carlo standard error $0.02680$. Its approximate 95\% interval is $[-0.01995,0.08512]$. The paired standard error in Table~\ref{tab:prior} concerns a different contrast, between priors at a fixed lead.

With 60\,000 new histories per stratum (seed 482961), the contrast is $-0.00215$ points with standard error $0.00267$ and interval $[-0.00739,0.00308]$. Neither run establishes a ranking or equivalence. Keeping the generating distribution fixed, we also changed the assumed weights on both volume and peak date. At $(0.72,0.22,0.06)$ the contrast is $-0.08805$ points, versus $0.07827$ at $(0.78,0.18,0.04)$, on the same 6000 paths per stratum (seed 482961, standard errors $0.00853$ and $0.00860$). The ranking depends on the specified misspecification.

The design makes every commercial type observable in the reference training distribution and excludes changes in product quality and distribution after launch. A newly introduced product class, a campaign starting midway through the wave or stockouts in the measurement period can violate these assumptions. The result is a reproducible comparative exercise, not an estimated effect of replacing a real forecasting system.
\FloatBarrier

\section{What broader simulations can and cannot tell us}
The earlier study \cite[Sections~5.1--5.6]{bns} varied the distribution of wave shapes and volumes over a 180-day horizon. The main design used 2000 simulated waves, peak days 50--70, five growth rates between $0.16$ and $0.25$ per day, shapes $0.5,1,2$ and a gamma volume distribution of mean 20\,000 and coefficient of variation $0.3$. At a normalized lead near $rL=1$, the reported welfare losses were $0.39\%$ for a learner using the generating prior and $2.55\%$ for a diffuse prior. The trend rule had a reported median of $5.92\%$. A median is not directly comparable with the first two means.

The simulation used a correction for the Poisson fractional moment evaluated at a posterior mean intensity. The posterior update for the wave and the calculation of the optimal order are separate steps. Formula~\eqref{eq:nb} permits direct summation for the latter. The earlier reported incidence of nonpositive covariance, $99.96\%$ across 4714 selected posterior states, is conditional on the tested design and selection rule. States within one path are dependent. The explicit two-point example above rules out a distribution-free sign claim. We retain the historical results as context and do not pool them with the newly computed Table~\ref{tab:lag}.

The next decision concerns the ability to act on an improved forecast. A retailer may have its best estimate precisely when the physical time required to use it has run out.
\FloatBarrier
\bookpart{2}{Transitions and isolated pulses}
\chapter{Maintaining audience reach and reallocating shelf space}\label{ch:change}
\opening{An editor can increase the share of a rising topic before it attracts the largest audience. A retailer can move a new collection onto the shelf before margins cross. Both control a share that can change only at a limited rate.}
\section{Resource allocation during a transition}\label{sec:transition}

\subsection{Keeping an audience as topics change}
An editor assigns share $x_j$ of period $j$ to a new topic. Partition users into disjoint groups $g$ of weights $\omega_g$ summing to one. An individual can follow both topics. If all posts concern the outgoing or the new topic, a user in group $g$ has expected contacts $a_{gj}$ or $b_{gj}$, respectively. Under independent Poisson contacts and proportional scaling, expected unique reach in the period is
\begin{equation}\label{eq:reach}
 C_j(x)=\sum_g\omega_g\bigl(1-e^{-a_{gj}(1-x)-b_{gj}x}\bigr).
\end{equation}
Each user exposed to one or both topics counts once. The same user can count again in another period. Continuous shares relax a discrete problem when the number of posts is fixed.

\begin{prop}[Reach under limits on the rate of change]\label{prop:reach}
Let the target be $C_*$ and let $-d_j^-\le x_j-x_{j-1}\le d_j^+$ with $d_j^\pm\ge0$. The sets $I_j=\{x\in[0,1]:C_j(x)\ge C_*\}$ are intervals, possibly empty. From a given $x_0$ it is possible to reach the target in all periods $0,\ldots,n$ exactly when the following recursion never gives an empty set.
\begin{equation}\label{eq:corridor}
 D_0=\{x_0\}\cap I_0,\qquad
 D_j=I_j\cap[\inf D_{j-1}-d_j^-,\,\sup D_{j-1}+d_j^+].
\end{equation}
Stop at the first empty set.
\end{prop}
\begin{proof}
The second derivative of each summand in \eqref{eq:reach} is
$-\omega_g(b_{gj}-a_{gj})^2 e^{-a_{gj}(1-x)-b_{gj}x}\le0$.
The superlevel sets are closed intervals. From any nonempty reachable interval, all shares in its sum with $[-d_j^-,d_j^+]$ can be reached in one step. Intersecting with $I_j$ proves the formula by induction. To recover a plan, choose $x_n\in D_n$ and repeatedly select a predecessor in $D_{j-1}\cap[x_j-d_j^+,x_j+d_j^-]$.
\end{proof}
Take groups of mass $0.38,0.38,0.24$ following only the old topic, only the new one and both. The five period rates for followers of the old topic are $(4,3,2,1,0.5)$, with the reverse sequence for the new topic. A topic that a group does not follow contributes zero. Let $x_0=0.20$ and $C_*=0.63$.
Table~\ref{tab:reach} gives the bounds from the reach target alone. Figure~\ref{fig:reach} compares two paths through these intervals.
\begin{table}[H]\centering
\caption{The first two share columns are the limits of $I_j$ before speed restrictions. The chosen path attains the smallest feasible speed limit. All shares and reach are percentages.}\label{tab:reach}
\small\setlength{\tabcolsep}{3pt}
\begin{tabular*}{.98\linewidth}{@{\extracolsep{\fill}}crrrr@{}}
\toprule
Period & Minimum & Maximum & Chosen share & Reach\\\midrule
0 & 17.82&48.02&20.00&63.18\\
1 & 16.43&63.10&28.00&64.81\\
2 & 18.34&81.66&35.99&67.69\\
3 & 36.90&83.57&43.99&64.48\\
4 & 51.98&82.18&51.98&63.00\\
\bottomrule
\end{tabular*}
\end{table}
The final lower bound is $0.51981906$. Any common speed limit must therefore be at least $(0.51981906-0.20)/4\simeq0.079955$ per period. The linear plan using the unrounded lower endpoint satisfies every intermediate constraint, so this lower bound is sharp. A limit of six percentage points fails even under perfect foresight.
\fig{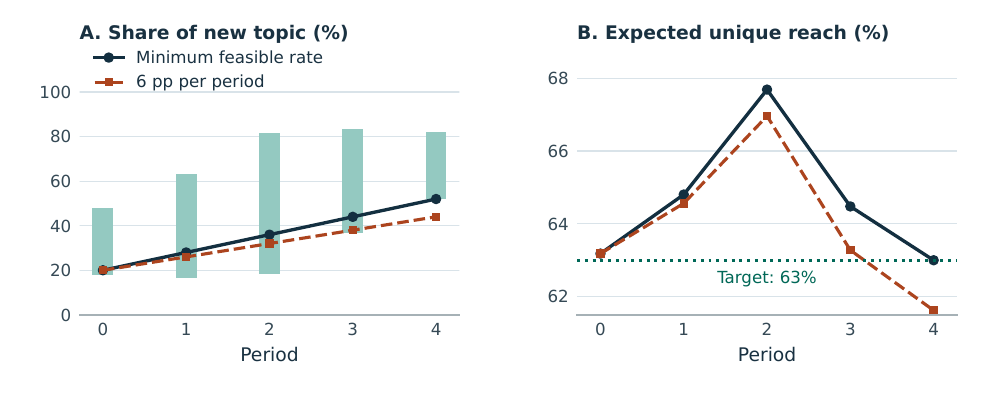}{The bars give the pointwise feasible intervals $I_j$ before speed restrictions. The two paths imply the expected reach on the right. The horizontal line is the target.}{fig:reach}

\subsection{Reach guarantees and indivisible posts}
With indivisible posts, we can test feasibility by restricting each period's share to its posting grid. For $n_j$ posts, form the finite feasible set $I_j\cap\{0,1/n_j,\ldots,1\}$. In the forward recursion take the union of the reachable interval around each surviving predecessor, then intersect with this finite set. This matters when $n_j$ changes. Taking the convex hull of a set of predecessor shares can bridge a gap no discrete plan can cross. A backward pass with a cost for each change can choose the cheapest feasible sequence.

For a reliability target suppose there are $N_g$ viewers of type $g$ and independent contacts across viewers. Put $p_{gj}(x)=1-\exp(-a_{gj}(1-x)-b_{gj}x)$, $N=\sum_g N_g$ and $\omega_g=N_g/N$. The probability generating polynomial of the number $Y_j$ reached is
\[
 P_j(s;x)=\prod_g(1-p_{gj}(x)+p_{gj}(x)s)^{N_g}.
\]
The risk of missing the target is the sum of coefficients of $s^k$ for $k<NC_*$. This follows by independence of the viewer indicators. A plan with expected reach just above $C_*$ can have a substantial failure probability.
With ten posts per period, a limit of eight percentage points freezes the initial share. At ten points, assigning $2,3,4,5,6$ posts to the new topic in successive periods meets the target in expectation. For the continuous plan at its final lower endpoint, the expected reach is exactly 630 out of 1000 viewers. For group sizes $380,380,240$ and final exposure levels $0.5(1-x)$, $4x$ and their sum, the polynomial gives a probability of $48.17\%$ of reaching fewer than 630 viewers. For a probability constraint the interval property would need a new proof.

To protect the whole campaign choose period risk budgets $\eta_j$ summing to at most $\eta$. At each date discard discrete shares whose failure probability exceeds $\eta_j$. The same predecessor search applies and the union bound gives simultaneous success probability at least $1-\eta$. Independence across periods is unnecessary. Within-period correlations caused by a common platform shock change the generating polynomial. If viewers are independent conditional on a common shock, form the product of their conditional generating polynomials and average over the shock before rejecting shares. Counting repeated impressions as independent viewers can otherwise overstate precision.

\subsection{Overlaps over a longer horizon}
For unique reach over the entire campaign, assume independent increments of each viewer's contacts across periods. Expected campaign reach becomes
\[
 C_{\rm all}(\mathbf x)=\sum_g\omega_g\left(1-
 \exp\left[-\sum_j(a_{gj}(1-x_j)+b_{gj}x_j)\right]\right).
\]
Its Hessian is a sum of negative multiples of rank-one matrices formed by the contact-rate differences. Maximizing it subject to the period floors and speed limits is therefore a concave maximization over a convex set for continuous shares. The marginal benefit of addressing a group falls with all exposures to that group, including those in earlier periods. A campaign chosen to protect the weakest period can differ from one maximizing total unique reach.

To evaluate either policy in data, log feasible posts and exposure opportunities before each placement. Randomize comparable time slots or eligible audiences when possible, and use stable viewer identifiers for deduplication. A trending topic may cause both more posts and more views. Counts alone cannot separate those effects \cite{valkonen}.
\section{When should a seasonal changeover start?}\label{sec:shelf}
On $[0,T]$ let the new collection's shelf share be absolutely continuous, with $\dot x=u\in[0,v]$, $v>0$. The change from $x_0$ to $x_1>x_0$ is mandatory and $D=(x_1-x_0)/v<T$. Inventory does not bind. Assume linear margin in the share and write $\Delta(t)$ for the advantage of the new collection per full shelf. At discount rate $\rho\ge0$, Fubini gives the incremental return
\begin{equation}\label{eq:shelf}
 \int_0^T e^{-\rho t}\Delta(t)(x(t)-x_0)\dd t
 =\int_0^T u(s)A(s)\dd s,\qquad A(s)=\int_s^T e^{-\rho t}\Delta(t)\dd t.
\end{equation}
The next allocation rule is an instance of the bathtub principle \cite[Theorem~1.14]{lieb}.
\begin{prop}[Start of a mandatory transition]\label{prop:shelf}
Suppose $\Delta$ is continuous, strictly negative before $t_c\in(0,T)$, zero at $t_c$ and strictly positive thereafter. A full-speed change on a single interval $[s,s+D]$ is optimal. An interior start solves
\begin{equation}\label{eq:shelf2}
 \int_s^{s+D}e^{-\rho t}\Delta(t)\dd t=0.
\end{equation}
Choose zero if this integral at zero is nonnegative, and $T-D$ if its value there is nonpositive.
\end{prop}
\begin{proof}
Since $A'=-e^{-\rho s}\Delta(s)$, the highest values of $A$ over a set of length $D$ occur on an interval $E$ above a cutoff $a$. For any feasible $u$, $(v\one_E-u)(A-a)\ge0$ almost everywhere and $\int_0^T(v\one_E-u)=0$. This proves optimality. The derivative of the return with respect to the starting date is $v[A(s+D)-A(s)]$. The integral in \eqref{eq:shelf2} is strictly increasing whenever the window straddles the crossing, and has a constant strict sign when the window lies on one side. This gives the stated rule.
\end{proof}
With $T=16$, $\Delta(t)=100(t-8)$ RUB per day per shelf, $x_0=0.2$, $x_1=0.8$ and $v=0.1$ per day, the undiscounted change runs from day 5 to day 11. Waiting until margin parity gives days 8 to 14. Relative to the unchanged shelf, the two strategies earn RUB~1,830 and RUB~1,560. At $\rho=0.02$ per day the best start is day 5.060. The initial negative margin matters more relative to later gains.

\subsection{Discounting and the cost of a late start}
For an interior optimum let $B_\rho(s)=\int_s^{s+D}e^{-\rho t}\Delta(t)\dd t$. If the window straddles the crossing at $t_c$, differentiation at the root gives
\[
 \frac{\dd s^*}{\dd\rho}=
 \frac{\int_{s^*}^{s^*+D}(t-t_c)e^{-\rho t}\Delta(t)\dd t}
 {e^{-\rho(s^*+D)}\Delta(s^*+D)-e^{-\rho s^*}\Delta(s^*)}>0 .
\]
Each part of the numerator has positive sign except at the crossing. More generally, increasing the discount rate lowers the signed balance at an old zero by placing relatively more weight on the early negative part. Together with the boundary rule this gives a weakly later start even when a boundary binds.

For the linear advantage $\Delta(t)=a(t-t_c)$, $a>0$, the start before clipping to $[0,T-D]$ is
\[
 s^*=t_c-\frac1\rho+\frac{D}{e^{\rho D}-1},
\]
with limit $t_c-D/2$ at zero. This follows by setting the discounted mean date within the interval equal to $t_c$. At zero interest the loss from starting $\delta$ days away from the feasible interior solution is exactly $vaD\delta^2/2$, obtained by integrating the linear derivative. The three-day delay in the example costs RUB~270.

If a retailer has $n$ equal shelf blocks and can move at most $m$ blocks per day, it can rank the future advantage of a block moved on each eligible date. For a required total of $k$ identical moves, fill the $k$ highest return slots, repeating each date $m$ times. An exchange of an occupied lower-value slot for an unused higher-value slot proves optimality. This argument assumes no interference between blocks and no intervening stock constraint. With heterogeneous products the value of a block may change when its neighbors move, as in the substitution setting of \cite{gilland}.
\section{The deadline for an informed decision}\label{sec:deadline}
Now the reward depends only on a terminal requirement. Scenario 0 needs $x(T)\le b_0$ and scenario 1 needs $x(T)\ge b_1$, with $0\le b_0<b_1\le1$. Failure in scenario $i$ costs $c_i>0$. An admissible position is adapted to the observations, absolutely continuous and valued in $[0,1]$, with $-v_-\le\dot x\le v_+$ almost everywhere, $v_\pm\ge0$ and $v_-+v_+>0$. The observation law is exogenous. Write
\[
 \risk(t)=\E\min\{c_0(1-\pi_t),c_1\pi_t\}
\]
for the risk of classifying the state at time $t$.
\begin{theorem}[Decision deadline]\label{th:deadline}
Put
\begin{equation}\label{eq:deadline}
 \tau=T-\frac{b_1-b_0}{v_++v_-},\qquad
 x_c=b_0+v_-(T-\tau)=b_1-v_+(T-\tau).
\end{equation}
Suppose control starts by $\tau$, a common path to $x_c$ at $\tau$ is feasible, and both straight paths from there to $b_i$ are admissible. If $\risk$ is right-continuous at $\tau$, the minimum expected terminal loss is $\risk(\tau)$.
\end{theorem}
\begin{proof}
Reach $x_c$, take a Bayes decision at $\tau$ and follow the corresponding straight path. Failure coincides with a wrong decision. Conversely, put $s=\tau+\epsilon<T$. Success in state 0 requires $x(s)\le x_c-v_-\epsilon$ and success in state 1 requires $x(s)\ge x_c+v_+\epsilon$. The gap is strictly positive even if one speed is zero. Comparing the observed position with the midpoint gives a test at $s$ whose error implies failure. Every policy therefore costs at least $\risk(s)$. Taking the right limit gives the claim.
\end{proof}
For a Poisson history with locally integrable rates, extend the shorter observation by an empty interval. The error of this simulation is bounded by the probability of a new point, which tends to zero. This proves the required continuity for bounded costs.

With adapted positions alone the more general value is $\risk(\tau+)$. Indeed, decide from $\F_{\tau+}=\bigcap_{s>\tau}\F_s$. The position at $\tau$ is common, while at each later date the chosen branch is measurable. Reverse martingale convergence along $s_n\downarrow\tau$ gives the risk of this rule. The lower bound above still applies. If the scenario is hidden through $\tau$ but observable at every later time, the loss can then be zero although $\risk(\tau)>0$. A requirement to announce the branch at $\tau$ would change this example.

With targets $0.2,0.8$ and speed $0.1$ in each direction, an editor can wait at share $0.5$ until $\tau=T-3$. A retailer unable to reverse a change, with $v_-=0$ and $v_+=0.1$, must decide at share $0.2$ by $\tau=T-6$. A terminal date $T=-15$ relative to a reference peak therefore gives a decision deadline of $-21$.

\subsection{The value of extra speed}
Take a fixed terminal date and put $d=b_1-b_0$, $v=v_++v_-$. Where the common path remains feasible and $\risk$ is differentiable at the decision date, the reduction in expected terminal loss per unit increase in combined speed is
\[
 -\risk'(T-d/v)\,d/v^2 .
\]
This follows by differentiation of Theorem~\ref{th:deadline}. Extra speed has no information value if the signal cannot change a decision in the newly accessible interval. If an observation arrives in a batch, crossing its release time can instead create a discrete change. In that case compute the two risks directly.

Raising the shelf conversion rate from $0.10$ to $0.12$ per day cuts the transition from six days to five. At a fixed deadline and with unchanged sampling, the extra day saves $\risk(-21)-\risk(-20)$. Preorders can bring the same information forward. Evaluate the joint policy before adding the two savings, as the information may overlap.

\subsection{When the reduction to a test fails}
At the start the seller must assign a trial unit permanently to one of two lines. Assignment to the first reveals the state before branching but leaves only target 0 attainable. Assignment to the second preserves both targets but yields no signal. With equal priors and unit error losses the minimum risk is one half under either assignment. A claim of zero risk would combine the information from the first action with the feasible paths of the second. The common path and exogenous observation assumptions exclude this error.

\chapter{Entering and leaving an isolated pulse}\label{ch:pulse}
\opening{A single burst of demand may leave no lasting trend. We study when to launch a temporary display, how to recover its cost and how to return space to ordinary use.}
Promotional displays can affect substitution \cite{cetin}, and multiple products may compete for temporary space \cite{uludag}. Here a single display must return the space to its usual use. Setup time and the speed of removal can each decide whether entry pays.
\section{A profitable interval with an expiry date}\label{sec:pulse}
A temporary display yields incremental margin $M\lambda(t)$ and displaces ordinary margin $c>0$ per day. Once the pulse passes, the resource returns to its usual use. At time $t_0$ preparation takes $L\ge0$ and requires a one-off payment $F\ge0$. A single run is optional, with value
\begin{equation}\label{eq:pulse}
 \max\left\{0,\ \max_{t_0+L\le l\le u\le T}\int_l^u e^{-\rho(t-t_0)}
 [M\lambda(t)-c]\dd t-F\right\},
\end{equation}
taken as zero if no feasible time remains. For a continuous unimodal rate, the set of dates on which $M\lambda(t)-c>0$ is an interval or empty. Its intersection with the available horizon contains all profitable days. Removing any positive-length profitable part reduces return, and extending into the negative region cannot improve it. Run the display if the resulting discounted integral covers $F$.

Let $M=1$, $c=25$, $\rho=t_0=0$, $T=20$, and $\lambda(t)=100/\cosh^2((t-10)/4)$. Total volume on the line is 800. The profitable interval has endpoints $10\pm4\operatorname{arcosh}2$, approximately 4.732 and 15.268. The available margin before the fixed cost is 429.43 without delay and 349.56 at $L=8$. For $F=380$, only the first option covers the cost, although the peak is still ahead in both cases.
Figure~\ref{fig:season} contrasts the permanent and temporary uses of shelf space.
\fig{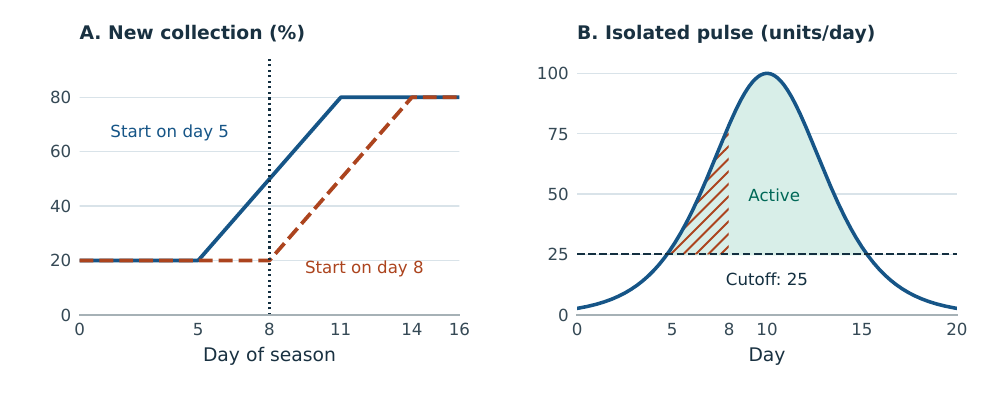}{Panel A shows the mandatory shelf change in Section~\ref{sec:shelf}. Panel B shows the isolated pulse in Section~\ref{sec:pulse}. Hatching shows the margin foregone if preparation ends on day 8.}{fig:season}
With $u=10+4\operatorname{arcosh}2$ the longest preparation delay that still covers the fixed cost solves
\[
 [400\tanh((t-10)/4)-25t]_{L^*}^{u}=380 .
\]
The remaining available margin decreases strictly inside the profitable interval, giving a unique root $L^*\simeq7.3614$. Thus the option to launch expires before peak demand.

\section{Discounting the decision to launch}
Suppose the launch payment is due today and the active dates can be chosen freely once preparation ends. Write $a,b$ for the endpoints of the profitable region, $t_0=0$ and $H(t)=M\lambda(t)-c$. For $b\le T$ the gross value at delay $L<b$ is
\[
 B(L,\rho)=\int_{\max(a,L)}^b e^{-\rho t}H(t)\dd t .
\]
It is unchanged by delays ending before $a$. Inside the profitable region its derivative with respect to delay is $-e^{-\rho L}H(L)$. If $B(L^*,\rho)=F>0$ has a solution with $a<L^*<b$ and $L^*>0$, then $H(L^*)>0$ and the latest viable delay satisfies
\[
 \frac{\dd L^*}{\dd\rho}=
 -\frac{\int_{L^*}^b t e^{-\rho t}H(t)\dd t}{e^{-\rho L^*}H(L^*)}<0.
\]
At higher discount rates the seller has to be ready earlier to recover a payment due today. If the fee is deferred until the activation date, its present value also changes with the chosen date and this derivative no longer applies.
The derivative also excludes the boundary case $F=B(a,\rho)$ with $a>0$. Every delay in $[0,a]$ then breaks even, and $H(a)=0$.

In the pulse example the undiscounted gross margin is $429.43$. At daily rates $0.005$, $0.01$ and $0.02$ it becomes $408.51$, $388.65$ and $351.89$. Even with immediate readiness, the option to launch at cost 380 expires near $\rho=0.0122613$ per day. These large rates are sensitivity parameters for a compressed season.

\section{A temporary display with finite setup and removal speeds}
For the isolated pulse, set aside the area only while the display is installed. Let $x$ be absolutely continuous on $[0,2m]$, with
\[
 0\le x\le1,\qquad x(0)=x(2m)=0,\qquad |\dot x|\le1/d\quad\text{almost everywhere} .
\]
Equivalently the speed restriction is $|x(t)-x(s)|\le |t-s|/d$ for all $s,t$ in this interval. A jump to full display when the margin becomes positive would violate this condition.
The time for a complete installation is $d>0$. Suppose the incremental return per unit share $H$ is continuous, symmetric around $m$, strictly increasing on $[0,m]$ and changes sign at $a\in(0,m)$ there. There is no discount in this symmetric benchmark. The objective before setup costs is $\int_0^{2m}H(t)x(t)\dd t$.

\begin{prop}[A round trip through a pulse]\label{prop:ramp}
On $[0,m]$ it suffices to consider
\[
 x_s(t)=\min\{1,\max(0,(t-s)/d)\},\qquad \max(0,a-d)\le s\le a,
\]
and to reflect the selected path about $m$ for the remaining dates. The optimal start is the left endpoint if $\int_s^{\min(s+d,m)}H(t)\dd t$ is nonnegative there. Otherwise it is the unique zero of this integral in the indicated interval. Full activation occurs if and only if $s+d\le m$.
\end{prop}
\begin{proof}
The average of any feasible path and its reflection is feasible and has the same value. For a symmetric path fix $x(a)=y$. Feasibility requires $0\le y\le\min(1,a/d)$. Before $a$ the least feasible share with this endpoint is $(y-(a-t)/d)_+$. After $a$ up to $m$ the largest feasible share is $\min(1,y+(t-a)/d)$. These simultaneous bounds form a feasible path and improve the objective because $H$ changes sign at $a$. They give the asserted formula with $s=a-dy$. Differentiation of the integrated payoff gives $-2/d$ times the stated integral. The left edge of the moving interval drops only negative terms and the advancing right edge adds only positive ones until it reaches $m$. The integral is strictly increasing up to $s=a$ and positive there. This proves the rule.
\end{proof}
The two bounds are one-sided Lipschitz envelopes, related to the extension formula of McShane \cite{mcshane}. The reduction uses symmetry of the undiscounted return and the same speed limit in both directions.

Table~\ref{tab:ramp} uses $m=10$ and a fee of 380 incurred once on launch. A start time of zero means that installation begins immediately. At $d=8$ the best launch would lose $2.62$, so the seller continues to use the shelf for its regular assortment.
\begin{table}[H]\centering
\caption{A temporary display removed by day 20. Timing columns describe the best schedule conditional on launch. Net value includes the option to stay out.}\label{tab:ramp}
\small\begin{tabular*}{.98\linewidth}{@{\extracolsep{\fill}}rrrrrr@{}}
\toprule
$d$ & Start & Full by & Removal starts & Gross & Net option\\\midrule
1&4.2172&5.2172&14.7828&428.53&48.53\\
2&3.6725&5.6725&14.3275&425.85&45.85\\
4&2.4987&6.4987&13.5013&415.42&35.42\\
6&1.2246&7.2246&12.7754&398.96&18.96\\
8&0&8&12&377.38&0\\
\bottomrule
\end{tabular*}
\end{table}
At $d=8$ the seller could still reach full installation before the peak. Even the best installation and removal plan would fail to repay its setup cost. The decision to stay out can therefore be optimal when the market is visibly growing and the required physical work is possible.

\section{A single pulse seen through noisy orders}
The seller fixes the entire plan at $t_0$. The discrete counterpart of the following calculation is the maximum subarray problem \cite{bentley}.
If the peak date is uncertain, replacing the realized $H$ by the conditional expected $H$ is valid for a fixed path chosen today because the objective is linear in that path. The posterior mean margin can have two peaks even when the margin curve in each scenario has only one. The interval argument above then requires another check. For a one-time display with instantaneous activation and removal, the gross value is zero if $t_0+L\ge T$. Otherwise put $A(u)=\int_{t_0+L}^u e^{-\rho(t-t_0)}\E[H(t)\mid\F_{t_0}]\dd t$. The best gross value is
\[
 \max_{u\in[t_0+L,T]}\{A(u)-\min_{l\in[t_0+L,u]}A(l)\}.
\]
For a fixed end the inner minimum gives the best start. On a day grid maintain the running minimum while scanning possible closing dates. This computes the optimum even if the posterior mean crosses zero several times. A seller allowed to reopen needs a separate cost for each reopening.

For a single profitable interval, three dates may matter. The first is the latest time to start preparation without losing any profitable day. The second is the last start that covers the fixed charge, if a viable launch exists. The third is the end of the positive-margin interval. Some of these dates may coincide. Sequential revisions as new orders arrive would require a separate stopping or control problem.
\FloatBarrier
\bookpart{3}{Advertising and prices}
\chapter{Campaign scale and markdown timing}\label{ch:price}
\opening{More exposure can bring an immediate price cut into the optimal policy and later remove it. A finite response distribution imposes a sharp bound on how often this pattern can repeat.}
\section{How many ranges induce an immediate markdown?}\label{sec:price}
\subsection{One unit and two prices}
A seller has one unit over $[0,T]$. The regular price $p$, the reduced price $q$ and the terminal salvage value $v$ satisfy $p>q>v\ge0$. On a permanent price reduction the request rate is multiplied by $\kappa>1$. Conditional on a latent volume $X\ge0$ with $0<\E X<\infty$, regular-price requests form a Poisson process of intensity $X f(t)$ with nonnegative $f$ integrating to one. The unit sells on the first request. Buyers do not wait strategically. Advertising cost is sunk for a given campaign.

Until the sale, the only observation is its absence. A deterministic policy thus fixes a date $\sigma$ on the path with no sale. Randomizing over dates cannot beat the best date. Put
\[
 z=\int_0^\sigma f(t)\dd t,\qquad u(z)=\kappa-(\kappa-1)z,\qquad
 P=p-q,\quad Q=q-v.
\]
Here $z$ is the fraction of regular-price demand expected by the markdown date. Every $z\in[0,1]$ is attainable. If the cumulative profile is flat initially, $z=0$ can correspond to several dates, including immediate markdown. The probabilities of surviving unsold to the markdown and to the end are $\E e^{-zX}$ and $\E e^{-u(z)X}$. At zero interest the expected receipts including salvage are
\begin{equation}\label{eq:markdown}
 F(z)=p-P\E e^{-zX}-Q\E e^{-u(z)X}.
\end{equation}
This function is strictly concave since $\Prb(X>0)>0$. Differentiation dominated by a multiple of $X$ gives
\[
 F'(z)=P\E[Xe^{-zX}]-(\kappa-1)Q\E[Xe^{-u(z)X}].
\]
Write $d=P/[(\kappa-1)Q]$. If $d\ge1$, then $F'(1)\ge0$ and keeping the regular price is optimal. For $0<d<1$ we have $F'(1)<0$, and the optimum obeys
\begin{equation}\label{eq:criterion}
 z^*=0\quad\Longleftrightarrow\quad
 \frac{\E[Xe^{-\kappa X}]}{\E X}\ge d.
\end{equation}
For $0<d<1$, if \eqref{eq:criterion} fails, the unique solution of $F'(z)=0$ is interior. In the same parameter range, if $X=x>0$ is known, $z^*=(1-R_*/x)_+$ with $R_*=-\log d/\kappa$. The markdown occurs as soon as remaining regular-price volume falls to $R_*$, or immediately if it is already lower.

Use $(p,q,v,\kappa)=(1,0.7,0.1,2)$, giving $d=1/2$ and $R_*=(\log 2)/2$. For known $x=0.30$ an immediate cut is best. If $X$ is equally likely to be $0.05$ or $0.55$, the mean is unchanged but the ratio in \eqref{eq:criterion} is approximately $0.381$ and $z^*\simeq0.284$. The expected number of requests alone does not determine the policy.

\subsection{A known additive response}
First suppose $X=R+g$, with $R\ge0$, $0<\mu=\E R<\infty$ and a known incremental regular-price volume $g\ge0$. Set $A_s=\E e^{-sR}$, $C_s=\E[Re^{-sR}]$ and $m_s=C_s/A_s$. Conditional on survival through fraction $z$, posterior weights for $R$ are proportional to $e^{-zR}$ since $e^{-zg}$ cancels. Adding volume can shift the optimum even with identical posterior weights at the same $z$.

\begin{prop}[Intervals of early markdown]\label{prop:interval}
Suppose $0<d<1$. For each $0\le z<1$ the set of $g\ge0$ such that $z^*(g)\le z$ is an interval, possibly empty or a singleton. Put
\[
 D(g)=e^{-\kappa g}\frac{C_\kappa+gA_\kappa}{\mu+g}.
\]
The immediate-markdown interval has two distinct positive endpoints exactly when
\[
 D(0)<d,\qquad \mu A_\kappa-C_\kappa>\kappa C_\kappa\mu,\qquad D(g_*)>d,
\]
where the second inequality ensures that
$\kappa(C_\kappa+g_*A_\kappa)(\mu+g_*)=\mu A_\kappa-C_\kappa$ has a unique positive root.
\end{prop}
\begin{proof}
By strict concavity the condition is $F'(z)\le0$, equivalent to $D_z(g)\ge d$ where, writing $u=u(z)>z$,
\[
 D_z(g)=e^{-(u-z)g}\frac{C_u+gA_u}{C_z+gA_z},\qquad
 (\log D_z)'=-(u-z)+\frac1{g+m_u}-\frac1{g+m_z}.
\]
Under the probability with density $e^{-zR}/A_z$, the covariance of $R$ and $e^{-(u-z)R}$ is nonpositive, strictly negative for nonconstant $R$. This follows by taking the product of their differences on two independent copies. Hence $m_u\le m_z$ and the displayed derivative is nonincreasing. At $z=0$ the sign of $D'(g)$ is the sign of
$\mu A_\kappa-C_\kappa-\kappa(C_\kappa+gA_\kappa)(\mu+g)$, strictly decreasing in $g$. Since $D$ tends to zero, the endpoint characterization follows.
\end{proof}
For proportional exposure $X=aR$ the test ratio is $\E[Re^{-\kappa aR}]/\mu$, strictly decreasing in $a>0$. More proportional exposure can remove an immediate markdown but cannot induce one that was previously suboptimal.

\subsection{An unknown advertising response}
Let $X=R+gS$, where $R\ge0$ is baseline volume with $0<\E R<\infty$, $g\ge0$ is campaign scale and $S$ is the response per unit of scale. We retain the common profile and zero discounting. The response $S$ takes $m$ distinct positive values $s_j$ with probabilities $\alpha_j>0$. Dependence between $R$ and $S$ is allowed. Neither is observed before the sale.

\begin{theorem}[Sharp number of markdown regions under continuous review]\label{th:components}
For $0<d<1$ the set of $g\ge0$ for which immediate markdown is optimal has at most $m$ connected components, including isolated points. For every fixed $p>q>v\ge0$ and $\kappa>1$ giving $0<d<1$, and every integer $m\ge1$, there exist independent $R,S$ attaining $m$ components.
\end{theorem}
\begin{proof}
Put $A_j^\circ=\E[e^{-\kappa R}\mid S=s_j]$ and $C_j^\circ=\E[Re^{-\kappa R}\mid S=s_j]$. By \eqref{eq:criterion} the required set is the superlevel set $H(g)\ge0$ of
\begin{equation}\label{eq:poly}
 H(g)=\sum_{j=1}^m\alpha_j(C_j^\circ+gs_jA_j^\circ)e^{-\kappa s_jg}
      -d(\mu+g\E S).
\end{equation}
Extend this expression to the real line. A sum of $n$ distinct real exponentials times polynomials of degree one has at most $2n-1$ real zeros with multiplicity. Divide by the first exponential and differentiate twice. The first term disappears, and the remaining linear coefficients are multiplied by squared nonzero differences of exponents. Rolle's theorem with multiplicities on any compact interval and induction from $n=1$ give the bound. This is a special case of the extended Chebyshev system property \cite{aldaz}.

Including exponent zero gives $n=m+1$. The last term forces a negative right tail. The term with largest $s_j$ forces a negative left tail. Each connected component accounts for at least two zeros on the real line, counting multiplicity, even for an isolated zero. Intersecting with the nonnegative half-line cannot increase the component count.

For sharpness, fix $d,\kappa,m$. For $0<\epsilon<1$ choose
\[
\begin{aligned}
 s_j&=\epsilon^{j-1}, &\beta_j&=(1-d)(1-\epsilon)\epsilon^{j-1} &&(1\le j<m),\\
 s_m&=\epsilon^{2m-1}, &\beta_m&=d+(1-d)\epsilon^{m-1}.
\end{aligned}
\]
The $\beta_j$ are positive and sum to one. With $\sigma=(\sum_j\beta_j/s_j)^{-1}$ and $\alpha_j=\sigma\beta_j/s_j$ the response is a probability law of mean $\sigma$. Independently set $R=M$ with probability $\mu/M$ and zero otherwise, where
$\mu=(1-d)\sigma/(4\kappa d)$ and $M>\mu$.

At fixed $\epsilon$, as $M\to\infty$, $A_\kappa\to1$ and $C_\kappa\to0$, while $\E R=\mu$ is unchanged. Substitution gives
\[
 \frac{\kappa H(x/\kappa)}{\sigma}\longrightarrow
 \Phi(x)=x\left(\sum_{j=1}^m\beta_j e^{-s_jx}-d\right)-\frac{1-d}{4}.
\]
Use test points $x_j=\epsilon^{1-j}$ for $1\le j\le m$ and $y_j=x_j/\sqrt{\epsilon}$ for $j<m$. For $j<m$ each term $x\beta_j e^{-s_jx}$ is $(1-d)(1-\epsilon)ze^{-z}$ with $z=xs_j$. As $\epsilon\downarrow0$, at the selected points $z$ tends to zero or infinity unless $x=x_j$, when it is one. Uniformly on $[0,x_m]$,
\[
 x(\beta_m e^{-s_mx}-d)=(1-d)x\epsilon^{m-1}+O(\epsilon),
 \qquad x^2s_m\le\epsilon .
\]
Thus for $j<m$ the limits at $x_j$ and $y_j$ are respectively $(1-d)(1/e-1/4)>0$ and $-(1-d)/4<0$. At $x_m$ the limit is $3(1-d)/4>0$, also for $m=1$. First fix $\epsilon$ small enough for all these signs, then take $M$ finite and large enough to retain them in $H$. The $m$ positive values separated by negative ones force at least $m$ components.
\end{proof}
The zero count alone does not supply the construction. The same independent two-point baseline law must generate every affine coefficient pair in the sum while the price vector stays fixed.

\begin{prop}[A dispersion condition for connectedness]\label{prop:disp}
Under the assumptions of Theorem~\ref{th:components}, let $u_d>3$ be the unique solution of $d e^{u_d}(u_d-3)=1$. Suppose that
\begin{equation}\label{eq:disp}
 \frac{s_{\max}}{s_{\min}}\le
 D_*(d):=\frac{2(1+d e^{u_d})}{1-d}.
\end{equation}
Then the set of campaign scales at which immediate markdown is optimal is connected or empty. The simpler explicit restriction $s_{\max}/s_{\min}\le 2(1+d e^3)/(1-d)$ also suffices. Both conclusions allow dependence between $R$ and $S$.
\end{prop}
\begin{proof}
Fix $g>0$. Write $t=\kappa X$, $Z=\E[Se^{-t}]>0$, and let $\mathbb Q$ have density $Se^{-t}/Z$ relative to the original law. Put $\phi(t)=t-1+d e^t$ and $A=2/(1-d)$. Differentiating \eqref{eq:poly} and using $\E_{\mathbb Q}e^t=\E S/Z$ gives
\[
 -H'(g)/Z=\E_{\mathbb Q}\phi(t),\qquad
 \frac{H''(g)}{\kappa Zs_{\min}}=
 \E_{\mathbb Q}\left[\frac{S}{s_{\min}}(t-2)\right].
\]
The two expectations are finite, even if $R$ has no finite positive exponential moment under the original law. We claim that
\[
 \frac{S}{s_{\min}}(t-2)\le A\phi(t),
\]
strictly for $0<t\le2$. On this range the left side is at most $t-2$ and
\[
 A\phi(t)-(t-2)=\frac{(1+d)t+2d(e^t-1)}{1-d}.
\]
For $t>2$ choose the largest slope of a line through $(2,0)$ lying below $\phi$. Indeed,
\[
 \frac{\dd}{\dd t}\frac{\phi(t)}{t-2}
 =\frac{d e^t(t-3)-1}{(t-2)^2}.
\]
The numerator increases strictly for $t>2$ from a negative value to infinity and is negative at 3. Thus the minimum of the ratio occurs at $u_d$, where it equals $\phi'(u_d)=1+d e^{u_d}$. Multiplying by $A(t-2)$ proves the claim by \eqref{eq:disp}.

Suppose $H'(g)\ge0$. Since $\E_{\mathbb Q}\phi(t)\le0$ and $\phi(t)>0$ on $[2,\infty)$, we have $\mathbb Q(t<2)>0$. Also $t>0$ almost surely because $g>0$ and $S>0$. Hence the comparison is strict in expectation even at equality in \eqref{eq:disp}. It follows that
\[
\frac{H''(g)}{\kappa Zs_{\min}}<A\E_{\mathbb Q}\phi(t)\le0.
\]

Every zero of $H'$ in $(0,\infty)$ is therefore a strict downward crossing. The function can only increase and then decrease, or be monotone. Continuity at zero preserves this shape on $[0,\infty)$, so the superlevel set $\{g\ge0:H(g)\ge0\}$ is an interval if nonempty. The explicit test follows from $u_d>3$.
\end{proof}
The tangent inequality $e^t\ge e^3(t-2)$ gives the explicit test directly on $t>2$. At $d=1/2$, using only $\E_{\mathbb Q}t<1-d$ when $H'(g)\ge0$ would give the threshold $2/(1-d)=4$. The tangent at 3 gives $4+2e^3\simeq44.17$. Optimizing the slope gives $u_d\simeq3.0909202$ and $D_*(d)\simeq47.99462$. The limit $t\downarrow0$ with $S=s_{\min}$ requires $A\le 2/(1-d)$ in the pointwise comparison. Thus the bound optimizes this particular comparison. We do not establish that $D_*(d)$ is the largest possible uniform sufficient bound. For individual laws it need not be necessary. If $R\ge-\log(d)/\kappa$ almost surely, then $Xe^{-\kappa X}\le d X$ for all $g$, with strict inequality for $g>0$. Thus the set is empty or a singleton regardless of the spread.

\subsection{Size and robustness of the effect}
At the preceding prices with $S=1$, take $\Prb(R=0.01)=0.96$, $\Prb(R=1)=0.04$. The ratio $D(g)$ at $0,0.10,0.40$ is approximately $0.299,0.599,0.393$. Immediate markdown is optimal between $0.027145$ and $0.261221$, inclusive up to rounding. Moderate additional demand makes the discount particularly useful in the common weak state. Large additions make a full-price sale likely even there.

For two regions let $\Prb(R=3)=1/1500$, with remaining mass at zero, and independently $\Prb(S=200)=0.004$, with remaining mass at one. At $g=0,0.0036,0.007,0.02,0.05$ the ratios are approximately $0.00248,0.50136,0.49517,0.50465,0.49058$. Figure~\ref{fig:windows} shows both cases. Rounded to six decimal places, the two intervals in the second case are
\[
 [0.002963,0.004400]\quad\text{and}\quad[0.013162,0.036496].
\]
Theorem~\ref{th:components} excludes a third interval. The spread of 200 exceeds the sufficient threshold in Proposition~\ref{prop:disp}.
\fig{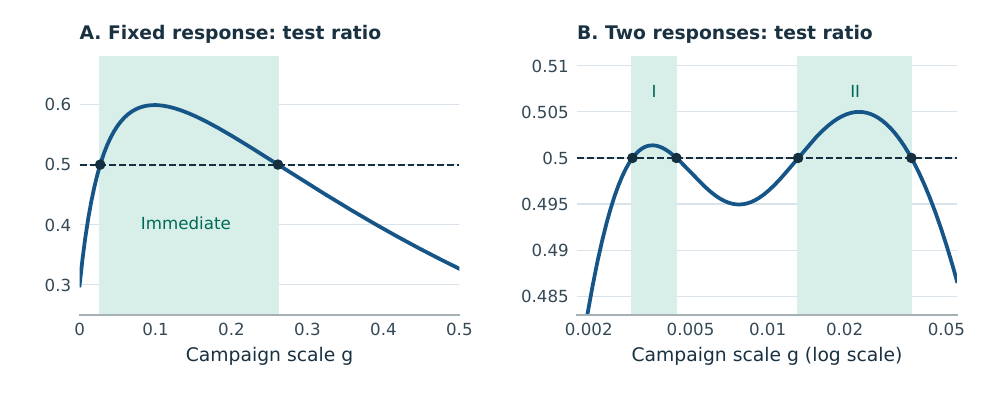}{The vertical coordinate is the ratio in \eqref{eq:criterion}. The dashed line marks $d=0.5$. Shading indicates where immediate markdown is optimal under continuous review. Panel B uses a logarithmic campaign axis.}{fig:windows}

Economic significance depends on the review frequency. At $g=0.007$ the optimal share is $0.00944705$, with a gain over immediate markdown of only $1.987\times10^{-7}$ in units of the regular price. With uniform demand over 30 days and daily reviews,
$F(1/30)-F(0)=-1.0461\times10^{-6}$. Concavity makes day zero optimal. Throughout $[0.004399,0.013163]$ the maximum computed difference on a $10^{-7}$ grid is below $-1.0460\times10^{-6}$. Differentiating \eqref{eq:markdown} bounds the change to the nearest node by
\[
 [0.3/30+0.6(2-1/30)+1.2]\,\E S\, (5\times10^{-8})<2.15\times10^{-7}.
\]
Thus the two regions merge on this daily review calendar. The floating-point check quantifies sensitivity to timing granularity.

\section{Discounting receipts along a wave}\label{sec:discount}
Two different time weights enter the objective. For a conditional Poisson request path of intensity $\nu$, the item survives unsold to $t$ with probability $\exp(-\int_0^t\nu)$. A monetary unit collected then is worth $e^{-\rho t}$ today. Survival depends on the selling policy, while the latter factor values waiting for cash.

Fix the campaign and prices. Conditional on the latent state, let the regular-price request stream be Poisson with nonnegative intensity $\lambda(t)$ and $\E\int_0^T\lambda<\infty$. Write $A(t)=\int_0^t\lambda(s)\dd s$ for cumulative intensity. This pathwise quantity differs from the Laplace transform $A_s$ of Section~\ref{sec:price}. No other signals arrive before a sale. Given the intensity path and an unsold item at $t$, $W_\rho(t)$ is the value at time $t$ of cutting the price then. The expected receipts $F_\rho(\sigma)$ for a cut at $\sigma$ are discounted to time zero. Thus
\begin{align}
 W_\rho(t)&=\int_t^T q\kappa\lambda(s)e^{-\rho(s-t)-\kappa[A(s)-A(t)]}\dd s
       +v e^{-\rho(T-t)-\kappa[A(T)-A(t)]},\label{eq:W}\\
 F_\rho(\sigma)&=\E\left[\int_0^\sigma p\lambda(t)e^{-\rho t-A(t)}\dd t+
                  e^{-\rho\sigma-A(\sigma)}W_\rho(\sigma)\right].\label{eq:npv}
\end{align}
Setting $\rho=0$ and $\lambda=Xf$ recovers \eqref{eq:markdown}. Discounted dynamic pricing under stochastic arrivals is studied in \cite{cao}. For a single cut we apply interval dominance \cite[Propositions~2 and 5]{quah} to both extreme optimal dates, accounting for the dependence of continuation value on the rate.

\begin{theorem}[Comparative statics of the discount rate]\label{th:rho}
For a fixed law of the intensity process, $p>q>v\ge0$ and $\kappa>1$, both the earliest and latest optimal single markdown dates are nonincreasing in the constant rate $\rho\ge0$. This holds without a common profile or a unique optimum.
\end{theorem}
\begin{proof}
Differentiation of \eqref{eq:W} gives $W_\rho'=(\rho+\kappa\lambda)W_\rho-\kappa q\lambda$ almost everywhere. Since $0\le W_\rho\le q$ and the intensity is integrable under time and probability, $F_\rho$ is absolutely continuous, with
\begin{equation}\label{eq:discder}
 F_\rho'(t)=e^{-\rho t}D_\rho(t),\qquad
 D_\rho(t)=\E\{\lambda(t)e^{-A(t)}[p-\kappa q+(\kappa-1)W_\rho(t)]\}.
\end{equation}
All future payments in \eqref{eq:W} are nonnegative. Thus $\rho_2>\rho_1$ implies $W_{\rho_2}\le W_{\rho_1}$ and $D_{\rho_2}\le D_{\rho_1}$. Fix a maximizer $s$ at $\rho_1$. Put $H(t)=F_{\rho_1}(t)-F_{\rho_1}(s)\le0$ and $h(t)=e^{-(\rho_2-\rho_1)t}$. For $u>s$,
\[
 F_{\rho_2}(u)-F_{\rho_2}(s)
 \le\int_s^u h(t)H'(t)\dd t
 =h(u)H(u)-\int_s^u h'(t)H(t)\dd t\le0 .
\]
For the earliest $s$, a maximizer at the higher rate must exist in $[0,s]$ by compactness. For the latest $s$, $H(u)<0$ for every $u>s$, so no later date can maximize.
\end{proof}
Take two normalized logistic profiles of total volume $0.7$ over 30 days with $r=0.35$ per day and $(p,q,v,\kappa)=(1,0.7,0.1,2)$. The deliberately high daily rates in Table~\ref{tab:discount} illustrate timing sensitivity. At zero interest the demand fractions and receipts agree. At positive rates the later peak is worth less. Contrast the delay of seasonal replacement in Section~\ref{sec:shelf}. Avoiding an early sacrifice and accelerating a sale can move optimal dates in opposite directions.
\begin{table}[H]\centering
\caption{Optimal date in days, share of demand elapsed in parentheses and discounted receipts. The two peaks fall on days 4 and 26.}\label{tab:discount}
\small\setlength{\tabcolsep}{3pt}
\begin{tabular*}{.98\linewidth}{@{\extracolsep{\fill}}rrrrr@{}}
\toprule
Daily $\rho$ & Day, early peak & Value & Day, late peak & Value\\\midrule
0 &5.192 (50.49\,\%)&0.578633&24.902 (50.49\,\%)&0.578633\\
0.01 &4.684 (45.10\,\%)&0.542714&24.662 (47.99\,\%)&0.455315\\
0.03 &3.724 (34.67\,\%)&0.484116&24.050 (41.84\,\%)&0.283658\\
\bottomrule
\end{tabular*}
\end{table}
\FloatBarrier

\subsection{How far the discount comparison extends}
The proof uses the ratio of two discount functions as its integrating factor. It therefore also applies to nonnegative bounded time-varying short rates $r_1(t)\le r_2(t)$ almost everywhere on the planning horizon. Replace $e^{-\rho t}$ by $d_i(t)=\exp(-\int_0^t r_i)$ and the relative discount from $s$ back to $t$ by $d_i(s)/d_i(t)$ for $s\ge t$. The continuation value under the higher rates is no greater since every receipt and salvage payment is nonnegative. The function $h=d_2/d_1$ is positive, absolutely continuous and nonincreasing. The same integration by parts proves the ordering of both extremal optimal dates.

If a retailer pays to dispose of unsold goods, a terminal receipt can be negative. Raising the discount rate then reduces the present burden of that cost. The pointwise comparison of continuation values in the proof is no longer automatic. Likewise, a change in financing terms that alters the arrival rate or the marketing budget changes the law held fixed in Theorem~\ref{th:rho}. The next chapter solves the budget decision again at each rate.

\chapter{Allocating advertising across two products}\label{ch:budget}
\opening{The advertiser compares the next unit of exposure for a product with high but fading demand and a second product with low but rising demand. An individual price policy, the time of exposure and the value of earlier cash all affect this comparison.}
\section{Comparing the marginal return to exposure}\label{sec:allocation}
\subsection{Common demand and advertising profiles}\label{sec:params}
There is one unit of each product. Take $(p,q,v,\kappa)=(1,0.7,0.1,2)$ as in Chapter~\ref{ch:price}. The seller chooses the budget split and both markdown dates before observing sales. Payoffs add and there is no substitution or updating from the other product. Spending the full unit budget on product $k$ adds $\beta_k$ requests on average at the regular price. With $X_k=R_k+g$, solve
\begin{equation}\label{eq:budget}
 \max_{0\le b\le1}J(b),\qquad
 J(b)=V_H(\beta_H b)+V_C(\beta_C(1-b)),\quad
 V_k(g)=\max_{0\le z\le1} F_k(z;g).
\end{equation}
At a differentiable interior optimum $\beta_H V_H'=\beta_C V_C'$. Concavity in $g$ at each date alone does not establish concavity of the upper envelope. Boundary and competing interior regions must be checked.

With each incremental profile proportional to its baseline shape, the time transformation in \eqref{eq:markdown} removes the shape from $V_k$ at fixed remaining volumes and responses. Phase still determines the calendar dates. It affects budget shares through remaining demand, exposure timing or discounting. A rising current rate alone is insufficient to justify preferential spending.

Consider a 30-day campaign with $p=1$, $q=0.7$, $v=0.1$, $\kappa=2$. Put $L_k(t)=(1+e^{-r_k(t-t_k^*)})^{-1}$ and $f_k=L'_k/[L_k(30)-L_k(0)]$. For $H$ take $r_H=0.5$, $t_H^*=-3$ and $R_H=0.20$. For $C$ use $r_C=0.1$, $t_C^*=14$ and the preceding $0.01,1$ baseline with probabilities $0.96,0.04$. Initial mean rates are $0.08176$ and $0.00124$ per day. Let $\beta_H=0.5$, $\beta_C=0.4$.
Table~\ref{tab:budget} reports the split under continuous price review. Figure~\ref{fig:budget} shows the optimized objective across the full budget interval.
\begin{table}[H]\centering
\caption{Receipts from the two products and optimal markdown dates in days. A date of zero means an immediate cut. The budget is the same in all rows.}\label{tab:budget}
\small\setlength{\tabcolsep}{3pt}
\begin{tabular*}{.98\linewidth}{@{\extracolsep{\fill}}rrrr@{}}
\toprule
Share for $H$ & Day for $H$ & Day for $C$ & Total receipts\\\midrule
0\,\% & 0 & 8.157 & 0.746267\\
40.897\,\% & 0.372 & 0 & 0.779858\\
50\,\% & 0.622 & 0 & 0.778318\\
100\,\% & 1.619 & 12.840 & 0.712043\\
\bottomrule
\end{tabular*}
\end{table}
\fig{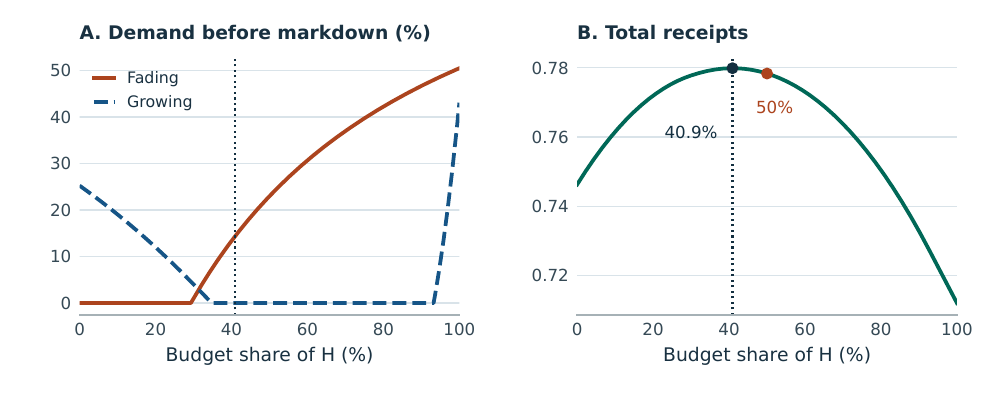}{Continuous review. Optimized demand fractions before markdown and total receipts at fixed spend. The vertical line marks the best split. The nearby 50--50 allocation gives a similar value.}{fig:budget}
Product $H$, which has the higher initial demand rate, receives $40.897\%$ of spend. The optimum gains about $0.00154$ over an equal split, yet about $0.06782$ over giving the entire budget to $H$. Appendix~\ref{app:num} describes checks of the objective outside the local optimum.

\subsection{Exposure confined to a calendar window}
Let regular-price intensity be $Rf(t)+gh(t)$ with $f,h$ nonnegative and integrating to one. For a markdown at $\sigma$, let $z=\int_0^\sigma f$ and $y=\int_0^\sigma h$. Now
\begin{equation}\label{eq:window}
 G(\sigma,g)=p-P e^{-gy}A_z-Qe^{-gu(y)}A_{u(z)} .
\end{equation}
\begin{prop}[Marginal value of the first exposure]\label{prop:first}
Suppose $f>0$ almost everywhere and the unadvertised optimum $\sigma_0$ is interior. Let $z_0=z(\sigma_0)$, $y_0=y(\sigma_0)$ and $u_0=u(z_0)$. For $V(g)=\max_\sigma G(\sigma,g)$,
\[
 V'(0+)=y_0 B_{\rm pre}+(1-y_0)B_{\rm post},\qquad
 B_{\rm pre}=P A_{z_0}+Q A_{u_0},\quad B_{\rm post}=\kappa Q A_{u_0}.
\]
The latter coefficient strictly exceeds the former for nonconstant $R$. For constant $R$ they agree.
Per unit of added \emph{actual} request intensity, the comparison is instead
\[
 B_{\rm pre}-B_{\rm post}/\kappa=P A_{z_0}>0.
\]
\end{prop}
\begin{proof}
By compactness and uniqueness all optimizing dates converge to $\sigma_0$ as $g\downarrow0$. Bound the value increment below by the increment at $\sigma_0$ and above by the increment at the optimizing date for $g$. Continuity of the partial derivative gives the envelope formula. The first-order equation $PC_{z_0}=(\kappa-1)QC_{u_0}$ yields
\[
 B_{\rm post}-B_{\rm pre}=(\kappa-1)QA_{u_0}\left(1-\frac{m_{u_0}}{m_{z_0}}\right).
\]
Apply the tilted-mean comparison from Proposition~\ref{prop:interval}.
A unit of regular-price volume added after the cut produces $\kappa$ units of actual request intensity. Dividing $B_{\rm post}$ by $\kappa$ gives the last identity directly.
\end{proof}
For the growing product in Section~\ref{sec:params}, the two coefficients are $0.86659$ and $1.14406$ per unit of incremental regular-price volume. If two products share the same nonconstant baseline law, prices and cost per unit of $g$, and both optima are interior, an exposure falling after one markdown and before the other favors the former at the margin. With deterministic $R=0.7$ the coefficients both equal $0.42137$. With equal costs per increment of actual request intensity, the second coefficient in the first example becomes $1.14406/2=0.57203$, reversing the ranking.
\section{How discounting moves the budget}
Return to the 30-day pair in Section~\ref{sec:params}. The product with a successful launch and declining sales can convert much of its exposure into cash immediately. The other product sells later. Discounting now affects the choice of product even when both advertising profiles follow their respective baseline intensities. An operational convention also matters. Suppose each price can be reviewed only at the start of a day. Sales within the day are credited at their actual times.

For a fixed state, product, scale $x$ and normalized cumulative profile $A(t)=\int_0^t f$, define
\[
 R_b(l,u;x)=\int_l^u e^{-\rho t}b x f(t)e^{-b x A(t)}\dd t .
\]
At an integer markdown date $j$ the conditional value including salvage is
\begin{equation}\label{eq:daily}
 p R_1(0,j;x)+q\,e^{(\kappa-1)xA(j)}R_\kappa(j,T;x)
       +v e^{-\rho T-x[\kappa-(\kappa-1)A(j)]}.
\end{equation}
The exponential factor adjusts the survival probability through time $j$ for the regular-price arrival rate before the cut. The item must still be unsold at $j$ for the cut to apply. For an uncertain baseline take the weighted mean of these values at a common date, then maximize over $j$. Averaging separate statewise maxima would give the advertiser knowledge it does not have.

Table~\ref{tab:spend} and Figure~\ref{fig:spend} use daily review and a grid of 4097 budget shares.
\begin{table}[H]\centering
\caption{A single budget for the fading and growing products with daily price reviews. Both items are marked down on day zero at the displayed grid optima. The value in the last column is the gain over an equal split at the same rate, computed before rounding.}\label{tab:spend}
\small\begin{tabular*}{.98\linewidth}{@{\extracolsep{\fill}}rrrrrr@{}}
\toprule
$\rho$ & Grid index & Share for $H$ (\%) & Best receipts & Equal split & Gain\\\midrule
0&1543&37.671&0.779165&0.777572&0.001593\\
0.005&1682&41.064&0.742910&0.741753&0.001157\\
0.010&1818&44.385&0.710807&0.710084&0.000723\\
0.020&2083&50.854&0.657060&0.657045&0.000016\\
0.030&2343&57.202&0.614568&0.613549&0.001019\\
\bottomrule
\end{tabular*}
\end{table}
We evaluate all $4097$ shares $i/4096$. Precomputing forward and backward cumulative cash-flow integrals makes evaluation linear in the number of dates per share. The code compares 12- and 20-node Gauss integration within each day and recomputes the winning cash flows by adaptive quadrature. These are grid optima. They establish neither global monotonicity of the best share in the rate nor a universal preference for the product with the higher initial demand rate.

\fig{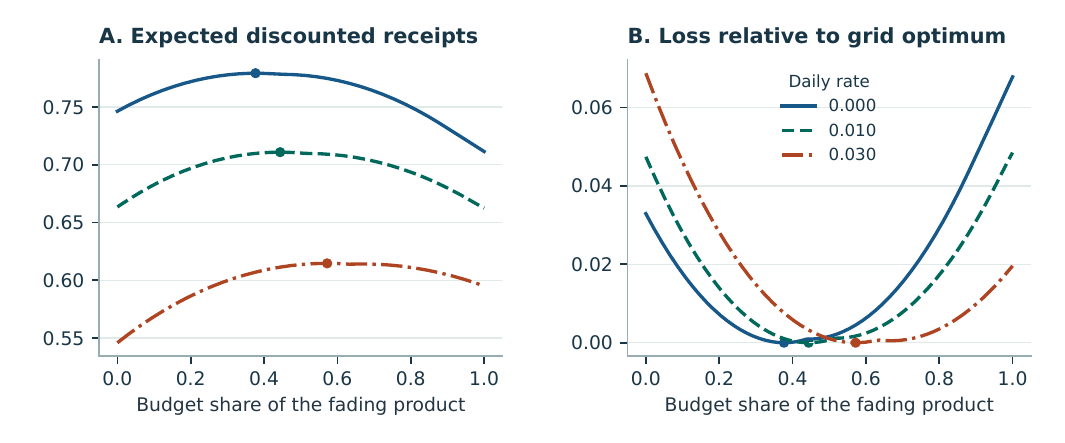}{Both panels use daily price reviews. The markers give the best grid shares. On the right each curve is measured against its own best value. This shows how little can be lost by a simple split close to the optimum.}{fig:spend}
At zero interest the best fading-product share falls from about $40.90\%$ with continuous pricing to $37.67\%$ under daily review. The early cut at about $0.372$ days was no longer available. Increasing the daily discount rate to $0.03$ pushes the best grid share above one half. At $\rho=0.02$ the advantage over equal division is only $0.000016$. The operational question is whether such small differences justify additional coordination and estimation.

\section{How much accuracy does the decision require?}
Suppose $\hat J$ approximates the expected return $J$ uniformly to within $\delta$ on the allowed set of budgets and dates. If the estimated return $\hat J(\hat b)$ at the chosen action is within $\eta$ of its maximum, then
\[
 J(b^*)-J(\hat b)\le 2\delta+\eta .
\]
Insert and subtract both approximate returns to prove the inequality. A reported gain below $2\delta$ over a fixed policy can change sign under perturbations allowed by this error bound. This warning concerns objective values, even when the location of the optimum changes sharply.

For instance, keep the zero-interest continuous-time split chosen at response $0.4$ for the growing product. If the actual response is $0.36$ and the dates are reoptimized, receipts at this fixed split fall to about $0.762723$ compared with $0.762784$ at an equal split. A modest error in a single input reverses the ranking. This is a reason to compare a proposed allocation with a stable feasible benchmark on held-out campaigns.

\subsection{Multiple products under a single exposure limit}
Consider $n$ products with known baseline volumes $R_i$. Assume that expected receipts add across products and that spending $b_i$ increases volume by $\beta_i b_i$, with $b_i\ge0$ and $\sum_i b_i\le B$. At the prices of Section~\ref{sec:price} and zero interest the known-volume function in Appendix~\ref{app:num} is increasing and concave. The marginal receipt as a function of $x$ is $1.2e^{-2x}$ for $x\le R_*$ and $0.6e^{R_*-x}$ thereafter. It is continuous and strictly decreasing.

Consequently, for strictly positive effects and $B>0$, a common shadow value $\zeta>0$ gives the unique allocation
\[
 b_i=\frac{(x_i(\zeta)-R_i)_+}{\beta_i},\qquad
 x_i(\zeta)=\begin{cases}
 0,&\zeta/\beta_i\ge1.2,\\
 \tfrac12\log(1.2\beta_i/\zeta),&0.6\le\zeta/\beta_i<1.2,\\
 R_*+\log(0.6\beta_i/\zeta),&\zeta/\beta_i<0.6.
 \end{cases}
\]
Choose $\zeta$ to exhaust $B$. Each active product then has marginal return $\zeta$ and every inactive product has marginal return at most $\zeta$. The supporting tangent inequality proves global optimality after summation. The budget equation has a solution by continuity and is strictly decreasing wherever its left side is positive. Correlations between products are harmless for fixed additive decisions. Joint learning from sales and substitution would alter the objective.

\subsection{What can be decided before the signal?}
A campaign can commit to the entire split, to a menu of feasible orders and prices, or only to a ceiling. These arrangements have different values of information. Precomputing a small menu reduces execution time. It can also change which observations are worth buying. The final comparison in Section~\ref{sec:menus} holds the products fixed and varies the actions available after the pilot.
\FloatBarrier
\bookpart{4}{Advance orders and decisions}
\chapter{Which preorders are worth observing?}\label{ch:pre}
\opening{An advance order reveals a date and promises a delivery. We first separate these two roles, then characterize the most informative schedules under a single expected quota.}
\section{What a preorder reveals and what the seller must deliver}\label{sec:pre}
\subsection{Observable events}
We use \emph{booking} and \emph{preorder} interchangeably for an order placed $h$ time units before delivery.
In this section $u$ denotes a delivery date and $h>0$ the fixed time from preorder to delivery. In state $i$, potential requests indexed by delivery time form a Poisson process with rate $\lambda_i(u)$ and finite cumulative measure $\Lambda_i(t)=\int_{-\infty}^t\lambda_i(u)\dd u$. Independently, each buyer books at $u-h$ with probability $a(u)$ and otherwise orders at $u$. Participation depends only on delivery date. There are no cancellations, strategic delays or changes in the set of buyers. We first assume that all requests can be met, including by emergency supply. Acquisition of additional buyers is a separate question.

By independent marking \cite{lp}, conditional on $i$ the regular orders and preorders indexed by placement time are independent processes with rates
\begin{equation}\label{eq:split}
 \lambda_i^{\rm reg}(t)=[1-a(t)]\lambda_i(t),\qquad
 \lambda_i^{\rm pre}(t)=a(t+h)\lambda_i(t+h).
\end{equation}
At $t$ all deliveries through $t$ and outstanding preorders due in $(t,t+h]$ are visible. Conditional on past delivery dates, marks on these past deliveries carry no additional information about the state.

\begin{prop}[Demand remaining over a supply horizon]\label{prop:inventory}
For $L>0$, let $O_{t,L}$ be the number already booked for delivery in $(t,t+L]$. Given state $i$ and $\F_t$, total requirements satisfy
\begin{equation}\label{eq:resid}
 D_{t,L}=O_{t,L}+Y_i,\quad
 Y_i\sim\Pois\left(\int_t^{t+L}\lambda_i(u)\dd u-
                    \int_t^{t+\min(h,L)}a(u)\lambda_i(u)\dd u\right).
\end{equation}
\end{prop}
\begin{proof}
Through $t+\min(h,L)$ only the regular component is still unobserved. Beyond $t+h$ both components remain unknown. Conditional on the state, independent increments and marking make these parts independent of observed events and each other. The known obligations enter exactly once.
\end{proof}
With unknown state, the law of the unobserved quantity $Y$ is the posterior mixture in \eqref{eq:resid}. Suppose emergency supply can cover all shortages by each due date at incremental unit cost $c_u>0$, while excess costs $c_o>0$. Increasing the reserve from $n$ to $n+1$ changes the expected linear cost by $(c_u+c_o)\Prb(Y\le n\mid\F_t)-c_u$. Take the smallest integer $n\ge0$ with conditional distribution function at least $c_u/(c_u+c_o)$. For $I_t$ units available before deliveries and no disposal credit for reducing stock, order $(O_{t,L}+n-I_t)_+$ and reserve the known commitments.

The quantile is a cost optimum. To see the need for a supply guarantee, take $h=1,L=2,a\equiv1$, no stock or open orders and mean one over the second day in each state. At equal costs the rule orders one unit. All future requests on the second day will become binding orders. Without emergency supply, shortage occurs with probability $1-2/e$ and the expected shortage is $1/e$. When $L\le h$, all binding orders due on the horizon are already observed. A hard acceptance cap for new orders changes the observation law. Later replenishment also requires dated feasibility checks.

\subsection{Counts and event times}
For constant $a$, let $A$ count deliveries through $t$, $O$ count all open orders and $N_{\rm reg},N_{\rm pre}$ be the counts by placement channel through $t$. Within each pair the components are conditionally independent and
\[
\begin{aligned}
 (\E_i A,\E_i O)&=(\Lambda_i(t),a[\Lambda_i(t+h)-\Lambda_i(t)]),\\
 (\E_i N_{\rm reg},\E_i N_{\rm pre})&=((1-a)\Lambda_i(t),a\Lambda_i(t+h)).
\end{aligned}
\]
From the dates obtain $(A,O)$. Given this pair simulate $Z\sim\Bin(A,a)$ and report $(A-Z,Z+O)$ to obtain the channel counts under either state. Adding them gives the total. These successive reductions cannot lower the optimal risk of any common decision problem about the state. With time-varying participation, recreating the marks may require the dates.

For the full history define $J(t)=\int_{-\infty}^t(\sqrt{\lambda_1(u)}-\sqrt{\lambda_0(u)})^2\dd u$ without advance sales. The Hellinger affinity is $\exp[-J(t)/2]$ \cite{les}. Splitting and translating the time axis give
\begin{equation}\label{eq:J}
 J_{a,h}(t)=(1-a)J(t)+aJ(t+h).
\end{equation}
For $J(t)<J_*\le J(t+h)$ the smallest participation that reaches level $J_*$ is $(J_*-J(t))/(J(t+h)-J(t))$. Zero suffices below this range and no feasible participation suffices above it. Risk at specified misclassification costs is computed directly below.

\topic{A limit to identification}
If participation and scale are both unknown, two positive channel means $u_0,v_0$ at one date cannot identify the shape. For any admissible cumulative profile $F$ positive at the two dates, choose $K=u_0/F(t)+v_0/F(t+h)$ and $a=v_0/[KF(t+h)]$. Then $\Lambda=KF$ reproduces the joint law of both channel counts. Discriminating between given profiles may require much less information than reconstructing an unrestricted wave.

\section{Which preorder schedules are maximal?}\label{sec:design}
\subsection{A quota in expectation}
First consider the preorders alone. At time $\tau$ we observe accepted orders for delivery in $I=(\tau,\tau+h]$, with placement times obtained by subtracting $h$. Both rates are positive and integrable on $I$ and $0<c\le r\le C<\infty$ almost everywhere, where
\[
 r(u)=\lambda_1(u)/\lambda_0(u),\qquad m(u)=w_0\lambda_0(u)+w_1\lambda_1(u).
\]
Choose a deterministic measurable participation schedule $0\le a\le\capm\le1$ before receiving the signal. Exact dates of accepted points are observed. The upper bound $\capm$ applies to each participation probability. The aggregate quota $B$ is an equality under the prior mixture, namely
\begin{equation}\label{eq:quota}
 B=\int_I a(u)m(u)\dd u,\qquad 0\le B\le\capm\int_I m(u)\dd u.
\end{equation}
The realized count is random. Stopping at $B$ would be a different experiment. Define
\[
 B_+=\capm\int_{\{r>1\}}m(u)\dd u,\qquad B_-=\capm\int_{\{r<1\}}m(u)\dd u.
\]
A schedule is \emph{universal} if it minimizes Bayes risk for every pair of strictly positive misclassification costs. The decision rule after observing the process may depend on these two costs. One experiment Blackwell dominates another if the latter can be generated from the former by a state-independent randomization \cite{blackwell}. A maximal experiment has no strictly dominating feasible alternative. We use infima over measurable randomized decision rules whenever a minimum need not exist.

\begin{theorem}[Universality and the maximal experiments]\label{th:univ}
A universal schedule fails to exist precisely when
\begin{equation}\label{eq:criterionB}
 \boxed{B_+>0,\quad B_->0,\quad 0<B<B_++B_-.}
\end{equation}
In every other case some schedule Blackwell dominates every feasible schedule. Under \eqref{eq:criterionB}, the maximal experiments, up to Blackwell equivalence, are indexed by
\begin{equation}\label{eq:share}
 \max(0,B-B_-)\le b_+\le\min(B,B_+).
\end{equation}
Spend $b_+$ on the highest values of $r>1$ and $B-b_+$ on the lowest values of $r<1$, using fractional selection at ties. Different $b_+$ give incomparable experiments. For a given decision problem on the two states with bounded losses, the infimal risk is minimized somewhere in this family.
\end{theorem}

\subsection{Proof of Theorem~\ref{th:univ}}
\begin{proof}
\emph{Necessary inequalities.}
Let $P_i^a$ be the observation laws, $L_a=\mathrm dP_1^a/\mathrm dP_0^a$. Divide weighted costs by $w_1c_1$ and put $k=w_0c_0/(w_1c_1)$. Choose state 1 when $L_a>k$. The normalized risk and the two partial moments satisfy
\begin{equation}\label{eq:k}
 V_a(k)=\E_0\min(k,L_a),\quad
 \E_0(L_a-k)_+=1-V_a(k),\quad \E_0(k-L_a)_+=k-V_a(k).
\end{equation}
For $z>0$ direct integration gives
\[
 z^p=p(p-1)\int_0^\infty k^{p-2}
 \begin{cases}(z-k)_+,&p>1,\\(k-z)_+,&p<0\end{cases}\dd k .
\]
Hence a universal schedule must maximize every moment $\E_0L_a^p$ for $p>1$ and $p<0$ by Tonelli. The same inequalities are necessary for pairwise dominance. This is the direction of comparison related to R\'enyi orders in \cite{mu}. No sufficiency of moment rankings is assumed.

\emph{From dates to moments.}
For observed points $u_j$, the likelihood ratio of state 1 to state 0 is
\[
 L_a=\exp\left(-\int_I a(\lambda_1-\lambda_0)\dd u\right)\prod_j r(u_j).
\]
Under state 0, conditional on $N=n\ge1$, the $n$ dates in uniformly random order are independent draws from a density proportional to $a\lambda_0$. Summing over the Poisson count gives
\begin{equation}\label{eq:moments}
 \log\E_0 L_a^p=\int_I am\,g_p(r)\dd u,\qquad
 g_p(r)=\frac{r^p-1-p(r-1)}{w_0+w_1 r}.
\end{equation}
This agrees with \cite{les}. The bounds on $r$ give finite moments of all real orders. At zero quota the log moment is zero.

\emph{The conflict between tails.}
Suppose positive quota is used on $r\le1$ while capacity remains on $r>1$. Some subset with $r\ge1+\delta$ for a fixed $\delta>0$ then has positive residual capacity, by countable exhaustion. Transfer a positive amount of quota, reducing $a$ proportionally on the first set and using a fraction of $\capm-a$ on the second. On the first set $g_p$ grows at most linearly as $p\to+\infty$. On the second its uniform lower bound grows exponentially up to a linear correction. A sufficiently high moment strictly increases. Universality therefore requires $\min(B,B_+)$ on $r>1$. Taking $p\to-\infty$ and a set $r\le1-\delta$ similarly requires $\min(B,B_-)$ on $r<1$. Under \eqref{eq:criterionB} these two amounts sum to more than $B$.

\emph{One-sided comparison.}
When $B=0$ there is nothing to compare. For $B\ge B_++B_-$ fill every informative date and use the balance on $r=1$. Any alternative follows by thinning the informative observations and generating state-independent neutral points.

Suppose $r\ge1$ almost everywhere and $0<B<B_+$. Write $\mu_a(\dd u)=a(u)m(u)\dd u$. Let $*$ index a schedule assigning capacity to the highest ratios first. Its measure satisfies
\[
 \mu_*\{r>z\}=\min\left(B,\capm\int_{\{r>z\}}m\dd u\right)\ge\mu_a\{r>z\}.
\]
Thus in increasing quantile coordinates $y\in(0,B)$ the ratios satisfy $r_*(y)\ge r_a(y)$. Randomize uniformly inside the rank interval of any atom. The reference measure is then Lebesgue measure and the two state densities are
\begin{equation}\label{eq:quant}
 1-w_1 d(r),\qquad 1+w_0 d(r),\qquad d(r)=\frac{r-1}{w_0+w_1r}.
\end{equation}
Here $d(r)$ is a contrast, distinct from the scalar price threshold in Section~\ref{sec:price}. It is nonnegative and increasing on this side. Retain each point independently with probability $\eta(y)=d(r_a(y))/d(r_*(y))$, taking $0/0=1$, and add independent Poisson noise of intensity $1-\eta(y)$. Both target intensities follow from \eqref{eq:quant}. Assign dates from the conditional distribution of $\mu_a/B$ given the ratio, common to the states since the densities depend only on $r$. Such a disintegration exists on a real interval. On $r\le1$ interchange the states and fill the smallest ratios first.

This explicit simulation uses the same thinning and noise operations as the Poisson channel degradation in \cite[Lemma~1]{laou}, following \cite{lapidoth}. Alternatively, on the positive side the relative jump $r-1$ and its product with the rate $1/(w_0+w_1r)$ are both ordered. With no diffusion, \cite[Corollary~5.2(i)]{bp} yields the corresponding convex comparison of likelihoods.

\emph{Two-sided comparison and maximality.}
Any mass assigned to neutral dates can first be moved to unused informative capacity, since neutral points can be simulated independently. At any remaining split compare the two disjoint sides separately. The one-sided construction on each side gives joint domination by conditional independence. This proves that every schedule is dominated by a member of \eqref{eq:share}.

When $b_+$ increases, a nested upper selection gains positive quota from $r>1$ and a nested lower selection loses it from $r<1$. For some $\delta>0$, a positive fraction of the additional quota is assigned to dates with $r\ge1+\delta$. Thus a large positive moment increases, and by the reverse argument a sufficiently negative moment decreases. Strict rankings in opposite directions exclude either dominance. All fractional choices within a tied level are equivalent by the conditional date representation. If a family member were strictly dominated, a family member dominating its challenger would strictly dominate it too, a contradiction. Conversely, every maximal schedule must be equivalent to one of its dominators in this family.

\emph{Existence for the schedule choice.}
Rescale losses to $[0,M]$. Nested representatives at two splits differing by $\delta$ have a common observation and each has a separate additional process of prior mean $\delta$. To compare the common observation with either extension, apply an $\epsilon$-optimal rule for the extension with its extra configuration set to empty. By coupling, the expected discrepancy is at most $M\delta$ since the probability of a nonempty addition is at most its mean. Let $\epsilon\downarrow0$. Both risks are between the common risk and that risk minus $M\delta$. Their difference in absolute value is at most $M\delta$. Continuity on the closed interval gives the minimum over splits.
\end{proof}
\begin{cor}[A final interval and common history]\label{cor:last}
If $r\ge1$ is nondecreasing, filling the last part of $I$ at $\capm$ until the quota is exhausted is optimal for every pair of misclassification costs. More generally, without a monotonicity restriction on $r$, the assertions of Theorem~\ref{th:univ} continue to hold after adjoining to every schedule the same conditionally independent history, provided its state laws are equivalent and its likelihood ratio has all real moments.
\end{cor}
\begin{proof}
The time order agrees with the ratio order. Preserve the history when simulating alternatives. If $H$ is its likelihood ratio, $\E_0[(HL_a)^p]=\E_0[H^p]\E_0[L_a^p]$ leaves every strict moment comparison unchanged. The risk continuity argument uses the same coupling.
\end{proof}
\subsection{Two periods with opposite rankings}
\label{sec:opposite}
Let the raw means be $(1,2)$ in state 0 and $(2,1)$ in state 1, with the same normalized time profile within each period. Use equal priors, cap one and quota $1.5$. Participation probabilities $s,1-s$ exhaust the quota. Writing $N_1,N_2$ for the accepted counts gives
\[
 L_s=e^{1-2s}2^{N_1-N_2},\qquad
 \log\E_0 L_s^2=(1+s)/2,\qquad
 \log\E_0 L_s^{-1}=1-s/2.
\]
Even these two moments distinguish every pair of splits in opposite directions. As Table~\ref{tab:two} shows, the endpoint schedules have the same Bayes risk when the misclassification costs are equal. Varying their ratio reverses the ranking.
\begin{table}[H]\centering
\caption{Bayes losses for $c_0=k$, $c_1=1$, including the equal prior weights. Lower losses within rows are bold.}\label{tab:two}
\small\setlength{\tabcolsep}{3pt}
\begin{tabular*}{.98\linewidth}{@{\extracolsep{\fill}}crr@{}}
\toprule
Cost ratio $k$ & First period only ($s=1$) & Second period only ($s=0$)\\\midrule
$1/2$ &0.225698&\textbf{0.209320}\\
$1$ &0.335123&0.335123\\
$2$ &\textbf{0.418640}&0.451396\\
\bottomrule
\end{tabular*}
\end{table}

\subsection{Preserving the distribution of total bookings}
Theorem~\ref{th:univ} fixes only the prior mean $B$. For nonlinear processing costs, we now also fix both state-specific mean counts. Write $\mu_i=\int_I a\lambda_i\dd u$ for the two state means and set $D=\mu_1-\mu_0$. Holding $B$ and $D$ fixed holds the entire count distribution fixed in each state, since $\mu_0=B-w_1D$ and $\mu_1=B+w_0D$. This extra constraint allows a different comparison even with ratios on both sides of one.

\begin{prop}[A count-preserving improvement]\label{prop:edges}
For each feasible pair of state means there is a schedule selecting both extremes of $r$, with one extreme possibly empty, that Blackwell dominates every schedule with those means. The simulation preserves the realized total number of points. With monotone $r$ the selected sets may be taken to be the two ends of the time interval.
\end{prop}
\begin{proof}
The zero and full quotas are immediate. For an intermediate quota push $\capm m(u)\dd u$ and $a(u)m(u)\dd u$ forward by $d(r)$ in \eqref{eq:quant}, obtaining measures $\eta$ and $\nu\le\eta$ on a compact subset of the real line. The selected measure has mass $B$ and first moment $D$. Let $M=\eta(\mathbb R)$ and write $q_\eta$ for its increasing quantile indexed by mass in $(0,M)$. For $x\in[0,B]$ take quantile intervals $(0,x)$ and $(M-B+x,M)$. Their first moment is
\[
 H(x)=\int_0^x q_\eta(y)\dd y+\int_{M-B+x}^M q_\eta(y)\dd y.
\]
It is continuous and nonincreasing. The endpoints are the largest and smallest attainable first moments, by moving mass to the right or left. Choose $x$ with $H(x)=D$, splitting atoms as needed. Call the resulting submeasure $\nu_*$.

For every finite convex function $\phi$ on the line, $\int\phi\dd\nu_*\ge\int\phi\dd\nu$. Indeed, join its values at the two cutoffs by a line. Relative to the line the function is nonnegative outside the cutoffs and nonpositive inside. The signed measure $\nu_*-\nu$ has the corresponding signs there. The line integrates to zero against this difference. At coincident cutoffs use a supporting line. An empty tail can use the extreme support point as cutoff. This is the one-dimensional extremal submeasure construction, equivalently applied to the rejected mass in \cite[Example~4.7]{bj}.

By the martingale coupling theorem \cite[Theorem~2.6]{bj}, there are $X\sim\nu/B$ and $Y\sim\nu_*/B$ with $\E[Y\mid X]=X$. For each observed $Y$ independently draw $X$ using the reverse conditional kernel. In state 0 the resulting intensity on a measurable set $A$ is
\[
 B\E[(1-w_1Y)\one_{\{X\in A\}}]
 =B\E[(1-w_1X)\one_{\{X\in A\}}],
\]
and similarly in state 1 with $1+w_0Y$. Recover the target dates conditionally on $X$ as in Theorem~\ref{th:univ}. The marking theorem \cite{lp} gives the required point process. Every step produces one point per input point. For monotone $r$ the tails are intervals, with arbitrary consistent choices inside ties.
\end{proof}
\topic{Conditions for strict improvement}
For $B>0$, \eqref{eq:moments} gives
\[
 \log \E_0 L_a^2=\int\frac{z^2}{1-w_1 z}\,\nu(\dd z).
\]
The integrand has second derivative $2/(1-w_1z)^3>0$ on the support. Under the coupling in the proof, conditional Jensen is strict unless $Y=X$ almost surely. Thus, if the selected contrast measures differ, the two experiments cannot be equivalent. If the measures coincide, resampling dates within contrast levels gives equivalence. A strict comparison of experiments need not improve the risk at every particular pair of misclassification costs.

Consequently, a bounded decision loss about the state plus a tariff on the total number of bookings can be minimized at fixed $B$ by varying a single split between the two extremes. Assume absolute integrability of the tariff at all attainable state means. Indeed, nested selections in each tail vary continuously in mass, hence in state means and in Bayes risk by the coupling in Theorem~\ref{th:univ}. Ties may be split fractionally. For a state with largest attainable mean $M$, each Poisson mass at a smaller mean is at most $e^M$ times its counterpart at $M$. Dominated convergence therefore gives continuity of the expected tariff. The split ranges over a compact interval.

If the tariff depends on delivery dates, moving the observed points can change costs. The two extremes of the ratio need not occur at opposite ends of the calendar when $r$ is nonmonotone.

\begin{cor}[Convex processing costs]\label{cor:convex}
Suppose $r\ge1$ throughout $I$. At fixed $B$, selecting the highest ratios maximizes the expected cost of every discretely convex tariff of polynomial growth on the total count.
\end{cor}
\begin{proof}
The selection maximizes $D=\int_I d(r)am\dd u\ge0$. For a tariff $\phi$, let $C(x)=\E\phi(N)$ at $N\sim\Pois(x)$. Differentiation of the Poisson series gives $C''(x)=\E[\phi(N+2)-2\phi(N+1)+\phi(N)]\ge0$. The derivative of prior cost with respect to $D$ is
$w_0w_1[C'(B+w_0D)-C'(B-w_1D)]\ge0$.
\end{proof}
An excess-unit charge is convex. A fixed penalty for exceeding a threshold of 70 is not. We compute both the event probability and the expected excess in Section~\ref{sec:exp}.

\chapter{Using the signal and honoring the order}\label{ch:applications}
\opening{We choose observations for a specific menu of actions, measure the price of overload and return to the market of Chapter~\ref{ch:supply}. The last decision is how to evaluate a program that can change who buys.}
\section{Choosing the signal for a commercial decision}\label{sec:joint}
\subsection{Which errors matter?}
Let $\pi_a$ be the posterior after the pilot under schedule $a$, and let $K(a)$ be a separately incurred expected cost. Conditional on the scenario, the subsequent revenues of each plan have means $G_{ij}$ independent of the pilot outcome and design. This condition is natural for a pilot and a separate group of stores. It can fail for a store obliged to supply its own pilot customers.

\begin{cor}[Finite menus and binary risks]\label{cor:menu}
For the envelope \eqref{eq:envelope}, let $t_l$ be its distinct interior kinks and $\Delta_l$ the positive jumps in slope. Put
\[
 R_a(t)=\E\min\{t(1-\pi_a),(1-t)\pi_a\}.
\]
The ex ante net value of the menu is
\begin{equation}\label{eq:menu}
 \E U(\pi_a)-K(a)=w_0 U(0)+w_1 U(1)-\sum_l\Delta_l R_a(t_l)-K(a).
\end{equation}
\end{cor}
\begin{proof}
For a finite menu the slope jumps play the role of point masses in the representation of \cite[Section~2.4]{reid}. See also the binary decomposition in \cite[Section~4.3, Lemma~4]{oliv}. The tent $h_t(x)=\min\{t(1-x),(1-t)x\}$ vanishes at both endpoints and its slope falls by one at $t$. Thus $U+\sum_l\Delta_l h_{t_l}$ is affine with endpoint values $U(0),U(1)$. Take expectations and use $\E\pi_a=w_1$. With no interior kink, all information has zero value for this menu.
\end{proof}
If a separate shelf choice is made from the same observation, all combinations of shelf and campaign decisions are feasible, and misclassification costs are additional, include
$(c_0+c_1)R_a(c_0/(c_0+c_1))$ in the losses. This addition would double count a shelf effect already included in the campaign payoffs. At constant $K$ under the quota, Theorem~\ref{th:univ} reduces the joint design to the maximal schedules. With an aggregate processing charge, Proposition~\ref{prop:edges} applies instead.

\subsection{A pilot for two products}
Use the two products of Section~\ref{sec:params}. The state changes the baseline of $C$ from $0.01$ to $1$, leaving $R_H=0.20$. Each action fixes one budget share and two markdown dates expressed as fractions of the respective profiles. The three plans in Table~\ref{tab:menu} are obtained by optimizing for the low state, the original prior $w_1=0.04$ and the high state, respectively. Their receipts are sums of \eqref{eq:markdown}. The menu will be held fixed as the test population changes.
\begin{table}[H]\centering
\caption{Fixed campaign plans. Each $z$ is a fraction of the regular-price volume before the cut. Values use unrounded plans.}\label{tab:menu}
\small\setlength{\tabcolsep}{3pt}
\begin{tabular*}{.98\linewidth}{@{\extracolsep{\fill}}crrrrr@{}}
\toprule
Plan $j$ & $b_H$ & $z_H$ & $z_C$ & $G_{0j}$ & $G_{1j}$\\\midrule
1 &0.381977 &0.113596&0&0.767357&1.076539\\
2 &0.408966 &0.143169&0&0.767221&1.083151\\
3 &1&0.504895&0.653426&0.688613&1.266477\\
\bottomrule
\end{tabular*}
\end{table}
The upper envelope changes plans near $0.020189$ and $0.300106$. Plan 1 is preferred below the first threshold, plan 2 between them and plan 3 above the second. When the second product is likely to sell without support, the campaign spends more on the first. Without a pilot the original prior selects plan 2.

Reverse the order of the two periods in Section~\ref{sec:opposite}. Keep the three campaign plans fixed, including the second plan designed for $w_1=0.04$. Start with raw means $(2,1)$ and $(1,2)$, equal priors and quota one. Put share $s$ in the first period, giving participation levels $2s/3$ and $2(1-s)/3$. Write $p_i(n,m)$ for the product of the two resulting Poisson probabilities in state $i$. Dates within each period have the same normalized distribution in either state. The minimum equal-cost error and maximum expected receipts are
\begin{align}
 E_s&=\sum_{n,m\ge0}\min\{w_0p_0(n,m),\,w_1p_1(n,m)\},\nonumber\\
 G_s&=\sum_{n,m\ge0}\max_j\{w_0p_0(n,m)G_{0j}+w_1p_1(n,m)G_{1j}\}.\label{eq:example}
\end{align}
\begin{table}[H]\centering
\caption{Five allocations of expected bookings for the pilot with equal prior weights. Bold entries are best within columns. The error in the last column enters as a probability.}\label{tab:joint}
\small\setlength{\tabcolsep}{3pt}
\begin{tabular*}{.98\linewidth}{@{\extracolsep{\fill}}crrr@{}}
\toprule
$s$ & Error (\%) & $G_s$ & $G_s-0.05 E_s$\\\midrule
0 &37.509&0.977545&0.958790\\
0.25 &\textbf{36.537}&0.979241&0.960973\\
0.50 &38.851&0.979645&0.960219\\
0.75 &\textbf{36.537}&0.980544&\textbf{0.962276}\\
1 &37.509&\textbf{0.980696}&0.961942\\
\bottomrule
\end{tabular*}
\end{table}
Among the five schedules in Table~\ref{tab:joint}, the best campaign receipts occur at $s=1$. The smallest error occurs at $s=0.25$ and $0.75$. With a separate shelf error costing $0.05$, the best split is $0.75$. The last two rows exchange rank at a cost of about $0.015602$ using the unrounded values. This crossing compares only those two rows.

\fig{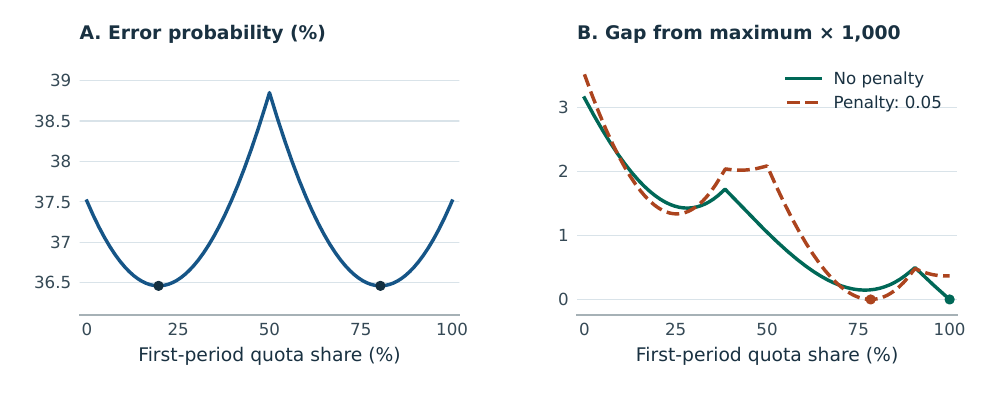}{Error probability and shortfall from the best receipts across pilot schedules for the three-plan menu. Each curve on the right uses its own maximum, with or without a shelf penalty.}{fig:joint}
On the finer grid of $100\,001$ evenly spaced shares in Figure~\ref{fig:joint}, the minimum error is $0.364589$ near $0.19627$ and $0.80373$. The largest receipts still occur at $1$. With the extra error cost of $0.05$, the best grid point is $0.78376$ and the net value $0.962311$. Refining the five choices adds only $0.000035$. The calibration of the shelf loss matters more here than exact implementation of the split.

Subtract the receipts of each plan from the best receipts within its state. The statewise ranges of these losses are about $0.078744$ and $0.189938$. Including the shelf loss gives a bound of $0.24$. By the coupling in Theorem~\ref{th:univ}, the objective loss from discretizing $s$ is at most $0.24\cdot 5\cdot10^{-6}=1.2\cdot10^{-6}$ when $B=1$. Such a bound on value does not locate the maximizing argument.

\subsection{Rare high demand and a larger menu}
\label{sec:menus}
For $r\in\{2,3\}$ and $B\in\{1,4\}$, let the two states have raw mean vectors $(4r,4)$ and $(4,4r)$. The state-1 to state-0 intensity ratio is $1/r$ in the first period and $r$ in the second. Matching the two expected quota shares gives accepted means
\[
 \left(\frac{r s B}{w_0r+w_1},\frac{(1-s)B}{w_0+w_1r}\right),
 \qquad
 \left(\frac{sB}{w_0r+w_1},\frac{r(1-s)B}{w_0+w_1r}\right).
\]
The first row of Table~\ref{tab:factor} reproduces the previous experiment with lower participation in a larger potential market. All probabilities of participation are feasible.
\begin{table}[H]\centering
\caption{Results on a grid with step $10^{-5}$. The first two share columns give the error minimizers and the receipts maximizer. The last two columns report their respective objective values.}\label{tab:factor}
\small\setlength{\tabcolsep}{3pt}
\begin{tabular*}{.98\linewidth}{@{\extracolsep{\fill}}rrrlrrr@{}}
\toprule
$w_1$ & $r$ & $B$ & Best $s$ for error & Best $s$ for $G$ & $\min E_s$ & $\max G_s$\\\midrule
0.50&2&1&0.19627 and 0.80373&1&0.364589&0.980696\\
0.50&2&4&0.04101 and 0.95899&0.93791&0.247076&0.990283\\
0.50&3&1&0.17412 and 0.82588&1&0.297154&0.986657\\
0.50&3&4&0.01381 and 0.98619&1&0.146699&1.000833\\
\midrule
0.04&2&1&0.03646&0&0.039905&0.779972\\
0.04&2&4&0&0.01743&0.035838&0.781303\\
0.04&3&1&0&0&0.036584&0.781003\\
0.04&3&4&0&0.00736&0.017829&0.784624\\
\bottomrule
\end{tabular*}
\end{table}
For $w_1=0.04$, $r=3$ and $B=4$, the two criteria both favor $s=0$ on the five-point grid. On the finer grid the following values separate them.
\[
\begin{array}{c|cc}
s&E_s&G_s\\ \hline
0&0.017828972&0.784621342\\
0.00736&0.017908514&0.784623735\\
0.01000&0.017943178&0.784623432
\end{array}
\]
Moving $0.736\%$ of the quota to the first period adds about $2.393\cdot10^{-6}$ units of regular price and raises error by $0.00795$ percentage points. At cost $0.05$ the best grid split becomes $0.00176$. The much larger change to $s=1$ leaves error at $4\%$ and receipts at $0.780546$.

Finally return to $w_1=0.5,r=2,B=1$. Add a fourth plan with $(b_H,z_H,z_C)=(0.60,0.30,0.50)$ and payoffs $(0.744835,1.212057)$ rounded. Then allow a fresh choice of budget and markdown dates after each signal, approximating the budget by $8193$ nodes and optimizing the dates at each node.
\begin{table}[H]\centering
\caption{Expected receipts for five schedules as the choices available after the pilot expand. The last column optimizes the two dates at each budget node.}\label{tab:free}
\small\setlength{\tabcolsep}{3pt}
\begin{tabular*}{.98\linewidth}{@{\extracolsep{\fill}}crrr@{}}
\toprule
$s$ & Three plans & Four plans & Reoptimization\\\midrule
0&0.977545&0.984864&0.986662\\
0.25&0.979241&\textbf{0.985516}&0.986718\\
0.50&0.979645&0.984455&0.986779\\
0.75&0.980544&0.985490&0.986859\\
1&\textbf{0.980696}&0.985213&\textbf{0.986985}\\
\bottomrule
\end{tabular*}
\end{table}
Among the five schedules in Table~\ref{tab:free}, the maximizing share shifts from $1$ to $0.25$ and back to $1$ as the available actions change. A pilot designed for a small menu may need to be reconsidered as soon as the seller can respond more flexibly. Among the five designs the spread under reoptimization is less than $0.00033$. The differences do not by themselves justify an expensive change of procedure.
\FloatBarrier
\section{How much earlier can the shelf decision be made?}\label{sec:exp}
\subsection{Two waves that agree early}
Return to \eqref{eq:profiles} with equally likely scenarios and equal misclassification costs. The total volumes are 1000 and 4000, and the peaks are on days 0 and 14. Both cumulative intensities are asymptotic to $1000x$ as $x\downarrow0$. Their intensity ratio $[(1+x)/(1+x/4)]^2$ increases strictly from 1 to 16. The history is thus covered by Corollary~\ref{cor:last}. Let $T=-15$ and use the irreversible shelf transition of Section~\ref{sec:deadline}. At the decision date $\tau=-21$ a preorder lead time $h=14$ permits observation through day $-7$ for participating buyers. For comparison with \eqref{eq:J}, $J(-21)\simeq0.292894$ and $J(-7)\simeq10.625585$.

Table~\ref{tab:channels} compares the four records in Section~\ref{sec:pre}. Even with no advance sales, arrival dates improve on the count because the intensity ratio changes over the observed past.
\begin{table}[H]\centering
\caption{Misclassification probability on day $-21$ in percent by participation rate and information retained. The channel counts distinguish regular orders from preorders.}\label{tab:channels}
\small\setlength{\tabcolsep}{3pt}
\begin{tabular*}{.98\linewidth}{@{\extracolsep{\fill}}crrrr@{}}
\toprule
$a$ & Total only & Two channels & Delivered and open & Exact dates\\\midrule
0\,\% &31.97&31.97&31.97&29.42\\
5\,\% &25.29&21.79&20.28&18.41\\
10\,\% &19.93&15.92&14.04&12.47\\
20\,\% &12.28&9.16&7.33&6.22\\
30\,\% &7.52&5.52&4.03&3.27\\
\bottomrule
\end{tabular*}
\end{table}
With only the two channel counts, increasing participation from zero to $20\%$ moves the first time the error probability falls to $10\%$ from day $-13.47219$ to day $-21.32259$. With full records the dates are $-14.58427$ and $-22.52566$. The gains are $7.8504$ and $7.9414$ days, respectively, or eight days under daily review. At the shelf deadline the two-channel record with $20\%$ participation is adequate for the target. The pooled count is inadequate. The calculation uses fixed participation and specified profiles, without estimation error.

\subsection{When should the program be open?}
Take $\capm=0.4$ and $B=600/11\simeq54.55$, half the available mass at the cap over delivery dates $(-21,-7]$. The midpoint by mass $m(u)\dd u$ is day $-12.269835$ for delivery, hence day $-26.269835$ for placement. Open at the cap on either half, or choose $20\%$ participation throughout. Only the outstanding bookings are subject to this quota. The earlier delivery history is common to the schedules.
\begin{table}[H]\centering
\caption{Order-placement windows at quota $600/11$. The last two columns give error probabilities for the indicated observation records on day $-21$.}\label{tab:plans}
\small\setlength{\tabcolsep}{3pt}
\begin{tabular*}{.98\linewidth}{@{\extracolsep{\fill}}llrrr@{}}
\toprule
Plan & Order dates & Participation & Delivered and open & Exact dates\\\midrule
Early & $(-35,\,-26.27]$ &40\,\%&13.22\,\%&12.13\,\%\\
Uniform & $(-35,\,-21]$ &20\,\%&7.33\,\%&6.22\,\%\\
Late & $(-26.27,\,-21]$ &40\,\%&3.59\,\%&3.34\,\%\\
\bottomrule
\end{tabular*}
\end{table}
Both intensities are increasing. The reason for favoring late participation for state classification is that the ratio also increases and exceeds one. A high absolute rate on its own would not imply Corollary~\ref{cor:last}.
Figure~\ref{fig:risks} uses delivery dates for the demand profiles and compares classification errors at the same decision date.
\fig{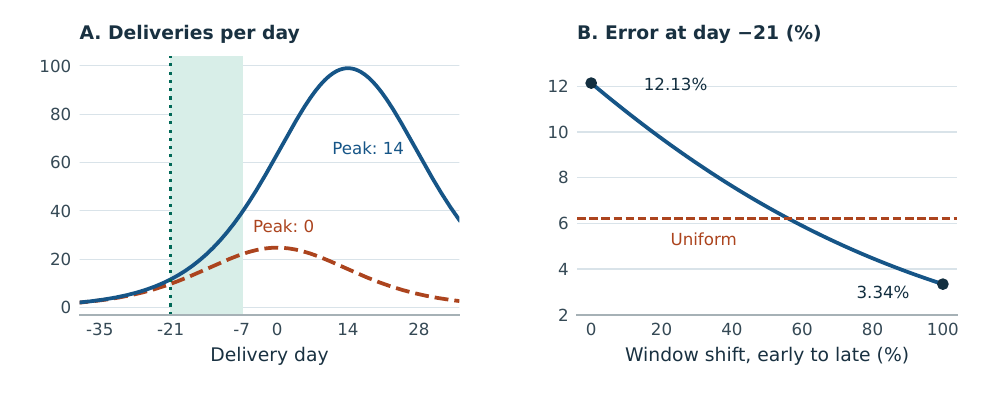}{The shaded interval marks eligible delivery dates. Orders for these dates are placed 14 days earlier. The right panel moves a fixed-mass window at 40\% participation from its earliest to its latest position. The dashed line in panel B is uniform participation at 20\%.}{fig:risks}

Suppose a wrong decision costs 30\,000 rubles (RUB). With exact dates the late plan saves
\[
 30\,000(0.294182544-0.033417770)\simeq 7\,822.94\ \mathrm{RUB}
\]
over no program and RUB~$862.70$ over uniform participation. The former saving supports a concession of up to RUB~$143.42$ per expected booking if all other effects cancel. This is a break-even calculation at fixed participation. Finding an optimal concession requires a response curve.

\subsection{A charge for exceeding capacity}
Every order is accepted, with extra processing costs starting at the 71st booking. For a Poisson count of mean $\mu$, shifting indices in the sum yields
\[
 \E_\mu(N-70)_+=\mu\Prb_\mu(N\ge70)-70\Prb_\mu(N>70).
\]
Average this quantity across the two states. Evaluating it at the prior mean would erase the differences in Table~\ref{tab:capacity}.
\begin{table}[H]\centering
\caption{Open bookings by state and prior mixture overload at the threshold of 70. All three plans have the same expected total.}\label{tab:capacity}
\small\setlength{\tabcolsep}{3pt}
\begin{tabular*}{.98\linewidth}{@{\extracolsep{\fill}}lrrrr@{}}
\toprule
Plan & $\E_0 N$ & $\E_1 N$ & $\Prb(N>70)$ & $\E(N-70)_+$\\\midrule
Early & 47.085 & 62.006 & 7.08\,\% & 0.33814\\
Uniform & 44.444 & 64.646 & 11.52\,\% & 0.62438\\
Late & 41.804 & 67.287 & 17.07\,\% & 1.05505\\
\bottomrule
\end{tabular*}
\end{table}
For a tariff $c$ per extra booking, compare $30\,000\,\risk+c\E(N-70)_+$, where $\risk$ is the probability of a wrong shelf decision. Dividing the late plan's savings by its additional expected excess gives indifference with uniform participation at a charge of RUB~2,003.16. This is only a comparison of two policies.

Normalize $m(u)\dd u$ on the delivery interval to a probability measure. In its quantile coordinates open at $40\%$ on
\[
 [0,\xi/2]\ \cup\ [(1+\xi)/2,1],\qquad 0\le \xi\le1.
\]
At $\xi=0$ this is the late plan. At $\xi=1$ it is the early plan. Proposition~\ref{prop:edges} places an optimum of the aggregate-cost problem in this family. For the present strictly increasing ratio the signed mean difference decreases strictly with $\xi$. At $\xi\simeq0.493042486$ the state means match those of the uniform plan. In placement dates the two windows are approximately
\[
 (-35,-29.952949]\quad\text{and}\quad(-23.440401,-21].
\]
The agreement in count laws holds at the unrounded solution. The two designs have identical expected aggregate tariffs for every integrable function of the total. Yet the windows lower the error from $6.2175\%$ to $5.7036\%$, saving RUB~$154.17$ in expected decision cost. This strict improvement is a numerical property of this example. The general proposition gives a weak comparison.
Table~\ref{tab:split} compares the five designs. Figure~\ref{fig:cost} shows how the trade-off changes across splits.
\begin{table}[H]\centering
\caption{Expected loss at RUB~30,000 per error and RUB~2,000 per excess order. Count-matched windows preserve both conditional count laws. The best grid windows minimize computed loss on the stated grid.}\label{tab:split}
\small\setlength{\tabcolsep}{3pt}
\begin{tabular*}{.98\linewidth}{@{\extracolsep{\fill}}lrrrr@{}}
\toprule
Schedule & Error (\%) & Over 70 (\%) & Mean excess & Loss (RUB)\\\midrule
Early &12.1345&7.0820&0.33814&4316.65\\
Uniform &6.2175&11.5218&0.62438&3113.99\\
Late &3.3418&17.0669&1.05505&3112.63\\
Count-matched &5.7036&11.5218&0.62438&2959.82\\
Best on grid &4.7133&13.1834&0.74450&2902.99\\
\bottomrule
\end{tabular*}
\end{table}
At a charge of RUB~2,000, the best of 1001 equally spaced splits is $\xi=0.335$, with a loss of RUB~2,902.99. A local refinement gives $\xi\simeq0.33520$. The grid winner improves on the late plan by about RUB~$210$. The earlier pairwise break-even point is therefore a poor rule for choosing the program.
\fig{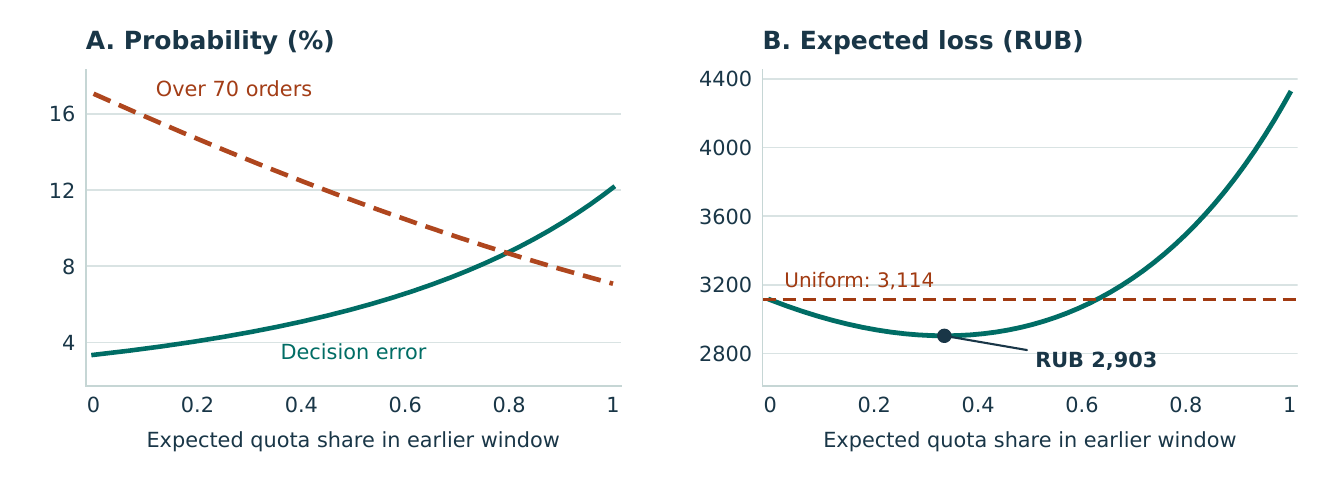}{Error and overload rates across two-window plans, and the associated expected loss at RUB~2,000 per excess order. The horizontal axis gives the fraction of the expected booking quota assigned to the earlier window.}{fig:cost}

\topic{Simulation check}
We also sampled the Poisson points directly, sharing the common part of each pair of designs. With $400\,000$ pairs per state and seed 912743, the simulated error reduction for the matched windows relative to the uniform plan was $0.0049275$ with Monte Carlo standard error $0.000320$. The integral calculation gives $0.005139$. The standard error measures simulation uncertainty under the assumed law.

As a separate check, sample the same total number of open bookings for both plans within each state. Map a common uniform quantile for each booking into its delivery date under each of the two normalized booking intensities. Share the completed history as well. This coupling preserves both marginal point processes because their respective total counts have the same Poisson law within a state. With 400\,000 pairs per state (seed 351721), the paired reduction is $0.0053075$ with standard error $0.0001287$. Both checks are consistent with the integral. The smaller standard error here reflects the coupling.

\topic{A different capacity constraint}
Allow five bookings per day without a surcharge on each of the 14 days. Write $N_d$ for bookings in a one-day interval and use $\sum_d(N_d-5)_+$ instead of $(N-70)_+$. The expected excesses for early, uniform, late and matched windows become $15.0563$, $7.7498$, $27.7056$ and $19.5259$. The late versus uniform break-even price falls to RUB~$43.23$ per extra booking. For matched windows the aggregate comparison had removed all tariff effects. With daily charges, even a price above roughly RUB~$13.09$ per extra booking overturns the saving of RUB~$154.17$. The choice of billing period can dominate the value of more accurate classification.
\FloatBarrier
\section{Connecting the signal back to supply}\label{sec:bridge}
The first two chapters asked whether an extra week of learning is valuable. Here the seller can obtain some of the information earlier. Keep the delivery target of Section~\ref{sec:marketexample} and the order date $-21$. The advance records are for deliveries through $-7$, so none is a direct commitment for the target day $[0,1]$. They affect that forward order solely by revising beliefs.

\subsection{From a classification threshold to a continuum of thresholds}
Let $\mathcal Y_a$ be the pilot record under schedule $a$. Assume that the pilot leaves the state-specific fractional moment unchanged, so $\E[D^\alpha\mid i,\mathcal Y_a]=m_i=\E[D^\alpha\mid i]$ almost surely for each state $i$ and every schedule. Assume $m_0,m_1>0$. With $h(x)=x^{1/\alpha}$ and $C=c^{1-\varepsilon}/(\varepsilon-1)$ as before, put
\[
 U_D(\pi)=C h((1-\pi)m_0+\pi m_1).
\]
This is optimal conditional surplus. The irreducible expected loss after learning the state is $L_* = C\sum_i w_i(\E[D\mid i]-h(m_i))$.

\begin{prop}[Supply as a weighted family of decisions]\label{prop:bridge}
With the risk notation of Corollary~\ref{cor:menu}, the expected loss under a pilot $a$ is
\[
 L_*+\int_0^1 R_a(t)\,
 C\varepsilon(\varepsilon-1)(m_1-m_0)^2
 \big((1-t)m_0+t m_1\big)^{\varepsilon-2}\dd t.
\]
At elasticity two the excess above $L_*$ is $(m_1-m_0)^2\E[\pi_a(1-\pi_a)]/c$.
\end{prop}
\begin{proof}
For a twice continuously differentiable convex function $U$, integrate by parts on $[0,x]$ and $[x,1]$ to obtain
\[
 (1-x)U(0)+xU(1)-U(x)
 =(1-x)\int_0^x tU''(t)\dd t+
 x\int_x^1 (1-t)U''(t)\dd t .
\]
The right side equals $\int_0^1 h_t(x)U''(t)\dd t$ with the tents used in Corollary~\ref{cor:menu}. Take expectations with $U=U_D$, differentiate and add $L_*$. For elasticity two the curvature is constant and the area under the tent as a function of $t$ is $x(1-x)/2$.
\end{proof}
This is the smooth representation corresponding to the finite-menu formula \cite[Corollary~3, (6)]{reid}. A shelf policy with equal penalties prices one threshold. A supply decision generally weights all thresholds. The distinction remains even when both decisions are made from exactly the same observations.

\begin{table}[H]\centering
\caption{One observation date, two downstream decisions. The first pair of numerical columns gives classification errors in percent. The second pair gives supply losses in percent of full-foresight surplus. Counts refer to deliveries and open orders. The cost optimum ($\xi=0.335$) minimizes the total cost in Table~\ref{tab:split} on its grid. The late plan minimizes each loss shown here.}\label{tab:planning}
\small\begin{tabular*}{.98\linewidth}{@{\extracolsep{\fill}}lrrrr@{}}
\toprule
Plan & Error, counts & Error, dates & Loss, counts & Loss, dates\\\midrule
None&31.9695&29.4183&4.3752&4.1121\\
Early&13.2213&12.1345&2.0322&1.8743\\
Uniform&7.3259&6.2175&1.1557&0.9856\\
Count-matched&7.3259&5.7036&1.1557&0.9063\\
Late&3.5888&3.3418&0.5759&0.5369\\
Cost optimum&5.9184&4.7133&0.9394&0.7523\\
\bottomrule
\end{tabular*}
\end{table}
\fig{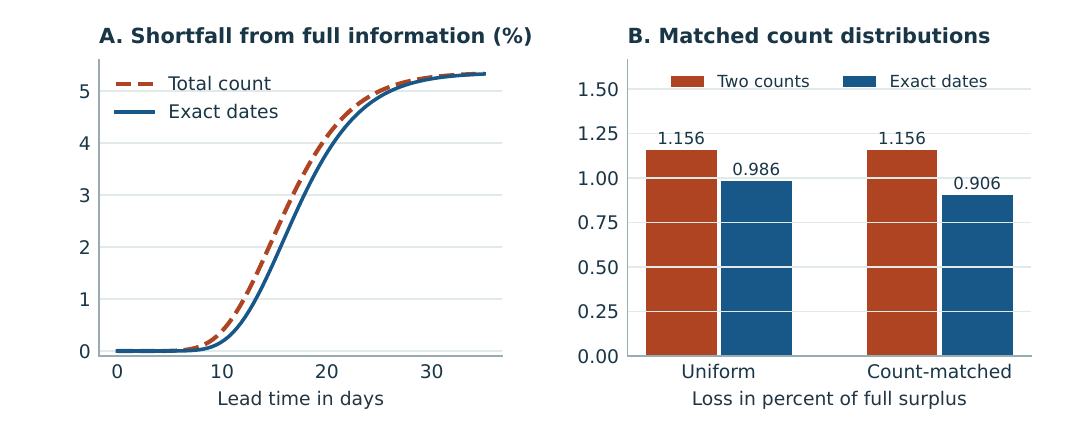}{On the left, the welfare cost of committing earlier without preorders. On the right, two plans match both count laws on day $-21$. The bars measure the percentage of expected full-foresight surplus lost.}{fig:supply}
Table~\ref{tab:planning} and Figure~\ref{fig:supply} illustrate a practical reason to retain delivery dates. Matching the distribution of the open-order count in each state makes the matched and uniform plans observationally identical to a procurement manager who sees only the two counts. For a procurement manager who also sees dates the expected supply loss falls from $0.9856\%$ to $0.9063\%$. A warehouse system that discards dates at ingestion would erase that gain. The result uses one fixed state-dependent target. If a commitment already reserves part of the target stock, the next section explains why this calculation must change.
\FloatBarrier
\section{Commitments, additional sales and identification}\label{sec:causal}
\subsection{The most informative orders can be the wrong orders to collect}
Consider two periods with conditionally independent Poisson demand, with means $(1,1)$ and $(1,3)$ in equally likely scenarios. Here $D_1$ denotes first-period demand in either state. Set the expected booking quota to one. Booking all first-period demand reveals nothing about the scenario but allows an exact reserve $Q=D_1$ for that period. Booking half of second-period demand instead gives a signal with different distributions in the two states. First-period demand still has the independent $\Pois(1)$ law. For loss $|Q-D_1|$, the optimal median is one and
\[
 \E|D_1-1|=2/e.
\]
Indeed, $D_1-1$ has mean zero and the negative part has expectation $\Prb(D_1=0)=1/e$. The early plan has zero loss. The distinction is between learning the scenario and observing part of the future realization itself. In the latter problem the state alone no longer describes the payoff-relevant uncertainty.

\subsection{What is a commitment worth?}
Let $n>0$ denote the expected number of fulfilled bookings. Let $M$ be the margin on an ordinary sale and $\delta$ the monetary concession for booking. A fraction $\gamma$ of the fulfilled bookings would otherwise have been ordinary sales by the same retailer. Suppose ordinary sales displaced by the program are confined to these buyers and all incremental buyers use preorders. With all amounts valued at one date, let $G$ denote planning savings and $C$ other incremental costs, excluding the margins and concessions already counted. Then
\begin{equation}\label{eq:money}
 \Delta\Pi=n[(1-\gamma)M-\delta]+G-C,\qquad
 \delta_{\max}=(1-\gamma)M+(G-C)/n.
\end{equation}
For $M=1000$, $\gamma=0.85$, $n=100$ and $G-C=5000$, break-even occurs at 200. If the buyers stay the same as in the pure timing model of Section~\ref{sec:pre}, $\gamma=1$. If the offer changes participation, mix or operating costs, evaluate $\Delta\Pi(\delta)$ with all of these responses included.

\subsection{Which quantities does a randomized offer identify?}
Fix the eligible population before randomization. Assume at most one purchase per person over the evaluation horizon. Let $Y_0,Y_1$ denote potential purchase indicators without and with the program and $P\le Y_1$ the indicator of a fulfilled preorder under the program. With random assignment, consistent measurement and no interference across assignment units, the observed arms identify $r_i=\E Y_i$ and $p_o=\E P>0$. Consider $\gamma=\Prb(Y_0=1\mid P=1)$. Assume first that $Y_1\ge Y_0$ almost surely. This monotonicity restriction on individuals cannot be deduced from differences of averages.

This is a binary selection problem. The relevant intersection lies inside the group with $Y_1=1$. The argument below applies the Fr\'echet bounds there. For $r_0>0$ the equivalent trimming argument retains a fraction $r_0/r_1$ of this group at either extreme of $P$, as in the selection approach of \cite{lee}. For the distinction between induced and inframarginal purchases in promotions see \cite{daljord}.
\begin{prop}[Displacement among fulfilled bookings]\label{prop:gamma}
Under monotonicity, if all additional sales are fulfilled preorders, $\gamma=1-(r_1-r_0)/p_o$. If some new customers can instead buy normally, the sharp bounds given only these marginal probabilities and restrictions are
\[
 \max\{0,(r_0+p_o-r_1)/p_o\}\le\gamma\le\min\{1,r_0/p_o\}.
\]
\end{prop}
\begin{proof}
In the first case $\{Y_1>Y_0\}=\{P=1,Y_0=0\}$, giving the equality. In the second case the two events $\{Y_0=1\}$ and $\{P=1\}$ are subsets of $\{Y_1=1\}$. Their overlap ranges from $\max(0,r_0+p_o-r_1)$ to $\min(r_0,p_o)$. Placing two sets of the required sizes inside an interval of length $r_1$ realizes every intermediate overlap.
\end{proof}
With $r_0=0.50$, $r_1=0.60$ and $p_o=0.20$, the first model gives $50\%$ displacement. The second permits any value from $50\%$ to $100\%$. Among 100 eligible people, 50 buy regardless and ten only under the program. Booking ten of the former and all ten new buyers gives the lower endpoint. Booking 20 existing buyers and allowing all new ones to buy normally gives the upper endpoint.

Without monotonicity, the same rates can arise from 40 always-buyers purchasing normally, 20 new buyers booking, ten lost buyers and 30 never-buyers. Then $\gamma=0$. Even so, with common unit margin the contribution per eligible person before other costs is identified as $M(r_1-r_0)-\delta p_o$. An analysis of participants alone omits both the new ordinary buyers and the lost buyers.

\subsection{A field design and a diagnostic for advertising response}
Group stores sharing a warehouse or a substantial customer base into clusters. Within comparable strata assign clusters to ordinary sales, cancellable reservations or prepaid orders. Within each reservation and prepaid arm, independently randomize access to the early signal for revising procurement. In the control clusters of each arm the procurement manager commits without access to the signal. Customer terms stay fixed and fulfillment staff honor commitments in both groups. The latter comparison measures the value of revising procurement under that program. It is interpretable as a pure information effect only if this is the sole operational difference. Cancellations require tracking both orders placed and orders fulfilled.

Measure contribution margin for all eligible customers, including nonbuyers, through the end of the return window. Record normal sales, bookings, cancellations, stockouts, emergency shipments and daily handling costs. Prespecify the loss of each shelf error, the feasible revision deadline, the primary outcome, the size of the test and its target power. Inference should use the level of random assignment. If estimates of participation and demand are used to choose the calendar, evaluate it on a separate set of clusters or a later season.

A distinct four-cell experiment can test the response specification used in Section~\ref{sec:price}. Independently randomize advertising exposure (off or on) and the price (regular or reduced). Hold the assigned price fixed until the first request or the end of the observation horizon, whichever comes first. Use a fixed horizon, the same distribution of baseline demand and a known intensity multiplier $\kappa$. Every unit must be available until the first request. For $z=1,\kappa$ let $P_0(z),P_1(z)$ be no-sale probabilities with advertising off and on. For a known common additive response $g$,
\[
 \frac1z\log\frac{P_0(z)}{P_1(z)}=g.
\]
With proportional exposure $X=aR$ for a fixed $a>1$, the same expression equals
\[
 \frac{\log A_z-\log A_{az}}{z}=\int_1^a m_{tz}\dd t.
\]
It decreases strictly with $z$ for nonconstant $R$ by the covariance argument in Proposition~\ref{prop:interval}. The comparison has no power to separate these specifications for constant baseline demand. Random treatment effects, endogenous price response, substitution and changes in customer timing can also invalidate the diagnostic. The four probabilities alone do not identify a general joint law of $(R,S)$.

\section{A decision record for one campaign}
The common example can be implemented with a small number of dated records. The following sequence also defines what can be reconstructed for a retrospective test.

\topic{Before day $-35$}
Specify the candidate profiles using earlier launches. Fix the prior before viewing the current record. To reproduce the full-history comparison, retain all observations through day $-35$ or their likelihood ratio. Define the baseline exposure rate, participation cap and expected quota, including the weights used to compute it. Decide whether processing is billed per calendar day or per program. Set the misclassification costs and available actions before choosing the observation window. For classification alone the final window is best in this example. For a charge on total bookings, optimize the split of the expected quota between windows at the two ends of the delivery interval. If charges apply by day, include dated counts in the objective.

\topic{From day $-35$ through day $-21$}
Store placement and promised delivery as separate timestamps. Record eligibility, offer terms, refusals and cancellations, including periods with no bookings. An accepted order moves from outstanding to fulfilled when delivered. It contributes one request to the model. A policy that stops accepting at a realized capacity limit must also log that stopping time. Its likelihood differs from the deterministic thinning likelihood used here.

\topic{At day $-21$}
Freeze the record and exposure calendar. Start with the prior log odds of state 1 and include the likelihood contribution through day $-35$ exactly once. For the new observations, add the log intensity ratios at observed dates and subtract the difference of integrated visible intensities. For a preorder placed at $s$, evaluate the intensity ratio at the promised delivery date $s+h$. An interval without orders still contributes the latter term. Use the resulting posterior to choose the shelf branch for day $-15$ and the forward order for day zero. A campaign can use these odds only when its payoffs refer to the same two scenarios. The numerical pilot in Section~\ref{sec:joint} has its own scenarios and requires its own update. Record the planned actions before implementation. Separate quantities already owed to customers from unobserved residual demand.

\topic{After fulfillment}
Reconcile delivered units to booking identifiers and count overflow by the actual charging rule. Evaluate incremental margin on the randomized population. Keep the forecast available at decision time distinct from the shape fitted to the completed trajectory. In particular, assigning each historical product an origin at its realized peak is acceptable for an ex post plot only. In deployment the calendar origin and the candidate peaks must have been specified using the information available when the decision was made.

\bookmarksetup{startatroot}
\chapter*{Conclusions and directions for research}
\addcontentsline{toc}{chapter}{Conclusions and directions for research}
\markboth{Conclusions}{}
The early growth of a finite market can be consistent with quite different future volumes. The sharp leading term in \eqref{eq:sharpKL} and the finite-pair lower bound quantify that ambiguity without an estimated peak. A procurement policy can react to it through a conditional moment, an editor through a feasible path and a seller through a time-limited choice of price and exposure. A common forecast need not give the same preferred observation design to all three decision makers.

The operational question is what can still be changed when a signal arrives. A speed limit sets a deadline for the shelf decision. The possible responses to the signal determine which errors matter. If bookings carry an aggregate processing charge, the retailer can first preserve the distribution of total bookings in each state and improve the selection of dates, then choose the desired difference in workload between states. Daily charges require a different comparison.
Theorem~\ref{th:univ} pinpoints when misclassification costs matter to the design itself. If both sides of the intensity ratio have positive informative capacity and a positive quota cannot cover them both, no single schedule is best at every pair of costs. At fixed state-specific means, a different comparison is possible because the total booking distributions are then fixed.

Consider one item and a single permanent cut under continuous review, with a common demand profile and zero discounting. With $m$ distinct positive advertising responses, the set of campaign scales for which an immediate markdown is optimal has at most $m$ connected components. This bound is sharp. Its practical relevance depends on the review calendar and the size of the revenue differences. On the information side the comparison uses two specified Poisson laws, exogenous observations, exact dates, a prespecified deterministic schedule of participation probabilities and a fixed expected number of bookings under the prior. A hard acceptance limit, sequential adaptation, customer substitution or a seller who also supplies the pilot stores introduces additional state variables. A natural next problem is to optimize the information collected and the inventory committed when both depend on the same realized orders.

\topic{Data and computation}
The numbered tables use specified models and synthetic calculations. The historical findings quoted from \cite{bns} have not been independently rerun. No retail observations were used. The accompanying replication package \texttt{Demand\_Waves\_Replication.zip} contains Python programs to reproduce the figures, numerical comparisons and consistency checks. The new simulated differences describe the models and do not estimate treatment effects in a retail population.

\topic{Use of generative AI}
OpenAI's ChatGPT assisted with mathematical formulation, derivation and checking of proofs, numerical code, literature searches, drafting and English editing.
\clearpage\appendix\gdef\partline{Computational appendices}
\bookmarksetup{startatroot}
\chapter{Numerical methods and error checks}\label{app:num}
\section{Budget and dates}
At the prices of Section~\ref{sec:params} the optimized receipts for a known volume $x$ are
\[
 V(x)=\begin{cases}
 0.7-0.6 e^{-2x},&x\le R_*,\\
 1-0.6e^{R_*-x},&x>R_* .
 \end{cases}
\]
The two pieces agree in value and derivative at $R_*$. For an uncertain baseline check the sign of $F'(0)$ and bisect the first-order equation if positive. For $0.36\le b_H\le0.46$, $H$ has an interior markdown and $C$ an immediate one. The latter follows by checking both endpoints and using Proposition~\ref{prop:interval}. The resulting objective is a constant minus two exponentials, strictly concave in this interval. With $A=\E e^{-2R_C}$ the maximizer and value are
\[
 b_H^*=\frac{R_*-0.2+0.8+\log[0.3/(0.48 A)]}{1.3}
 \simeq0.408965812,\qquad J(b_H^*)\simeq0.779857863.
\]
At fixed dates \eqref{eq:markdown} increases with added volume. For every cell $[l,u]$ outside the interval, an upper bound is $V_H(0.5u)+V_C(0.4(1-l))$, with the functions of incremental volume defined in \eqref{eq:budget}. At width $10^{-5}$ the largest computed bound is $0.779421467$. The calculation uses 53 bisections in double precision, without directed rounding. Plan 1 uses $A=e^{-0.02}$ in the same local expression. The two known-volume functions are concave and their sum for plan 3 has positive derivative even at $b_H=1$.

\topic{A global check without an outer grid}
For $0.35\le b=b_H\le0.80$, the endpoint values of $D(g)$ for $C$ at $g=0.26,0.08$ exceed $0.5009$ and $0.5952$, respectively. Proposition~\ref{prop:interval} gives $z_C=0$ throughout. Product $H$ has an interior markdown, so the strictly concave formula above holds on this larger interval. Outside it, fix any $z\in[0,1]$ for $C$. Its conditional derivative with respect to volume is
\[
 \varphi_x(z)=0.3z e^{-xz}+0.6(2-z)e^{-x(2-z)}.
\]
For $b<0.35$ the two possible volumes are at least $0.27$ and $1.26$. The derivative decreases with $x$. At $x=0.27$ it is concave in $z$, and its tangent at $0.45$ is below $0.734$ at both ends. At $x=1.26$ use $y e^{-xy}\le1/(ex)$ to obtain $0.9/(1.26e)<0.263$. Thus $0.4\E\varphi_x(z)<0.287$, while the optimized $H$ contribution has derivative in $b$ at least $0.3e^{R_*-0.375}>0.291$.

For $b>0.80$ the lower volume of $C$ is at most $0.09$, so $0.4\E\varphi_x(z)\ge0.4\cdot0.96\cdot0.9e^{-0.18}>0.288$. The corresponding $H$ derivative is at most $0.3e^{R_*-0.60}<0.233$. The total derivative therefore has the required strict sign uniformly in $z$ on each outer interval. Maximization over $z$ preserves these inequalities between values. This proves global optimality of the displayed split.

For a normalized logistic profile and chosen fraction $z_k$, set $y_k=L_k(0)+z_k[L_k(T)-L_k(0)]$. The date is $t_k^*+r_k^{-1}\log(y_k/(1-y_k))$. For the discounted example first accumulate trapezoidal integrals on $120\,001$ nodes, then compare the endpoints and stationary values by adaptive quadrature. In this deterministic example with the stated prices, stationarity at positive intensity means $W_\rho(t)=0.4$. Indeed
\[
 \frac{\dd}{\dd t}\left[e^{-\rho t-2A(t)}(W_\rho(t)-0.4)\right]
   =e^{-\rho t-2A(t)}(0.4\rho-0.6\lambda(t)).
\]
The equation $\lambda(t)=2\rho/3$ has at most two roots for these profiles. Splitting at the roots isolates the monotone segments. For peak day 26 and rate $0.03$, candidates occur near days $12.46$ and $24.05$. The latter gives the larger objective. The two computations of the reported values differ by less than $10^{-8}$.

\section{Two-period enumeration}
In \eqref{eq:example} the two counts are independent conditional on the scenario. We use both sums of probability products and conditional sums over the integer regions where each plan is optimal. The first period accounts for a fraction $s$ of the expected booking quota $B$. For the parameter combinations in Table~\ref{tab:factor} the two Poisson means in either state sum to at most $100/9$. The probability of either count exceeding 60 is at most the probability that a Poisson variable of mean $100/9$ exceeds 60, less than $4.44\cdot10^{-25}$. Receipts lie between zero and two. In the baseline $B=1,r=2,w_1=1/2$ calculation even a cutoff of 20 gives a tail below $4.62\cdot10^{-18}$.

For the rare state at $r=3,B=4$, the values at $s=0,0.00735,0.00736,0.00737,0.01$ were additionally computed by direct summation through 80 in each coordinate with 75 decimal digits. The difference $G_{0.00736}-G_{0.00737}$ is approximately $1.558\cdot10^{-12}$. Reporting the fine-grid locations should not be read as a claim of comparable operational precision.

For reoptimization, fix both dates at an optimum inside a budget cell. The absolute second derivative in the budget share is bounded by
$(0.5^2+0.4^2)(0.3+4\cdot0.6)=1.107$ since $z\le1$ and $u(z)\le2$. The loss from choosing the better endpoint is bounded by the interpolation error $1.107/(8\cdot8192^2)<2.07\cdot10^{-9}$. Reoptimizing dates at the endpoints can only improve them. This bound concerns the budget grid alone.

\section{Counts and first crossing times}
For conditionally independent counts with means $\mu_{ij}$ at equal priors and unit error losses the risk is
\[
 \tfrac12\sum_{\mathbf n}\min_{i=0,1}\prod_j
       \frac{\exp(-\mu_{ij})\mu_{ij}^{n_j}}{n_j!}.
\]
Zero means are interpreted as deterministic zeros. For a nonzero channel in \eqref{eq:profiles} with constant participation, both means and their ratio $\mu_1(t)/\mu_0(t)>1$ increase strictly. For $s<t$ let
\[
 c=\frac{\mu_1(s)-\mu_0(s)}{\mu_1(t)-\mu_0(t)},\qquad
 b=\mu_0(s)-c\mu_0(t).
\]
Then $0<c<1$ and $b\ge0$. Retain each event independently with probability $c$ and add independent $\Pois(b)$ noise to simulate the earlier count in both scenarios. Apply this to each channel. Every count vector has positive probability of giving the zero vector, so positive and negative differences between the two laws partly cancel there. Total variation decreases strictly in the simulation. The earlier risk is strictly higher.

For complete histories discard the later events. With positive probability the earlier history is empty. On this event the likelihood ratio remains below one with no new points and exceeds one with sufficiently many new points on a subinterval where the ratio of rates is bounded away from one on the high side. Both continuations have positive probability, again giving strict cancellation. Thus roots for the reported target are first crossings. We also check the neighboring integer days.

\bookmarksetup{startatroot}
\chapter{Computing the full-history error}\label{app:fourier}
\section{Equal-cost classification}
The transform below is the same half-order inversion used for the payoff $\min(S,K)$ in option valuation \cite{lewis}, with $S=L$, strike one and zero interest. The model-specific simplification will come from the relation between the two intensities and the derivative of their log ratio.
For the observed process indexed by delivery time let $f_i$ equal $\lambda_i$ through $\tau$, $a\lambda_i$ on $I$ and zero beyond. Set $\nu_i=\int f_i(u)\dd u$, $\ell(u)=\log(\lambda_1(u)/\lambda_0(u))$ and $L=\mathrm dP_1/\mathrm dP_0$. With equal prior weights and unit error losses,
\[
 2\risk=\E_0\!\left[\sqrt{L}\,e^{-|\log L|/2}\right],\qquad
 e^{-|x|/2}=\frac1{2\pi}\int_{-\infty}^{\infty}
     \frac{e^{i\omega x}}{\omega^2+1/4}\dd\omega .
\]
Since $\E_0\sqrt L\le1$ and the kernel is integrable, interchange the two integrals. Summing over the Poisson count as in \eqref{eq:moments} and using conjugate symmetry gives
\begin{align}
 \risk&=\frac1{2\pi}\int_0^\infty
 \frac{\operatorname{Re}\exp[-(\nu_0+\nu_1)/2-i\omega(\nu_1-\nu_0)+Q(\omega)]}
 {\omega^2+1/4}\dd\omega,\label{eq:riskint}\\
 Q(\omega)&=\int e^{i\omega\ell(u)}\sqrt{f_0(u)f_1(u)}\dd u.\nonumber
\end{align}
For \eqref{eq:profiles}, $\sqrt{\lambda_0\lambda_1}=C\ell'$ with $C=1000/1.5$. Let the disjoint active subintervals of $I$ be $(l_j,r_j]$ with participation $a_j$. Put $D_\omega(z)=(e^{i\omega z}-1)/(i\omega)$ and $D_0(z)=z$. Changing variables, using $\ell(-\infty)=0$, yields
\[
 Q(\omega)=C\left[D_\omega(\ell(\tau))
 +\sum_j a_j\{D_\omega(\ell(r_j))-D_\omega(\ell(l_j))\}\right].
\]
Since $|\operatorname{Re}D_\omega(z)|\le 1/|\omega|$, the tail after truncation at $W>0$ has absolute value at most
\[
 \frac{\exp[-(\nu_0+\nu_1)/2+C(1+2\sum_j a_j)/W]}{2\pi W}.
\]
For Tables~\ref{tab:channels} and \ref{tab:plans} we compared 40-point Gauss quadrature on each unit interval to $W=80$ with adaptive quadrature to $125$, evaluating $D_\omega$ stably via the sine function. The differences were below $2\cdot10^{-11}$. The tail bound controls truncation. Agreement between the finite quadratures is a numerical check on integration error.
\section{The expected posterior variance}
For the supply calculation with equal priors in Chapters~\ref{ch:supply} and \ref{ch:applications}, $\pi_a=L/(1+L)$. Changing from the mixture law to $P_0$ gives
\[
 \E[\pi_a(1-\pi_a)]=\tfrac12\E_0\frac{L}{1+L}
 =\tfrac12\E_0\frac{\sqrt L}{2\cosh(\tfrac12\log L)}.
\]
Write $M(\omega)$ for the exponential in the numerator of \eqref{eq:riskint}. The same likelihood transform now gives
\[
 \E[\pi_a(1-\pi_a)]=\frac12\int_0^\infty
            \frac{\operatorname{Re}M(\omega)}{\cosh(\pi\omega)}\dd\omega .
\]
To verify the kernel, substitute $y=e^x$ in the Fourier transform of $1/(2\cosh(x/2))$. The integral becomes
$\int_0^\infty y^{-1/2-i\omega}/(1+y)\dd y=\pi/\cosh(\pi\omega)$
by the beta integral and reflection formula. Fourier inversion and the symmetry of the real part yield the result. Since $|M(\omega)|\le\E_0\sqrt L\le1$, truncation at $W$ costs at most $e^{-\pi W}/\pi$. The calculations compare adaptive integration to 15 with 64-point quadrature on each unit interval to 20. The count calculation also checks the loss directly by summing the state-specific squared residuals in \eqref{eq:sqrt}.

\section{Reproducing the numerical results}
The replication archive uses Python with NumPy, SciPy and Matplotlib. The command \mbox{\texttt{sh run.sh}} starts from the specified model parameters and requires no transaction data, private files or network calls. It regenerates the numerical summaries and figures. The final check reads the table entries from this monograph and compares them with the recomputed values at the printed precision.

\topic{Learning and supply}
\texttt{learning.py} computes the information matrices and checks the leading divergence bound by numerical integration. \texttt{supply.py} computes the two-scenario example from the likelihood transforms and count sums. \texttt{market.py} samples the 27-stratum comparison with seed 20261227, using the same paths across the two policies and six lead times. The independent unit for its reported simulation errors is one history within a stratum.
\texttt{paired.py} estimates the difference between the two interventions using the same random histories for both actions and repeats the calculation at the alternative priors.

\topic{Allocation and prices}
\texttt{models.py} computes the reach intervals, the seasonal transition, pricing examples and continuous-time split. \texttt{policies.py} evaluates the return path of the temporary shelf and the daily price decisions. The scripts in \texttt{verification/} check the sign patterns in the sharpness construction for one through six response levels and three price thresholds. Such finite checks illustrate the construction. The general assertion follows from the proof in Chapter~\ref{ch:price}.
\texttt{dispersion.py} checks the two scalar inequalities in Proposition~\ref{prop:disp}, derivative signs in dependent examples and the supporting bounds for the split in Appendix~\ref{app:num}.

\topic{Preorders and menus}
\texttt{scan.py} and the verification scripts compare direct sums, conditional counts and selected high-precision evaluations of the pilot. \texttt{check\_preorders.py}, \texttt{fourier.py} and \texttt{split\_window.py} implement the classification and processing-cost calculations. \texttt{simulate.py} uses seed 912743 to simulate matched and uniform histories directly without Fourier inversion. \texttt{robustness.py} compares the daily charges with the aggregate charge and checks the effect of daily price reviews.
\texttt{windows.py} implements the alternative coupling by quantile. The additional scripts \texttt{proof\_checks.py} and \texttt{verify\_review.py} recompute table entries and selected examples without importing the primary calculation routines.

\topic{Scope of the checks}
The audit compares numerical outputs with reported values and checks internal references and citation keys. These structural checks do not verify the contents of cited works. The audit does not assess the commercial accuracy of assumed response rates or provide a proof of novelty. The historical summaries explicitly attributed to \cite{bns} are outside this replication. All schedules and error comparisons in the numbered tables refer to the model specifications in the present work.
\clearpage
\bookmarksetup{startatroot}
\phantomsection

\addcontentsline{toc}{chapter}{References}
\begin{thebibliography}{99}
\small
\raggedright\setlength{\itemsep}{1pt}\setlength{\parskip}{0pt}
\interlinepenalty=10000
\bibitem{richards} Richards F. J. A flexible growth function for empirical use. \emph{Journal of Experimental Botany}. 1959. Vol.~10, pp.~290--301. \ddoi{10.1093/jxb/10.2.290}.
\bibitem{bns} Baideriakov A., Novikov A., Stepanov A. \emph{Finite-Wave Learning and the Cost of Supply Lead Time}. Unpublished manuscript, September 29, 2026.
\bibitem{gallego} Gallego G., van Ryzin G. Optimal dynamic pricing of inventories with stochastic demand over finite horizons. \emph{Management Science}. 1994. Vol.~40, pp.~999--1020. \ddoi{10.1287/mnsc.40.8.999}.
\bibitem{feng} Feng Y., Gallego G. Optimal starting times for end-of-season sales and optimal stopping times for promotional fares. \emph{Management Science}. 1995. Vol.~41, pp.~1371--1391. \ddoi{10.1287/mnsc.41.8.1371}.
\bibitem{aviv} Aviv Y., Pazgal A. A partially observed Markov decision process for dynamic pricing. \emph{Management Science}. 2005. Vol.~51, pp.~1400--1416. \ddoi{10.1287/mnsc.1050.0393}.
\bibitem{kwon} Kwon H. D., Lippman S. A., Tang C. S. Optimal markdown pricing strategy with demand learning. \emph{Probability in the Engineering and Informational Sciences}. 2012. Vol.~26, pp.~77--104. \ddoi{10.1017/S0269964811000246}.
\bibitem{fischer} Fischer M., Albers S., Wagner N., Frie M. Practice Prize Winner---Dynamic marketing budget allocation across countries, products, and marketing activities. \emph{Marketing Science}. 2011. Vol.~30, pp.~568--585. \ddoi{10.1287/mksc.1100.0627}.
\bibitem{schlosser} Schlosser R. Stochastic dynamic multi-product pricing with dynamic advertising and adoption effects. \emph{Journal of Revenue and Pricing Management}. 2016. Vol.~15, pp.~153--169. \ddoi{10.1057/rpm.2015.28}.
\bibitem{schjoint} Schlosser R. Joint stochastic dynamic pricing and advertising with time-dependent demand. \emph{Journal of Economic Dynamics and Control}. 2016. Vol.~73, pp.~439--452. \ddoi{10.1016/j.jedc.2016.10.006}.
\bibitem{smith} Smith S.~A., Agrawal N., McIntyre S.~H. A discrete optimization model for seasonal merchandise planning. \emph{Journal of Retailing}. 1998. Vol.~74, pp.~193--221. \ddoi{10.1016/S0022-4359(99)80093-1}.
\bibitem{jz} J{\o}rgensen S., Zaccour G. Optimal pricing and advertising policies for a one-time entertainment event. \emph{Journal of Economic Dynamics and Control}. 2019. Vol.~100, pp.~395--416. \ddoi{10.1016/j.jedc.2019.01.007}.
\bibitem{tunu} Tunuguntla V., Basu P., Rakshit K., Ghosh D. Sponsored search advertising and dynamic pricing for perishable products under inventory-linked customer willingness to pay. \emph{European Journal of Operational Research}. 2019. Vol.~276, pp.~119--132. \ddoi{10.1016/j.ejor.2018.12.026}.
\bibitem{aldaz} Aldaz J. M., Kounchev O., Render H. Bernstein operators for exponential polynomials. \emph{Constructive Approximation}. 2009. Vol.~29, pp.~345--367. \ddoi{10.1007/s00365-008-9010-6}.
\bibitem{schwarz} Schwarz J. A., Tan B. Optimal sales and production rollover strategies under capacity constraints. \emph{European Journal of Operational Research}. 2021. Vol.~294, pp.~507--524. \ddoi{10.1016/j.ejor.2021.01.040}.
\bibitem{gilland} Gilland W. G., Heese H. S. Sequence matters: Shelf-space allocation under dynamic customer-driven substitution. \emph{Production and Operations Management}. 2013. Vol.~22, pp.~875--887. \ddoi{10.1111/j.1937-5956.2012.01389.x}.
\bibitem{valkonen} Valkonen L., Helske J., Karvanen J. Estimating the causal effect of timing on the reach of social media posts. \emph{Statistical Methods \& Applications}. 2023. Vol.~32, pp.~493--507. \ddoi{10.1007/s10260-022-00664-z}.
\bibitem{abe} Abe M. A household-level television advertising exposure model. \emph{Journal of Marketing Research}. 1997. Vol.~34, pp.~394--405. \ddoi{10.1177/002224379703400308}.
\bibitem{elango} Elango P., Sars\i{}lmaz S.~B., A\c{c}\i{}kme\c{s}e B. Deferred-decision trajectory optimization. 2025. \href{https://arxiv.org/abs/2502.06623}{\textsf{arXiv:2502.06623}}.
\bibitem{siah} Siahkali F., Hou M., Gupta V. Active sensing and deferred-decision trajectory optimization for robust target identification. \emph{IEEE Control Systems Letters}. 2026. Vol.~10, pp.~811--816. \ddoi{10.1109/LCSYS.2026.3703893}. \href{https://arxiv.org/abs/2606.22277}{\textsf{arXiv:2606.22277}}.
\bibitem{siahnew} Siahkali F., Hou M., Gupta V. Multi-agent deferred-decision trajectory optimization with anytime-valid target retention for moving candidates. 2026. \href{https://arxiv.org/abs/2610.17003}{\textsf{arXiv:2610.17003}}.
\bibitem{quah} Quah J.~K.-H., Strulovici B. Comparative statics, informativeness, and the interval dominance order. \emph{Econometrica}. 2009. Vol.~77, pp.~1949--1992. \ddoi{10.3982/ECTA7583}.
\bibitem{tang} Tang C. S., Rajaram K., Alptekino\u{g}lu A., Ou J. The benefits of advance booking discount programs: Model and analysis. \emph{Management Science}. 2004. Vol.~50, pp.~465--478. \ddoi{10.1287/mnsc.1030.0188}.
\bibitem{mcc} McCardle K., Rajaram K., Tang C. S. Advance booking discount programs under retail competition. \emph{Management Science}. 2004. Vol.~50, pp.~701--708. \ddoi{10.1287/mnsc.1040.0202}.
\bibitem{hui} Hui S. K., Eliashberg J., George E. I. Modeling DVD preorder and sales: An optimal stopping approach. \emph{Marketing Science}. 2008. Vol.~27, pp.~1097--1110. \ddoi{10.1287/mksc.1080.0370}.
\bibitem{li} Li C., Zhang F. Advance demand information, price discrimination, and preorder strategies. \emph{Manufacturing \& Service Operations Management}. 2013. Vol.~15, pp.~57--71. \ddoi{10.1287/msom.1120.0398}.
\bibitem{du} Du B., Larsen C. Reservation policies of advance orders in the presence of multiple demand classes. \emph{European Journal of Operational Research}. 2017. Vol.~256, pp.~430--438. \ddoi{10.1016/j.ejor.2016.06.028}.
\bibitem{gozer} Gallego G., \"Ozer \"O. Integrating replenishment decisions with advance demand information. \emph{Management Science}. 2001. Vol.~47, pp.~1344--1360. \ddoi{10.1287/mnsc.47.10.1344.10261}.
\bibitem{boy} Boyac{\i} T., \"Ozer \"O. Information acquisition for capacity planning via pricing and advance selling: When to stop and act? \emph{Operations Research}. 2010. Vol.~58, pp.~1328--1349. \ddoi{10.1287/opre.1100.0798}.
\bibitem{blackwell} Blackwell D. Equivalent comparisons of experiments. \emph{Annals of Mathematical Statistics}. 1953. Vol.~24, pp.~265--272. \ddoi{10.1214/aoms/1177729032}.
\bibitem{kut} Kutoyants Yu. A., Spokoiny V. Optimal choice of observation window for Poisson observations. \emph{Statistics \& Probability Letters}. 1999. Vol.~44, pp.~291--298. \ddoi{10.1016/S0167-7152(99)00020-6}.
\bibitem{rago} Rago C., Willett P., Bar-Shalom Y. Censoring sensors: A low-communication-rate scheme for distributed detection. \emph{IEEE Transactions on Aerospace and Electronic Systems}. 1996. Vol.~32, pp.~554--568. \ddoi{10.1109/7.489500}.
\bibitem{app} Appadwedula S., Veeravalli V. V., Jones D. L. Decentralized detection with censoring sensors. \emph{IEEE Transactions on Signal Processing}. 2008. Vol.~56, pp.~1362--1373. \ddoi{10.1109/TSP.2007.909355}.
\bibitem{ren} Ren X., Chen J., Johansson K.~H., Shi L. Quickest change detection with a censoring sensor in the minimax setting. 2014. \href{https://arxiv.org/abs/1411.3107}{\textsf{arXiv:1411.3107}}.
\bibitem{bj} Beiglb\"ock M., Juillet N. On a problem of optimal transport under marginal martingale constraints. \emph{Annals of Probability}. 2016. Vol.~44, pp.~42--106. \ddoi{10.1214/14-AOP966}.
\bibitem{lp} Last G., Penrose M. Mappings, markings and thinnings. In \emph{Lectures on the Poisson Process}. Cambridge University Press, 2017, Ch.~5. \ddoi{10.1017/9781316104477.006}.
\bibitem{bp} Breton J.-C., Privault N. Convex comparison inequalities for exponential jump-diffusion processes. \emph{Communications on Stochastic Analysis}. 2007. Vol.~1, pp.~263--277. \ddoi{10.31390/cosa.1.2.06}.
\bibitem{mu} Mu X., Pomatto L., Strack P., Tamuz O. From Blackwell dominance in large samples to R\'enyi divergences and back again. \emph{Econometrica}. 2021. Vol.~89, pp.~475--506. \ddoi{10.3982/ECTA17548}.
\bibitem{les} Leskel\"a L. Information divergences and likelihood ratios of Poisson processes and point patterns. \emph{IEEE Transactions on Information Theory}. 2024. Vol.~70, pp.~9084--9101. \ddoi{10.1109/TIT.2024.3472448}.
\bibitem{che} Che Y.-K., Mierendorff K. Optimal dynamic allocation of attention. \emph{American Economic Review}. 2019. Vol.~109, pp.~2993--3029. \ddoi{10.1257/aer.20171000}. Preprint \href{https://arxiv.org/abs/1812.06967v1}{\textsf{arXiv:1812.06967v1}}.
\bibitem{reid} Reid M. D., Williamson R. C. Information, divergence and risk for binary experiments. \emph{Journal of Machine Learning Research}. 2011. Vol.~12, pp.~731--817. \href{https://www.jmlr.org/papers/v12/reid11a.html}{\textsf{jmlr.org/papers/v12/reid11a.html}}.
\bibitem{oliv} de Oliveira H., Ishii Y., Lin X. Robust aggregation of correlated information. \emph{The Review of Economic Studies}. 2026. Advance article rdag117. \ddoi{10.1093/restud/rdag117}.
\bibitem{bass} Bass F. M. A new product growth for model consumer durables. \emph{Management Science}. 1969. Vol.~15, pp.~215--227. \ddoi{10.1287/mnsc.15.5.215}.
\bibitem{klimko} Klimko L. A., Nelson P. I. On conditional least squares estimation for stochastic processes. \emph{Annals of Statistics}. 1978. Vol.~6, pp.~629--642. \ddoi{10.1214/aos/1176344207}.
\bibitem{sandberg} Sandberg A., Armstrong S., Gorman R., England R. Sigmoids behaving badly: Why they usually cannot predict the future as well as they seem to promise. 2021. \href{https://arxiv.org/abs/2109.08065}{\textsf{arXiv:2109.08065}}.
\bibitem{liyanage} Liyanage Y.~R., Chowell G., Pogudin G., Tuncer N. Structural and practical identifiability of phenomenological growth models for epidemic forecasting. \emph{Viruses}. 2025. Vol.~17, article~496. \ddoi{10.3390/v17040496}.
\bibitem{baek} Baek J., Farias V.~F., Georgescu A., Levi R., Peng T., Sinha D., Wilde J.~T., Zheng A.~T. The limits to learning a diffusion model. \emph{Management Science}. 2025. Vol.~71, pp.~10165--10181. \ddoi{10.1287/mnsc.2022.02953}. \href{https://atzheng.github.io/papers/limits-to-learning.pdf}{Open version}.
\bibitem{azy} Agrawal S., Yin S., Zeevi A. Dynamic pricing and learning under the Bass model. \emph{Proceedings of the 22nd ACM Conference on Economics and Computation}. 2021. \ddoi{10.1145/3465456.3467546}. Extended version, \href{https://arxiv.org/abs/2103.05199}{\textsf{arXiv:2103.05199}}.
\bibitem{davies} Davies R. B. Hypothesis testing when a nuisance parameter is present only under the alternative. \emph{Biometrika}. 1987. Vol.~74, pp.~33--43. \ddoi{10.1093/biomet/74.1.33}.
\bibitem{hansen} Hansen B. E. Inference when a nuisance parameter is not identified under the null hypothesis. \emph{Econometrica}. 1996. Vol.~64, pp.~413--430. \ddoi{10.2307/2171789}.
\bibitem{ezekiel} Ezekiel M. The cobweb theorem. \emph{Quarterly Journal of Economics}. 1938. Vol.~52, pp.~255--280. \ddoi{10.2307/1881734}.
\bibitem{bgw} Banerjee A., Guo X., Wang H. On the optimality of conditional expectation as a Bregman predictor. \emph{IEEE Transactions on Information Theory}. 2005. Vol.~51, pp.~2664--2669. \ddoi{10.1109/TIT.2005.850145}.
\bibitem{lieb} Lieb E.~H., Loss M. \emph{Analysis}. 2nd ed. American Mathematical Society, 2001. \ddoi{10.1090/gsm/014}.
\bibitem{cetin} \c{C}etin O., Mersereau A.~J., Parlakt\"urk A.~K. Management and effects of in-store promotional displays. \emph{Manufacturing \& Service Operations Management}. 2020. Vol.~22, pp.~481--494. \ddoi{10.1287/msom.2018.0749}.
\bibitem{uludag} Uludag I. \emph{The Space Allocation Problem for Temporary Displays in Supermarkets}. Dissertation, Auburn University, 2024. \href{https://etd.auburn.edu/handle/10415/9302}{Auburn University repository}.
\bibitem{mcshane} McShane E.~J. Extension of range of functions. \emph{Bulletin of the American Mathematical Society}. 1934. Vol.~40, pp.~837--842. \ddoi{10.1090/S0002-9904-1934-05978-0}.
\bibitem{bentley} Bentley J. Programming pearls: Algorithm design techniques. \emph{Communications of the ACM}. 1984. Vol.~27, pp.~865--873. \ddoi{10.1145/358234.381162}.
\bibitem{cao} Cao P., Li J., Yan H. Optimal dynamic pricing of inventories with stochastic demand and discounted criterion. \emph{European Journal of Operational Research}. 2012. Vol.~217, pp.~580--588. \ddoi{10.1016/j.ejor.2011.09.048}.
\bibitem{laou} Laourine A., Wagner A. B. The degraded Poisson wiretap channel. \emph{IEEE Transactions on Information Theory}. 2012. Vol.~58, pp.~7073--7085. \ddoi{10.1109/TIT.2012.2217191}.
\bibitem{lapidoth} Lapidoth A., Telatar I.~E., Urbanke R. On wide-band broadcast channels. \emph{IEEE Transactions on Information Theory}. 2003. Vol.~49, pp.~3250--3258. \ddoi{10.1109/TIT.2003.820036}.
\bibitem{lee} Lee D.~S. Training, wages, and sample selection: Estimating sharp bounds on treatment effects. \emph{The Review of Economic Studies}. 2009. Vol.~76, pp.~1071--1102. \ddoi{10.1111/j.1467-937X.2009.00536.x}.
\bibitem{daljord} Daljord {\O}., Mela C.~F., Roos J.~M.~T., Sprigg J., Yao S. The design and targeting of compliance promotions. \emph{Marketing Science}. 2023. Vol.~42, pp.~866--891. \ddoi{10.1287/mksc.2022.1420}.
\bibitem{lewis} Lewis A.~L. A simple option formula for general jump-diffusion and other exponential L\'evy processes. Working paper, 2001. \ddoi{10.2139/ssrn.282110}.
\end{thebibliography}
\end{document}